\documentclass[11pt,a4paper]{article}
\usepackage[margin=26mm]{geometry}
\usepackage[T1]{fontenc}
\usepackage{lmodern,microtype}
\usepackage{amsmath,amssymb,amsthm,mathtools,booktabs}
\usepackage{enumitem,tikz,xcolor}
\usetikzlibrary{decorations.pathmorphing}
\newcommand{\arrowof}[1]{\mathrel{\xrightarrow{#1}}}
\setlist[enumerate]{leftmargin=*,itemsep=2pt,topsep=4pt}
\newtheorem{theorem}{Theorem}[section]
\newtheorem{lemma}[theorem]{Lemma}
\newtheorem{proposition}[theorem]{Proposition}
\newtheorem{corollary}[theorem]{Corollary}
\theoremstyle{definition}
\newtheorem{definition}[theorem]{Definition}
\newtheorem{example}[theorem]{Example}
\newtheorem{remark}[theorem]{Remark}
\newcommand{\B}{\mathbb B}
\newcommand{\A}{\mathbb A}
\newcommand{\CSP}{\operatorname{CSP}}
\newcommand{\Pol}{\operatorname{Pol}}
\newcommand{\NL}{\mathsf{NL}}
\newcommand{\coNL}{\mathsf{coNL}}
\newcommand{\PT}{\mathsf P}
\newcommand{\NP}{\mathsf{NP}}
\newcommand{\PL}{\oplus\mathsf L}
\newcommand{\Maj}{\operatorname{maj}}
\newcommand{\pd}{p^{\partial}}
\newcommand{\I}{\mathbb I}
\newcommand{\PP}{\mathbb P}
\newcommand{\QQ}{\mathbb Q}
\newcommand{\J}{\mathbb J}
\newcommand{\Ls}{\mathcal L}
\newcommand{\Horn}{\mathsf{Horn\text{-}3SAT}}
\newcommand{\Lin}{\mathsf{3Lin}}
\usepackage[hidelinks]{hyperref}
\newcommand{\doi}[1]{\href{https://doi.org/#1}{\nolinkurl{doi:#1}}}
\newcommand{\absref}[1]{\href{https://arxiv.org/abs/#1}{arXiv:#1}}
\newcommand{\R}{\B^{\downarrow}}
\newcommand{\kk}{Kearnes--Kiss}
\newcommand{\id}{\mathrm{id}}
\newcommand{\zero}{\mathbf{0}}
\newcommand{\one}{\mathbf{1}}
\newcommand{\tagged}[1]{\widehat{#1}}
\newcommand{\rlift}{\J_q(\B)}
\newcommand{\ModL}{\mathsf{Mod}_p\mathsf L}
\DeclareRobustCommand{\cnum}[1]{\tikz[baseline={([yshift=-.7ex]c.center)}]\node[circle,draw,inner sep=.5pt,font=\tiny](c){#1};}
\numberwithin{equation}{section}

\hypersetup{pdftitle={Finite-domain constraint satisfaction in linear Datalog},pdfauthor={Manuel Bodirsky and Florian Starke}}
\title{Finite-domain constraint satisfaction in linear Datalog}
\author{Manuel Bodirsky \qquad Florian Starke\\[3pt]
\small Institut f\"ur Algebra, TU Dresden, Germany\thanks{Both authors have been funded by the
European Research Council (Project POCOCOP, ERC Synergy Grant 101071674). Views and opinions
expressed are however those of the authors only and do not necessarily reflect those of the
European Union or the European Research Council Executive Agency. Neither the European Union
nor the granting authority can be held responsible for them.}}
\date{}
\begin{document}
\maketitle

\begin{abstract}
We show that a finite relational structure of finite signature has bounded
pathwidth duality if its core has a Kearnes--Kiss chain of polymorphisms.
This proves the algebraic conjecture on linear Datalog suggested by Larose
and Tesson. Equivalently, a linear Datalog program solves the constraint
satisfaction problem of the structure precisely when the structure
pp-constructs neither Horn-3SAT nor a structure for ternary linear equations
over a prime field. In the conservative case we give a criterion on
two-element subsets and a direct proof of its sufficiency.
\end{abstract}

\tableofcontents
\clearpage

\section{Introduction}

For a fixed finite relational structure \(\B\) of finite signature, the
\emph{constraint satisfaction problem} \(\CSP(\B)\) asks whether a given
finite structure \(\I\) of the same signature admits a homomorphism to
\(\B\). We call \(\B\) the \emph{template} and such a homomorphism a
\emph{solution} of \(\I\). By the dichotomy theorem of Bulatov and
Zhuk~\cite{BulatovFVConjecture,ZhukFVConjecture,ZhukDichotomyJournal},
every such problem is in \(\PT\) or is \(\NP\)-complete. Which of the
problems in \(\PT\) can be solved in nondeterministic logarithmic space
\((\NL)\)?

One way to obtain an \(\NL\) algorithm is to give a linear Datalog program.
A Datalog program \emph{solves} \(\CSP(\B)\) if it derives its goal
precisely on the unsatisfiable instances. 
A predicate that occurs in the head of a rule of the
program is called \emph{intensional}, and an atom with an
intensional predicate is called an \emph{intensional atom}.
A Datalog program is \emph{linear} if the body of each rule
contains at most one intensional atom.
For an introduction to Datalog see~\cite[Chapter~8]{Book}.
Dalmau~\cite[Theorem~5 and Proposition~3]{Dalmau} proved that solvability by
linear Datalog is equivalent to bounded pathwidth duality and implies
membership in \(\NL\). He asked whether the converse of the latter
implication holds. This is the \emph{linear Datalog conjecture}~\cite{Dalmau,BS}.

Two families of examples explain the role of complexity assumptions in
this question.
\begin{itemize}
\item The structure \(\Horn\) has domain \(\{0,1\}\), both unary singleton
relations, and the ternary relation \(H(x,y,z)\) given by \(x\land y\le z\).
Its CSP is \(\PT\)-complete~\cite{ABISV}. Its complement is the path
system accessibility problem, which cannot be expressed in linear
Datalog~\cite{AC,BKL}.
\item For a prime \(p\), the structure \(\Lin_p\) has domain \(\mathbb F_p\),
all unary singleton relations, and the ternary relation \(x+y+z=0\).
Its CSP is \(\ModL\)-hard~\cite{LT,BBSW}. Already for \(p=2\) it cannot
be solved even by unrestricted Datalog, by the result of Feder and
Vardi~\cite{FV} on systems of equations over finite groups. See also
Atserias, Bulatov, and Dawar~\cite{ABD} for a stronger inexpressibility
result.
\end{itemize}

Larose and Tesson~\cite{LT} identified algebraic obstructions to
solvability by linear Datalog. Barto, Kozik, and Willard~\cite[Section~IV]{BKW}
state the conjecture suggested by Larose and Tesson that omitting types
\(1,2,5\) suffices for bounded pathwidth duality. In terms of
polymorphisms this means having a Kearnes--Kiss chain on the core.
The formulation by primitive positive constructions also appears
in~\cite{BBSW,Starke}. We prove the conjecture.

\begin{theorem}\label{th:main}
For every finite relational structure \(\B\) of finite signature with
nonempty domain, the following are equivalent.
\begin{enumerate}[label=\textup{(\roman*)}]
\item\label{main:kk} The core of \(\B\) has a Kearnes--Kiss chain of polymorphisms.
\item\label{main:pw} The structure \(\B\) has bounded pathwidth duality.
\item\label{main:dl} A linear Datalog program solves \(\CSP(\B)\).
\item\label{main:pp} The structure \(\B\) pp-constructs neither \(\Horn\) nor
\(\Lin_p\) for any prime \(p\).
\end{enumerate}
\end{theorem}

The new implication is \ref{main:kk}\(\Rightarrow\)\ref{main:pw}.
In Section~\ref{sec:prelim} we recall the known implications and explain
why the core occurs in~\ref{main:kk}. We give the proof of sufficiency
for many-sorted structures, since our reduction changes the domain of
each variable separately.

\begin{corollary}\label{cor:main}
Under the conditions of Theorem~\ref{th:main}, \(\CSP(\B)\) belongs to
\(\NL\). Otherwise it is \(\PT\)-hard or \(\ModL\)-hard for some prime
\(p\), under deterministic logspace many-one reductions. Consequently,
if \(\PT\ne\NL\) and \(\ModL\not\subseteq\NL\) for every prime \(p\),
the linear Datalog conjecture holds.
\end{corollary}

In Appendix~\ref{sec:search}, we also consider the problem of finding a solution. Fix an order on
the variables of each input. Under the conditions of Theorem~\ref{th:main}
we can select a solution \(w^\I\) of each satisfiable input \(\I\) so
that the query \(w^\I(x)=d\) belongs to \(\NL\)
(Theorem~\ref{th:search}). All queries about the same input refer
to the same solution.

\subsection{Proof overview}
We explain the main idea behind the implication \ref{main:kk}\(\Rightarrow\)\ref{main:pw} in Theorem~\ref{th:main}. Our proof proceeds by induction on the sizes of the domains of the template. The starting point is the theorem of Barto, Kozik, and Willard~\cite{BKW} that every finite template with a near-unanimity polymorphism has bounded pathwidth duality.

Our proof builds on a reduction introduced by
Mar\'oti~\cite{Maroti}, subsequently used by
Bulatov~\cite{BulatovRevisited} in his algorithm for conservative
CSPs. We follow the particularly convenient formulation of this
reduction by Brady~\cite[Section~4.10]{Brady}.
The reduction was originally designed to establish polynomial-time
tractability. We show how to use it to establish bounded pathwidth
duality, and how the existence of a Kearnes--Kiss chain allows us
to overcome a difficulty that arises when the reduction fails to
decrease the maximum domain size.

Suppose that we would like to reduce the domain of a variable \(x\) in an instance \(\I\) without
changing the satisfiability of \(\I\). Clearly, we may discard any value that \(x\) cannot take in a
solution. But what if every value occurs in some solution? Then we have to understand how
solutions can be changed into other solutions. We study this independently of particular
solutions, since \(\I\) might not have any. A \emph{replacement} for \(\I\) is a homomorphism \(F\)
from the product \(\I\times\B\) to \(\B\). We think of it as changing the value \(c\) of each
variable \(y\) to \(F_y(c):=F(y,c)\). This turns every solution \(w\) of \(\I\) into the
solution \(y\mapsto F_y(w(y))\). So if \(F_x\) is not surjective, we may restrict \(x\)
to the image of \(F_x\).

To prove bounded pathwidth duality we must show that whenever \(\I\) has no
solution, some instance \(\PP\) of bounded pathwidth maps homomorphically to
\(\I\) and has no solution either. How can we use a replacement \(F\) for
\(\I\) when \(\I\) has no solution? Given any homomorphism
\(e\colon\PP\to\I\), the replacement \(F\) turns every solution \(g\) of \(\PP\)
into the solution \(y\mapsto F_{e(y)}(g(y))\) of \(\PP\).

Finding a replacement is itself a constraint satisfaction problem, with the instance
\(\I\times\B\) and the template \(\B\). So far, nothing is gained. The following observation shows
which replacements to look for. Suppose that \(q\) is a binary polymorphism with
\(q(c,d)=q(d,d)=d\) for distinct \(c,d\). Then every solution \(w\) of \(\I\) with \(w(x)=d\) gives a replacement that
maps both \(c\) and \(d\) to \(d\) at \(x\), namely
\[
                        F_y(a):=q(a,w(y)).
\]
In this replacement, each value \(a\) can only move within the image of \(q(a,-)\). We call
replacements with this property \emph{\(q\)-replacements}. Hence either answer to the question
whether some \(q\)-replacement maps \(c\) and \(d\) to \(d\) at \(x\) allows us to reduce the
domain of \(x\). If such a \(q\)-replacement exists, we may restrict \(x\) to the image of
\(F_x\). If none exists, no solution takes \(x\) to \(d\), and we may discard \(d\).

Finding a \(q\)-replacement is again a constraint satisfaction problem, but its template can be
simpler than \(\B\). This template, which we call the \emph{\(q\)-replacement template}
\(\J_q(\B)\), has a separate domain for each \(a\in B\), namely the image of \(q(a,-)\). The
\emph{replacement instance} is \(\I\times\B\), in which each element \((y,a)\) gets the domain
belonging to \(a\). Even if \(\B\) has a single domain,
\(\J_q(\B)\) has several, so we work with many-sorted structures, whose domains we call sorts.
If \(\J_q(\B)\) has bounded pathwidth duality and no \(q\)-replacement
maps both \(c\) and \(d\) to \(d\) at \(x\), then an obstruction of bounded
pathwidth witnesses this failure. From this obstruction we obtain a
structure \(\QQ\) of bounded pathwidth with a distinguished variable \(r\).
Some homomorphism from \(\QQ\) to \(\I\) maps \(r\) to \(x\), but no
homomorphism from \(\QQ\) to \(\B\) maps \(r\) to \(d\). Thus, given
a homomorphism \(e\colon\PP\to\I\) with \(e(y)=x\), we can rule out
\(d\) at \(y\) by attaching a copy of \(\QQ\) to \(\PP\), identifying
\(r\) with \(y\). The map \(e\) extends to the enlarged structure.
Applying a replacement to a solution of the enlarged structure then
gives a solution respecting the reduced domains. This reduces the proof of bounded pathwidth duality
for \(\B\) to two templates, \(\J_q(\B)\) and a template \(\R_i\)
in which we replace one sort \(i\) of \(\B\) by smaller sorts
(Proposition~\ref{prop:transfer}). Both structures inherit the Kearnes--Kiss chain.

The induction hypothesis applies to \(\R_i\). The sorts of the replacement template, however, might be just
as large as those of \(\B\). We show how to choose \(q\) so that either
the maximum size decreases or one polymorphism of \(\J_q(\B)\) acts as
majority on all pairs containing the \emph{tag} of their sort. In the sort
with domain \(q(a,B)\), the tag is \(a\). This weaker form of near-unanimity
allows us to decrease the maximum size at the next application of the
replacement construction, unless we have already reached the base case.

Section~\ref{sec:manysorted} introduces many-sorted structures and the base case of the
induction. Section~\ref{sec:transfer} develops replacements and their templates and proves
Proposition~\ref{prop:transfer}. Section~\ref{sec:strategy} explains the
induction common to both proofs. We first carry it out for conservative
structures in Section~\ref{sec:conservative}, where we can choose \(q\) by
studying its action on pairs. Sections~\ref{sec:choice}--\ref{sec:induction}
give the general proof. Appendix~\ref{sec:example} works out both cases of the induction on
four-element structures, and Appendix~\ref{sec:search} treats search.

\subsection{The conservative case}

A structure \(\B\) is \emph{conservative} if every subset of \(B\) is a
basic unary relation of \(\B\). In an instance we may then prescribe
a list of admissible values at each variable. List homomorphism problems
for directed graphs are familiar examples.
For these structures Bulatov proved the dichotomy much
earlier~\cite{Bulatov03,Bulatov}. Shorter proofs were given by
Barto~\cite{BartoCons} and Bulatov~\cite{BulatovRevisited}.
A \emph{polymorphism} is an operation that preserves each basic relation
under componentwise application. We call a two-element subset of the
domain a \emph{pair}.

\begin{theorem}[Bulatov {\cite[Theorem~2.16]{Bulatov}}]\label{th:bulatov}
Let \(\B\) be a finite conservative relational structure of finite signature. If every pair admits a
polymorphism of \(\B\) acting on it as a semilattice operation, majority, or minority, then \(\CSP(\B)\) is
in \(\PT\). Otherwise, \(\CSP(\B)\) is \(\NP\)-complete.
\end{theorem}

The meet operation is a polymorphism of \(\Horn\), and addition of
three arguments modulo two is a minority polymorphism of \(\Lin_2\).
Thus the alternatives in Theorem~\ref{th:bulatov} do not suffice for
linear Datalog. We obtain the following refinement.

\begin{theorem}\label{th:conservative}
Let \(\B\) be a finite conservative structure of finite signature with
nonempty domain. The following are equivalent.
\begin{enumerate}[label=\textup{(\alph*)}]
\item\label{item:pair} For every pair \(\{c,d\}\subseteq B\), some ternary
polymorphism of \(\B\) acts on \(\{c,d\}\) as majority or as
\(p(x,y,z)=x\lor(y\land z)\) for one of the two linear orders on \(\{c,d\}\).
\item\label{item:pw} The structure \(\B\) has bounded pathwidth duality.
\item\label{item:lin} A linear Datalog program solves \(\CSP(\B)\).
\item\label{item:kk} The polymorphisms of \(\B\) contain a Kearnes--Kiss chain.
\item\label{item:pp} The structure \(\B\) pp-constructs neither \(\Horn\) nor \(\Lin_2\).
\item\label{item:local} For every pair \(\{c,d\}\subseteq B\) and every labelling
of \(c,d\) by \(0,1\), neither \(\Horn\) nor \(\Lin_2\) has all its basic
relations pp-definable on \(\{c,d\}\) in \(\B\).
\end{enumerate}
\end{theorem}

The implications run in the displayed order and from \ref{item:local}
back to \ref{item:pair}. The witness in \ref{item:pair} may depend on the
pair but must preserve the whole structure. In \ref{item:local} a relation
on \(\{c,d\}\) is regarded as a relation on \(B\) with all tuples supported on
\(\{c,d\}\). In particular, if the conditions fail, the hardness already comes
from one pair. More precisely, the CSP is \(\PT\)-hard or \(\PL\)-hard, since
\(\CSP(\Lin_2)\) is \(\PL\)-complete~\cite[Theorem~3.1]{ABISV}.

\begin{remark}\label{cor:three}
Preserving all subsets of size at most three already forces every
ternary polymorphism to return one of its arguments. Hence Theorem~\ref{th:conservative} and the preceding hardness statement remain
valid if only these subsets are required to be basic
unary relations. The proof in
Section~\ref{sec:conservative} explains where this is used.
\end{remark}

\subsection{Symmetric Datalog and deterministic logarithmic space}\label{sec:symmetric}
By results of Kazda~\cite{Kazda}, our result has further implications for the characterisation of finite-domain CSPs in 
deterministic logarithmic space  \((\mathsf L)\), which we describe in this section. 
The corresponding Datalog fragment is 
\emph{symmetric linear Datalog}. 
A linear Datalog program is \emph{symmetric} if,
whenever the body of a rule contains an intensional atom,
the program also contains the rule obtained by interchanging
this atom and the head.
Egri, Larose, and Tesson~\cite{ELT07}
introduced symmetric Datalog and showed, using Reingold's
theorem~\cite{Reingold}, that every fixed symmetric Datalog program
can be evaluated in $\mathsf L$. 

Consider the order on \(\{0,1\}\) with both elements named,
\[
   \mathsf{st\text{-}Con}:=(\{0,1\};{\leq},\{0\},\{1\}).
\]
An instance is unsatisfiable precisely when a directed path, possibly
of length zero, leads from a variable forced to be \(1\) to one forced
to be \(0\). Otherwise we may assign \(1\) to exactly the variables
reachable from those forced to be \(1\). Thus a linear Datalog
program solves the problem by propagating \(1\) along the edges.
Since \(\NL\) is closed under complementation~\cite{Imm,Szel},
\(\CSP(\mathsf{st\text{-}Con})\) is \(\NL\)-complete.
Egri, Larose, and Tesson~\cite{ELT} proved that no symmetric Datalog
program solves it.

For CSPs solvable by linear Datalog, \(\mathsf{st\text{-}Con}\) is
the only obstruction to symmetric Datalog up to pp-constructions.
This follows from Kazda's theorem~\cite[Theorem~2.7]{Kazda} and
earlier results, as explained in~\cite[Theorem~4.16]{StarkeThesis}.
Combining this with Theorem~\ref{th:main} gives a characterisation
of all finite templates whose CSP is solvable by symmetric Datalog.

A \emph{Hagemann--Mitschke chain} consists of
ternary operations \(h_1,\ldots,h_m\), for some \(m\ge1\), satisfying
\[
  h_1(x,y,y)=x,\qquad
  h_j(x,x,y)=h_{j+1}(x,y,y)\quad(1\le j<m),\qquad
  h_m(x,x,y)=y
\]
for all \(x,y\) in the domain.

\begin{corollary}\label{cor:symmetric}
For every finite relational structure \(\B\) of finite signature with
nonempty domain, the following are equivalent.
\begin{enumerate}[label=\textup{(\roman*)}]
\item\label{sym:dl} A symmetric linear Datalog program solves \(\CSP(\B)\).
\item\label{sym:chains} The core of \(\B\) has both a \kk\ chain and a
Hagemann--Mitschke chain of polymorphisms.
\item\label{sym:pp} The structure \(\B\) pp-constructs neither
\(\mathsf{st\text{-}Con}\) nor \(\Lin_p\) for any prime \(p\).
\item\label{sym:width} A Datalog program solves \(\CSP(\B)\) and the
core of \(\B\) has a Hagemann--Mitschke chain of polymorphisms.
\end{enumerate}
\end{corollary}

\begin{proof}
We may pass to the core. By Larose and Tesson~\cite{LT} and
Kazda~\cite[Proposition~2.6 and Theorem~2.7]{Kazda}, symmetric Datalog
suffices precisely when linear Datalog suffices and the core admits a
Hagemann--Mitschke chain. Theorem~\ref{th:main} now gives the
equivalence of~\ref{sym:dl} and~\ref{sym:chains}.

A finite core admits a Hagemann--Mitschke chain if and only if it does
not pp-construct \(\mathsf{st\text{-}Con}\)~\cite[Theorem~5.4 and
Corollary~5.8]{StarkeThesis}. Moreover, \(\Horn\) pp-constructs
\(\mathsf{st\text{-}Con}\), since \(H(x,x,y)\) defines \(x\le y\)
and both singleton relations are present. Hence excluding
\(\mathsf{st\text{-}Con}\) already excludes \(\Horn\).
Theorem~\ref{th:main} therefore gives the equivalence
of~\ref{sym:chains} and~\ref{sym:pp}. Finally, by the bounded width
theorem of Barto and Kozik in the formulation of~\cite[Theorem~4.7]{StarkeThesis},
excluding all \(\Lin_p\) is equivalent to solvability by Datalog.
This proves the equivalence of~\ref{sym:pp} and~\ref{sym:width}.
\end{proof}

In the terminology of tame congruence theory, \ref{sym:chains} says
that the variety generated by the algebra of idempotent polymorphisms
of the core omits types \(1,2,4,5\)~\cite[Theorems~9.11 and~9.14]{HM}.
Equivalently, the core admits a Noname chain~\cite[Theorem~25]{BBSW}.
This proves the conjecture of Egri, Larose, and Tesson stated
in~\cite[Conjecture~2]{BBSW}, since symmetric Datalog can be
evaluated in \(\mathsf L\). For conservative templates,
Starke~\cite{Starke} proved that in~\ref{sym:pp} it suffices to
consider \(p=2\).

Under the conditions of Corollary~\ref{cor:symmetric}, \(\CSP(\B)\)
is either first-order definable or \(\mathsf L\)-complete under
first-order reductions~\cite{LT}. If the conditions fail,
\(\CSP(\B)\) is \(\NL\)-hard or \(\ModL\)-hard for some prime \(p\)
under deterministic logspace many-one reductions. In particular, if
linear Datalog suffices but symmetric Datalog does not, then \(\B\) pp-constructs no \(\Lin_p\) by Theorem~\ref{th:main}, hence it pp-constructs
\(\mathsf{st\text{-}Con}\) by Corollary~\ref{cor:symmetric}, and \(\CSP(\B)\) is \(\NL\)-complete.

The \emph{symmetric linear Datalog conjecture}~\cite{ELT07,BS} states
that every finite-domain CSP in \(\mathsf L\) is solvable by symmetric
linear Datalog. It follows that this conjecture holds if and only if
\[
  \mathsf L\ne\NL
  \qquad\text{and}\qquad
  \mathsf L\ne\ModL\quad\text{for every prime }p.
\]
Sufficiency follows from the hardness results above. Conversely, neither
\(\CSP(\mathsf{st\text{-}Con})\) nor any \(\CSP(\Lin_p)\) is solvable
by symmetric Datalog. The former belongs to \(\NL\), and the latter
belongs to \(\ModL\) by the algorithm for linear systems over
\(\mathbb F_p\)~\cite{BDHM}. Thus either equality would give a
counterexample to the conjecture.

Under the conditions of Corollary~\ref{cor:symmetric}, we can even select a solution of each
satisfiable ordered instance in deterministic logarithmic space (end of Appendix~\ref{sec:search}).

\section{Polymorphisms, obstructions and pp-constructions}\label{sec:prelim}

We first fix our conventions for finite structures. We then collect the
known implications of Theorem~\ref{th:main} so that the remainder of
the proof can focus on the construction of obstructions.

\subsection{Structures and operations}

A \emph{signature} \(\tau\) is a set of relation symbols, each equipped with an arity. We take arities to be nonnegative integers. A \(\tau\)-structure
\(\A\) consists of a set \(A\), the \emph{domain} of \(\A\), and a relation \(R^{\A}\subseteq A^r\) for each
\(R\in\tau\) of arity \(r\). We work with finite domains. The structures in our classification have finite
signatures. A \emph{homomorphism} between \(\tau\)-structures \(\A\) and \(\B\) is a map \(h\colon A\to B\) such that
\((h(a_1),\ldots,h(a_r))\in R^{\B}\) whenever \((a_1,\ldots,a_r)\in R^{\A}\).
Fix a finite \(\tau\)-structure \(\B\), called the \emph{template}. An \emph{instance}
is any finite \(\tau\)-structure \(\I\). Its variables are the elements of \(I\),
and its constraints are the facts \(R(x_1,\ldots,x_r)\) for
\((x_1,\ldots,x_r)\in R^\I\). Variables may repeat within a fact.
A \emph{solution} is a homomorphism \(\I\to\B\). The decision problem \(\CSP(\B)\)
asks whether the given instance has a solution.

For integers \(n\ge1\) and \(r\ge0\), an operation \(f\colon B^n\to B\) \emph{preserves} a relation \(S\subseteq B^r\) if \(f(\boldsymbol
t^1,\ldots,\boldsymbol t^n)\in S\) for all \(\boldsymbol t^1,\ldots,\boldsymbol t^n\in S\), where \(f\) is
applied componentwise. A \emph{polymorphism} of \(\B\) is an operation on \(B\) that preserves \(R^{\B}\)
for every \(R\in\tau\). The set of all polymorphisms of \(\B\) is denoted by \(\Pol(\B)\). It contains the
projections \(\pi^n_j(x_1,\ldots,x_n)=x_j\) for \(1\le j\le n\) and is closed under composition. The structure \(\B\) is
\emph{conservative} if for every subset \(L\subseteq B\) there is a unary \(U\in\tau\) with \(U^{\B}=L\). In
this case every polymorphism \(f\) of \(\B\) is \emph{conservative}, that is,
\(f(x_1,\ldots,x_n)\in\{x_1,\ldots,x_n\}\) for all \(x_1,\ldots,x_n\in B\). In particular, \(f\) is
\emph{idempotent}, that is, \(f(x,\ldots,x)=x\).

If \(f\) is an \(n\)-ary operation on \(B\) and \(A\subseteq B\) satisfies \(f(A^n)\subseteq A\), then
\(f|_A\) denotes the restriction of \(f\) to \(A\). For \(n\ge3\), an \(n\)-ary operation \(f\) on a set
\(A\) is a \emph{near-unanimity operation}, or \emph{NU operation}, if
\[
  f(y,x,\ldots,x)=f(x,y,x,\ldots,x)=\cdots=f(x,\ldots,x,y)=x\quad\text{for all }x,y\in A .
\]

A ternary NU operation is called a \emph{majority operation}. On a
two-element set it is unique and we denote it by \(\Maj\).
A \emph{semilattice operation} is an associative, commutative,
idempotent binary operation. On \(\{0,1\}\) with \(0<1\) the only
such operations are minimum \(\land\) and maximum \(\lor\). The other
two conservative binary operations are the projections. We use
\[
  p(x,y,z)=x\lor(y\land z),\qquad \pd(x,y,z)=x\land(y\lor z).
\]
Reversing the order interchanges these two operations. The
\emph{minority operation} on a pair returns the value occurring an odd
number of times among its three arguments.

\subsection{Cores and primitive positive constructions}

A \emph{primitive positive} (pp) formula is an existentially quantified conjunction of atomic formulas, with
equality allowed. A \emph{pp-power} of \(\B\) has domain \(B^d\) for some \(d\ge1\), and each basic
relation, read in its individual coordinates over \(B\), has a pp-definition in \(\B\). We say that \(\B\)
\emph{pp-constructs} a relational structure \(\mathbb C\) if a pp-power of \(\B\) is homomorphically equivalent to \(\mathbb C\),
that is, there are homomorphisms in both directions.

An endomorphism is a homomorphism from a structure to itself. A
\emph{core} is a structure whose endomorphisms are automorphisms.
It is well known that every finite structure \(\B\) has an induced substructure that is a
core and homomorphically equivalent to \(\B\). It is unique up to isomorphism and called the
\emph{core} of \(\B\). Homomorphically equivalent structures have the same satisfiable
instances and the same obstructions, and they pp-construct the same structures.

A pp-construction of \(\mathbb D\) in \(\B\) yields a deterministic
logspace reduction of \(\CSP(\mathbb D)\) to \(\CSP(\B)\). Replace each
variable by a tuple of variables and each fact by a fresh copy of the
fixed pp-definition on the appropriate tuples. Equalities are eliminated
by identifying variables in the same component of the undirected graph
of equality constraints, which can be done in logspace~\cite{Reingold}.
See also~\cite{LT}.

\begin{remark}[Presentations of linear equations]
Write \(E_b\) for the ternary relation \(x+y+z=b\) on \(\mathbb F_p\). Our \(\Lin_p\) and the
structure with all relations \(E_b\) and no singleton relations pp-construct each other. With
the singletons, \(\exists u,v\,(E_0(x,y,u)\land E_0(u,v,0)\land E_0(v,z,-b))\) defines \(E_b\).
Conversely, \(E_{3b}(x,x,x)\) defines \(\{b\}\) if \(p\ne3\). For \(p=3\), take the pp-power on
pairs \((x,r)\) in which the singleton for \(b\) is \(E_b(x,r,r)\) and the ternary relation is
\(E_0\) on the first coordinates with equal second coordinates. The maps \((x,r)\mapsto x-r\) and
\(x\mapsto(x,0)\) are homomorphisms in both directions, since \(x+2r=x-r\) in characteristic
three.
\end{remark}

\subsection{The algebraic condition}\label{app:kk}

A \emph{\kk\ chain} is a sequence of ternary operations \(d_0,\ldots,d_n\),
where \(n\ge 2\), with \(d_0(x,y,z)=x\), \(d_n(x,y,z)=z\), and
\begin{equation}\label{eq:kk}
\begin{aligned}
 d_j(x,y,y)&=d_{j+1}(x,y,y),\quad d_j(x,y,x)=d_{j+1}(x,y,x)
       &&\text{for even }j<n,\\
 d_j(x,x,y)&=d_{j+1}(x,x,y) &&\text{for odd }j<n.
\end{aligned}
\end{equation}
All its operations are idempotent, as is seen by putting \(y=x\).

We use this condition on the core. Some formulations replace the
endpoint identities by \(d_0(x,y,z)=d_0(x,x,x)\) and
\(d_n(x,y,z)=d_n(z,z,z)\). The identities then give all the
operations a common unary diagonal. On a finite core the diagonal is
an automorphism. Postcomposing each operation by the inverse of this diagonal restores
the stated endpoints.

\par\medskip\noindent\begin{minipage}{\linewidth}
\begin{theorem}\label{th:necessary}
For a finite core \(\mathbb C\) the following statements hold.
\begin{enumerate}[label=\textup{(\roman*)}]
\item If \(\mathbb C\) has bounded pathwidth duality, it has a
\kk\ chain of polymorphisms~\cite[Section~4]{BKL}.
\item The structure \(\mathbb C\) has a \kk\ chain of polymorphisms if and only if it
pp-constructs neither \(\Horn\) nor \(\Lin_p\) for any
prime \(p\)~\cite[Theorem~22]{BBSW}.
\end{enumerate}
\end{theorem}
\end{minipage}\par\medskip

For the first part, the result of Larose and Tesson~\cite{LT} excludes
types \(1,2,5\) from the variety generated by the algebra of idempotent
polymorphisms. The term condition is given in~\cite[Theorem~9.11]{HM}.
Here is a short way of seeing directly why the two kinds of obstruction
in the second part are incompatible with a Kearnes--Kiss chain.

\begin{lemma}\label{lem:kk-boolean}
If \(\B\) has a \kk\ chain of polymorphisms, it pp-constructs neither
\(\Horn\) nor \(\Lin_p\) for any prime \(p\).
\end{lemma}
\begin{proof}
Suppose that \(\B\) pp-constructs \(\mathbb C\), where \(\mathbb C\) is \(\Horn\) or \(\Lin_p\).
We first show that \(\mathbb C\) has a \kk\ chain. Let \(\A\) be a pp-power of \(\B\) with
homomorphisms \(u\colon\mathbb C\to\A\) and \(v\colon\A\to\mathbb C\). Since polymorphisms
preserve pp-definable relations, the Kearnes--Kiss chain of \(\B\) acts coordinatewise as a \kk\ chain of
polymorphisms \(d_j\) of \(\A\). The endomorphism \(v\circ u\) of \(\mathbb C\) preserves the
singleton relations, so it is the identity. Hence the operations \(v(d_j(u(x),u(y),u(z)))\)
form a \kk\ chain of \(\mathbb C\).

Now let \(d_0,\ldots,d_n\) be any Kearnes--Kiss chain of polymorphisms of \(\mathbb C\). We show that
\(d_j(0,0,1)=d_{j+1}(0,0,1)\) for every \(j<n\), which contradicts \(d_0(0,0,1)=0\) and
\(d_n(0,0,1)=1\). For odd \(j\), this is an instance of~\eqref{eq:kk}. For even \(j\), the
operations \(d_j\) and \(d_{j+1}\) agree on all inputs of the forms \((x,y,y)\) and \((x,y,x)\),
so it suffices that the value of every polymorphism \(f\) of \(\mathbb C\) at \((0,0,1)\) is
determined by its values at such inputs. In \(\Horn\), the graph of the meet is pp-defined by
\(H(x,y,z)\land H(z,z,x)\land H(z,z,y)\), so \(f\) commutes with the meet. Since \((0,0,1)\) is
the meet of \((0,1,1)\) and \((1,0,1)\), we get \(f(0,0,1)=f(0,1,1)\land f(1,0,1)\). In
\(\Lin_p\), the graph of addition is pp-defined by \(\exists u\,(E_0(x,y,u)\land E_0(u,z,0))\),
so \(f\) commutes with addition. Since \((0,0,1)=(0,1,1)-(0,1,0)\), we get
\(f(0,0,1)=f(0,1,1)-f(0,1,0)\).
\end{proof}

\section{Many-sorted structures and the near-unanimity base case}\label{sec:manysorted}
Our proof of Theorem~\ref{th:main} proceeds by induction
on the sizes of the domains of the variables. Even if all variables
initially have the same domain, they may have different domains
after a single reduction. To be able to apply the induction
hypothesis, we therefore work with \emph{many-sorted} structures
from the outset.
Bulatov and Jeavons~\cite[Definitions~1 and~2]{BJ} define the many-sorted
CSP by fixing a language of relations on these domains. Equivalently, one can
fix a many-sorted relational structure and ask whether an input structure
admits a homomorphism to it. We use this formulation, as in Dalmau and
Opr\v{s}al~\cite[Section~2.1]{DO}.
Kazeminia and Bulatov use the same formalism for modular counting~\cite[Section~2.1]{KaBu}.

\subsection{Structures and homomorphisms}
A finite many-sorted relational signature consists of a finite set \(S\) of
\emph{sorts} and a finite set \(\tau\) of relation symbols. Each \(R\in\tau\) has a
\emph{type} \((i_1,\ldots,i_r)\in S^r\), where \(r\ge0\) is its arity.
A \emph{finite (many-sorted) \(\tau\)-structure} \(\B\) consists of a family \((B_i)_{i\in S}\) of finite
sets, its \emph{(many-sorted) domain}, and for each \(R\in\tau\) of type \((i_1,\ldots,i_r)\) a relation
\(R^{\B}\subseteq B_{i_1}\times\cdots\times B_{i_r}\).
A \emph{homomorphism} from \(\A\) to \(\B\) is a family of maps
\(f_i\colon A_i\to B_i\) such that, for every \(R\) of type
\((i_1,\ldots,i_r)\),
\[
  (a_1,\ldots,a_r)\in R^\A\quad\Longrightarrow\quad
  (f_{i_1}(a_1),\ldots,f_{i_r}(a_r))\in R^\B .
\]

An instance \(\I\) is a finite \(\tau\)-structure. Its variables of
sort \(i\) are the elements of \(I_i\), and a solution is a homomorphism
\(\I\to\B\). Variables in different sorts are distinct even if their
underlying sets overlap. We write \(\CSP(\B)\) for the problem of deciding
whether an instance has a solution.

The product \(\A\times\B\) has domain \((A_i\times B_i)_{i\in S}\).
For each \(R\in\tau\) of arity \(r\) its relation is
\[
 R^{\A\times\B}=\{((a_1,b_1),\ldots,(a_r,b_r)):(a_1,\ldots,a_r)\in R^\A,\ (b_1,\ldots,b_r)\in R^\B\}.
\]
For \(n\geq 1\) define \(\B^1:=\B\) and \(\B^{n+1}:=\B^n\times \B\).
For \(n\geq 1\) an \(n\)-ary \emph{polymorphism} of \(\B\) is a homomorphism from \(\B^n\) to \(\B\). Thus, \(f=(f_i)_{i\in S}\) with \(f_i\colon B_i^n\to B_i\).
Given \(n\) tuples of \(R^\B\), applying \(f_{i_j}\) to their \(j\)-th entries, for each \(j\), produces another tuple
of \(R^\B\). We omit the subscript of the operation when its sort is clear.
Projections and compositions are defined sortwise. The structure \(\B\) is \emph{conservative} if for every
sort \(i\) and every subset \(L\subseteq B_i\) there is a unary relation symbol of type \((i)\) interpreted
as \(L\). Then all polymorphisms are conservative in every sort. A \emph{pair} of \(\B\) is a two-element
subset of some \(B_i\), where the sort \(i\) is part of the data.
The \emph{pair condition} says that for each \(i\in S\) and each pair \(\{c,d\}\subseteq B_i\)
there is a ternary polymorphism \(f\) of \(\B\) such that \(f_i\) acts on \(\{c,d\}\) as majority or
as \(p\) for one of the two orders on \(\{c,d\}\). The pair \(\{c,d\}\) \emph{admits local near-unanimity}
if there is an \(n\)-ary polymorphism \(g\) of \(\B\), for some \(n\ge3\), such that \(g_i\) restricts to a near-unanimity operation on \(\{c,d\}\).
For one-sorted structures, the pair condition is condition~\ref{item:pair} of
Theorem~\ref{th:conservative}.

A \kk\ chain in this setting consists of a single sequence of
polymorphisms whose components satisfy~\eqref{eq:kk} with the prescribed
endpoints in every sort. In particular its length is the same in all
sorts.

\paragraph{The one-sorted encoding.}
For a many-sorted \(\tau\)-structure \(\mathbb X\), write \(\widetilde{\mathbb X}\) for the one-sorted
structure on \(\bigsqcup_{i\in S} X_i\). It has a fresh unary predicate \(T_i\) for each
sort, interpreted as \(X_i\), and \(R^{\widetilde{\mathbb X}}:=R^{\mathbb X}\) for
each \(R\in\tau\). This keeps nullary facts unchanged. Homomorphisms
\(\widetilde{\A}\to\widetilde{\B}\) are exactly the maps \(\bigcup_{i\in S}f_i\) for
homomorphisms \(f\colon\A\to\B\), since the predicates \(T_i\) force every variable into its own sort.

\subsection{Obstructions of bounded pathwidth}\label{sec:obstructions}

A \emph{path decomposition} of a one-sorted structure \(\PP\) is a sequence of bags
\(X_1,\ldots,X_m\subseteq P\), with \(m\ge1\), covering \(P\) such that the \emph{scope}
\(\{x_1,\ldots,x_r\}\) of every tuple \((x_1,\ldots,x_r)\in R^{\PP}\) lies in one bag and the bags
containing any one element form an interval. Its \emph{width} is \(\max_j|X_j|-1\).

The \emph{pathwidth} \(\operatorname{pw}(\PP)\) is the least width of a path
decomposition of \(\PP\). For a many-sorted structure \(\PP\) we set
\(\operatorname{pw}(\PP):=\operatorname{pw}(\widetilde\PP)\), so a bag may contain elements of
different sorts.

An \emph{obstruction} for \(\B\) is a finite structure with no homomorphism
to \(\B\). For \(t\ge0\), we say that \(\B\) has \emph{\(t\)-pathwidth duality} if every unsatisfiable
instance \(\I\) admits a homomorphism \(\PP\to\I\) from an obstruction of pathwidth at most \(t\).
If such a \(t\) exists, we say that \(\B\) has \emph{bounded pathwidth duality}.
Equivalently, if every finite structure of pathwidth at most
\(t\) that maps homomorphically to \(\I\) also maps homomorphically
to \(\B\), then \(\I\) has a solution.

\begin{remark}
In the induction and the search algorithm it suffices to treat a
nonempty set of nonempty template sorts. 
A nullary fact false in the template is by itself an obstruction with
one empty bag. A true nullary fact never affects satisfiability. We may
therefore suppress nullary symbols for the rest of the proof.
If \(B_i=\varnothing\) and \(I_i\ne\varnothing\), the one-variable structure of sort \(i\)
with no facts is an obstruction of width zero mapping to \(\I\). Otherwise each empty template
sort has no input variables. We may delete these sorts and all symbols whose types meet them.
Any obstruction mapping to the resulting instance extends to one
mapping to \(\I\) by interpreting the deleted sorts and relations as empty.
The same bags still form a path decomposition. Polymorphisms also extend uniquely on the
empty sorts. If all sorts have been deleted, including the case \(S=\varnothing\), the remaining instance is satisfiable. 
\end{remark}

For ordinary finite structures with nonempty domain we use the following theorem.
\begin{theorem}[Dalmau {\cite[Theorem~5 and Proposition~3]{Dalmau}}]\label{th:dalmau}
For a finite relational structure \(\B\), bounded pathwidth duality is equivalent to solvability of
\(\CSP(\B)\) by a linear Datalog program. Either condition implies that \(\CSP(\B)\) belongs to \(\NL\).
\end{theorem}

Dalmau's result gives a more precise correspondence. He bounds the size of the bags and
the size of the intersections of consecutive bags by separate parameters. Since consecutive
identical bags can be merged, these bounds can be taken to be \(t+1\) and \(t\). So \(\B\) has
\(t\)-pathwidth duality if and only if \(\CSP(\B)\) is solvable by a linear Datalog program in
which every rule contains at most \(t+1\) distinct variables and its head contains at most \(t\)
distinct variables~\cite[Theorem~5]{Dalmau}.

We will also use the following elementary observation. Given an instance of a reduct
obtained by dropping relation symbols, interpret the dropped symbols by empty relations. Any
obstruction mapping homomorphically to this expansion also interprets these symbols as empty
relations, so its reduct is an obstruction of the same pathwidth for the reduct of the template.
Hence, if a structure has \(t\)-pathwidth duality, so does every such reduct.

\subsection{The near-unanimity base case}

Our induction ends as soon as the structure has an NU polymorphism. For one-sorted structures,
bounded pathwidth duality is then known.

\begin{theorem}[Barto, Kozik, and Willard {\cite[Theorem~7]{BKW}}]\label{th:bkw}
A finite relational structure with a near-unanimity polymorphism has bounded pathwidth duality.
\end{theorem}

\begin{corollary}\label{lem:nu}
Every finite many-sorted structure with an NU polymorphism has bounded
pathwidth duality.
\end{corollary}
\begin{proof}
After the empty-sort cases of Section~\ref{sec:obstructions}, let \(f\)
be an \(n\)-ary NU polymorphism. Extend it to \(\widetilde\B\) by using
\(f_i\) on inputs from a single sort \(i\). On mixed inputs return the
value occurring at least \(n-1\) times if there is one, and the first
input otherwise. This is an NU operation. It preserves each \(T_i\).
For \(R\) of type \((i_1,\ldots,i_r)\), column \(j\) of any \(n\) tuples
of \(R^{\widetilde\B}\) lies in \(B_{i_j}\). Hence the operation acts in
that column by \(f_{i_j}\) and preserves \(R^{\widetilde\B}\).
Theorem~\ref{th:bkw} gives \(t\)-pathwidth duality for \(\widetilde\B\), for some \(t\).

If \(\I\) is unsatisfiable, then so is \(\widetilde\I\). Hence some obstruction for
\(\widetilde\B\) of pathwidth at most \(t\) has a homomorphism \(h\) to \(\widetilde\I\).
Add the fact \(T_i(y)\) for each element \(y\) with \(h(y)\in I_i\). Then \(h\) is still a
homomorphism, the structure is still an obstruction, and its pathwidth does not change.
Every \(R\)-fact is well typed, since its image under \(h\) is a fact of \(\widetilde\I\).
Hence the obstruction equals \(\widetilde\PP\) for the \(\tau\)-structure \(\PP\) whose
elements of sort \(i\) are those mapped into \(I_i\). By the one-sorted encoding, \(h\)
defines a homomorphism \(\PP\to\I\), and \(\PP\) has no homomorphism to \(\B\), since
\(\widetilde\PP\) has none to \(\widetilde\B\). Therefore,
\(\operatorname{pw}(\PP)=\operatorname{pw}(\widetilde\PP)\le t\).
\end{proof}

\subsection{Lists and restrictions}\label{sec:lists}

Our induction shrinks the domains of variables. To stay within CSPs with a fixed template, we
replace a sort by several copies, each restricted to a subset of its domain.

Let \(\Ls=(\Ls_i)_{i\in S}\), where \(\Ls_i=(L_{i,a})_{a\in K_i}\) is a finite
indexed family of subsets of \(B_i\). An index records which copy of a list is used. Distinct indices may give the same subset. The \emph{list structure of \(\B\) over
\(\Ls\)}, denoted by \(\B[\Ls]\), has sorts \((i,a)\) with domain \(L_{i,a}\).
For each symbol \(R\) of type \((i_1,\ldots,i_r)\) and all indices
\(a_1\in K_{i_1},\ldots,a_r\in K_{i_r}\), it has a symbol \(R_{a_1,\ldots,a_r}\) of type
\(((i_1,a_1),\ldots,(i_r,a_r))\), interpreted as
\[
 R^\B\cap (L_{i_1,a_1}\times\cdots\times L_{i_r,a_r}).
\]
When the lists index themselves we write \((i,L)\), and a single full-domain copy
may be identified with the original sort \(i\).

Given an instance \(\I\), choose an index \(a_x\in K_i\) for each \(x\in I_i\).
Give \(x\) sort \((i,a_x)\) and replace every fact \(R(x_1,\ldots,x_r)\) by the fact
with the same variables and symbol \(R_{a_{x_1},\ldots,a_{x_r}}\).
The solutions are exactly the solutions of \(\I\) that assign every \(x\in I_i\)
a value in \(L_{i,a_x}\).

A polymorphism \(f\) of \(\B\) restricts to a polymorphism of
\(\B[\Ls]\) whenever \(f_i\) preserves every \(L_{i,a}\).
In particular, lists closed under the idempotent polymorphisms preserve
any \kk\ chain. If \(\B\) is conservative then every list is closed,
and every subset of each list is again a basic unary relation.
Thus the pair condition and each local NU witness on a retained pair
pass to arbitrary list structures of a conservative structure.

We can now state the main implication in the form needed for induction.

\begin{theorem}\label{th:typed}
Every finite many-sorted relational structure of finite signature with a
\kk\ chain of polymorphisms has bounded pathwidth duality.
\end{theorem}

Adding all singleton relations preserves the \kk\ chain, since its operations are
idempotent, and bounded pathwidth duality passes to reducts. So throughout
Sections~\ref{sec:transfer}--\ref{sec:induction} we may assume that every singleton relation is
present in every sort. In particular, all polymorphisms are then idempotent.

\section{Reducing domains with replacements}\label{sec:transfer}
Let \(\B\) be a finite many-sorted structure with nonempty sorts. In the induction step we
would like to shrink the domains of the variables of one sort of an instance \(\I\). To prove
bounded pathwidth duality, we have to show that if every
structure \(\PP\) of sufficiently small pathwidth that maps homomorphically to \(\I\) has a solution, then 
\(\I\) has a solution. The
restricted instance has to inherit this assumption. 
So let \(e\colon\PP\to\I\) be such a homomorphism, and let \(g\) be a solution of \(\PP\). If
we restrict the domain of a variable \(x\) of \(\I\), how can we change \(g\) into a solution that
respects this restriction at every variable \(y\) with \(e(y)=x\)?

\subsection{Replacements}\label{sec:replacements}

\begin{figure}
\centering
\begin{tikzpicture}[>=stealth,
    view/.style={font=\scriptsize,align=center},
    sep/.style={gray!60,thin}]
\node (a1) at (0,0)    {\(\I\times\B\)};
\node (a2) at (2.3,0)  {\(\B\)};
\draw[->] (a1) -- node[above,font=\small] {\(F\)} (a2);
\node[font=\scriptsize] at (1.15,-.5) {\((x,c)\mapsto F_x(c)\)};
\node[view] at (1.15,-1.15) {a solution of the\\instance \(\I\times\B\)};
\draw[sep] (3.55,.45) -- (3.55,-1.55);
\node (b1) at (4.9,0)  {\(B_i\)};
\node (b2) at (6.7,0)  {\(B_i\)};
\draw[->] (b1) -- node[above,font=\small] {\(F_x\)} (b2);
\node[font=\scriptsize] at (5.8,-.5) {for each \(x\in I_i\)};
\node[view] at (5.8,-1.15) {a map on the domain\\of each variable};
\draw[sep] (8.05,.45) -- (8.05,-1.55);
\node (c1) at (9.5,0)  {\(\I\times\B\)};
\node (c2) at (12.1,0) {\(\I\times\B\)};
\draw[->] (c1) -- (c2);
\node[font=\scriptsize] at (10.8,-.5) {\((x,c)\mapsto(x,F_x(c))\)};
\node[view] at (10.8,-1.15) {a homomorphism that\\keeps the first coordinate};
\end{tikzpicture}
\caption{Three views of a replacement \(F\) for \(\I\): as a solution of the instance
\(\I\times\B\) of \(\CSP(\B)\), as a family of maps \(F_x\colon B_i\to B_i\), one for each
variable \(x\in I_i\), that jointly preserve the constraints, and as a homomorphism
\(\I\times\B\to\I\times\B\) that keeps the first coordinate. The first view is the definition,
and it shows that finding a replacement is itself a constraint satisfaction problem. The second
view describes what happens to the values of a single variable. In the third view, composing
replacements is composing homomorphisms.}
\label{fig:replacements}
\end{figure}
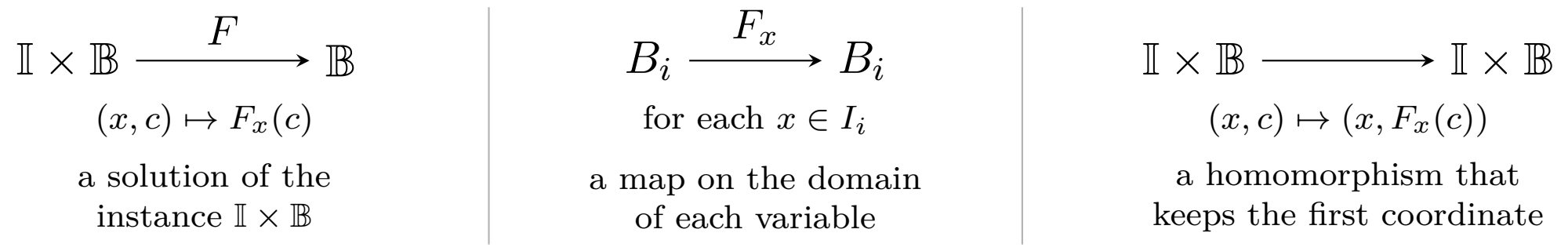

A \emph{replacement} for an instance \(\I\) is a homomorphism \(F\colon\I\times\B\to\B\). For
\(x\in I_i\) write \(F_x(c):=F(x,c)\). We think of \(F\) as changing the value \(c\) of the variable
\(x\) to \(F_x(c)\). Figure~\ref{fig:replacements} shows three ways to view a replacement. 
The
homomorphism condition says that for every fact \(R(\boldsymbol x)\) of \(\I\) and every tuple
\(\boldsymbol c\in R^\B\),
\begin{equation}\label{eq:rep}
             (F_{x_1}(c_1),\ldots,F_{x_r}(c_r))\in R^\B.
\end{equation}
If \(F\) and \(G\) are replacements for \(\I\), then so is
their composition \(G\circ F\), defined by
\[
    (G\circ F)_x := G_x\circ F_x,
\]
as follows by applying~\eqref{eq:rep} twice.
Hence, the replacements for \(\I\) form a finite monoid
with identity \(\pi_2\colon\I\times\B\to\B\).
Every instance has a replacement, for example \(\pi_2\), whether or not it has a solution.

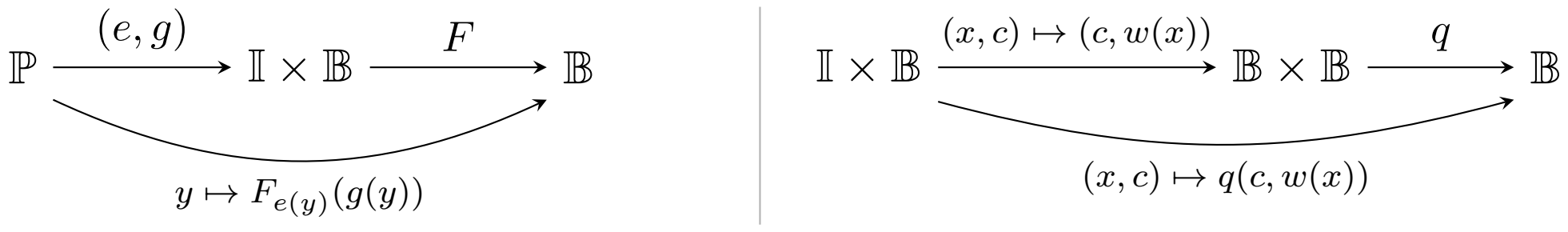
\begin{figure}
\centering
\begin{tikzpicture}[>=stealth,sep/.style={gray!60,thin}]
\node (d1) at (0,0)   {\(\PP\)};
\node (d2) at (2.3,0) {\(\I\times\B\)};
\node (d3) at (4.6,0) {\(\B\)};
\draw[->] (d1) -- node[above,font=\small] {\((e,g)\)} (d2);
\draw[->] (d2) -- node[above,font=\small] {\(F\)} (d3);
\draw[->] (d1.south east) to[out=-25,in=-155] node[below,font=\scriptsize] {\(y\mapsto F_{e(y)}(g(y))\)} (d3.south west);
\draw[sep] (6.1,.5) -- (6.1,-1.3);
\node (e1) at (7.0,0)  {\(\I\times\B\)};
\node (e2) at (10.5,0) {\(\B\times\B\)};
\node (e3) at (12.6,0) {\(\B\)};
\draw[->] (e1) -- node[above,font=\scriptsize] {\((x,c)\mapsto(c,w(x))\)} (e2);
\draw[->] (e2) -- node[above,font=\small] {\(q\)} (e3);
\draw[->] (e1.south east) to[out=-15,in=-165] node[below,font=\scriptsize] {\((x,c)\mapsto q(c,w(x))\)} (e3.south west);
\end{tikzpicture}
\caption{Left: for every homomorphism \(e\colon\PP\to\I\), a replacement \(F\) turns each solution
\(g\) of \(\PP\) into another solution of \(\PP\) (Lemma~\ref{lem:action}). Right: a solution \(w\)
of \(\I\) and a binary polymorphism \(q\) of \(\B\) give a replacement
(Lemma~\ref{lem:induced}).}
\label{fig:constructions}
\end{figure}

Suppose that \(e\colon\PP\to\I\) is a homomorphism. A replacement
\(F\) for \(\I\) allows us to change a solution of \(\PP\) by applying
\(F_{e(y)}\) at each variable \(y\) of \(\PP\). 
See Figure~\ref{fig:constructions}, left side.  

\begin{lemma}\label{lem:action}
Let \(F\colon\I\times\B\to\B\) be a replacement
for \(\I\), and let \(e\colon\PP\to\I\) be a homomorphism.
For every homomorphism \(g\colon\PP\to\B\), the map
\begin{equation}\label{eq:act}
g'\colon\PP\to\B,\qquad
       y\mapsto F_{e(y)}(g(y))
\end{equation}
is again a homomorphism.
In particular, every solution \(w\colon\I\to\B\)
of \(\I\) gives rise to a solution \(F(w)\colon\I\to\B\)
given by \(F(w)(x)=F_x(w(x))\).
\end{lemma}

\begin{proof}
The map \(g'\) is the composition of the two
homomorphisms
\[
 \PP \xrightarrow{\ (e,g)\ } \I\times\B
     \xrightarrow{\ F\ } \B.
\]
For the second statement, take \(\PP=\I\) and
\(e=\id\).
\end{proof}

If \(F_x\) is not surjective for some variable \(x\), then for every solution \(w\) of \(\I\) the
value of \(F(w)\) at \(x\) lies in the image of \(F_x\). Hence we may restrict the domain of \(x\)
to this image without losing satisfiability. We are therefore looking for replacements that are not surjective at a given variable.

\subsection{Replacements induced by solutions}\label{sec:qrep}
Every instance has the replacement \(\pi_2\), but it is surjective at every variable. To obtain
replacements that are not, suppose for a moment that we know a solution \(w\) of \(\I\). We can
then combine each value with the value of \(w\) by a binary polymorphism of \(\B\). The following
lemma shows that this gives a replacement.  See Figure~\ref{fig:constructions}, right side. 
\begin{lemma}\label{lem:induced}
Let \(q\) be a binary polymorphism of \(\B\) and \(w\colon\I\to\B\) a solution.
Then the maps
\begin{equation}\label{eq:solutionmap}
 F_x(c):=q_i(c,w(x))\qquad(i\in S,\ x\in I_i,\ c\in B_i)
\end{equation}
form a replacement for \(\I\).
\end{lemma}
\begin{proof}
The map \((x,c)\mapsto(c,w(x))\) is a homomorphism \(\I\times\B\to\B\times\B\), since \(w\) is a
solution. Compose it with \(q\), as in Figure~\ref{fig:constructions}.
\end{proof}

The replacement of Lemma~\ref{lem:induced} changes the value \(c\) of a variable \(x\in I_i\) to
\(q_i(c,w(x))\). For distinct \(c,d\in B_i\) we write \(c\arrowof{q}d\), and call this an
\emph{arrow} of \(q\), if \(q_i(c,d)=d\). So if \(w(x)=d\) and \(c\arrowof{q}d\), the replacement
moves \(c\) to \(d\) at \(x\). If moreover \(q_i(d,d)=d\), it maps both \(c\) and \(d\) to \(d\)
and is therefore not surjective at \(x\). Replacements induced by solutions thus often have the
property we are looking for.

\begin{figure}
\centering
\begin{tikzpicture}[>=stealth,pt/.style={circle,draw,inner sep=0pt,minimum size=5mm,font=\small}]
\begin{scope}[xshift=-3.7cm,draw=black,text=black]
\node[pt] (g0) at (0,1) {0}; \node[pt] (g1) at (1.4,1) {1};
\node[pt] (g2) at (0,0) {2}; \node[pt] (g3) at (1.4,0) {3};
\draw[->] (g0) to[bend left=17] (g1); \draw[->] (g1) to[bend left=17] (g0);
\foreach \u/\v in {0/2,1/2,0/3,1/3,2/3}{\draw[->] (g\u)--(g\v);}
\path[->] (g2) edge[loop left] (g2) (g3) edge[loop right] (g3);
\node at (.7,-.55) {\(\mathbb G\)};
\end{scope}
\foreach \k/\lab in {0/{\pi_1},1/{\pi_2},2/{q}}{
  \begin{scope}[xshift=\k*3.7cm]
  \node[pt] (a\k) at (0,1) {0}; \node[pt] (b\k) at (1.4,1) {1};
  \node[pt] (c\k) at (0,0) {2}; \node[pt] (d\k) at (1.4,0) {3};
  \node at (.7,-.55) {\(\lab\)};
  \end{scope}}
\draw[->] (c2)--(d2);
\foreach \f/\g in {a/b,a/c,a/d,b/c,b/d,c/d}{\draw[<->] (\f1)--(\g1);}
\end{tikzpicture}
\caption{The digraph of \(\mathbb G\), followed by the arrows of
\(\pi_1,\pi_2\) and \(q\). Only the first picture shows edges of the
structure.}\label{fig:moves}
\end{figure}
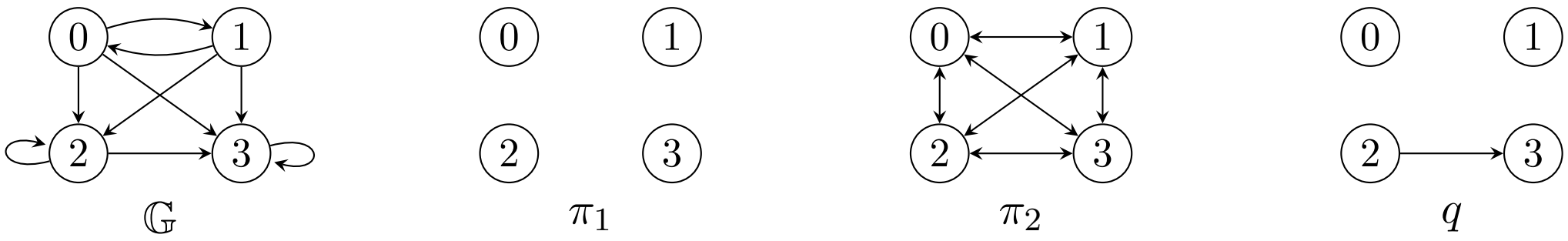

\begin{example}[Running example]\label{ex:G}
Let \(\mathbb G\) be the conservative expansion of the digraph on \(D=\{0,1,2,3\}\) with edge
relation
\[
 E=\{01,10,02,12,03,13,22,23,33\},
\]
where \(ab\) denotes the ordered pair \((a,b)\). Figure~\ref{fig:moves} shows the arrows of the
projections and of the polymorphism \(q\) that returns its first input except that \(q(2,3)=3\).
Let \(w\) and \(v\) be solutions of an instance \(\I\) of \(\CSP(\mathbb G)\). The replacement
induced by \(w\) takes \(v\) to the solution \(x\mapsto q(v(x),w(x))\). With \(q=\pi_1\) this is
\(v\), and with \(q=\pi_2\) it is \(w\). With the single-arrow operation \(q\), it changes the
value \(2\) to \(3\) at every variable \(x\) with \(v(x)=2\) and \(w(x)=3\), and keeps all other
values of \(v\). In all three cases, every value stays fixed or moves along one arrow of \(q\).
Appendix~\ref{sec:digraph} proves that \(\mathbb G\) satisfies the pair condition and that
\(\{2,3\}\) lacks local near-unanimity.
\end{example}

For a binary polymorphism \(q\) of \(\B\), \(i\in S\), and \(c\in B_i\), let
\[
  B^q_{i,c}:=q_i(c,B_i).
\]
When \(q\) is clear from the context, we write \(B_{i,c}\). 
Whatever the solution \(w\), the replacement of Lemma~\ref{lem:induced} maps every value \(c\) of a
variable of sort \(i\) into \(B^q_{i,c}\). We keep this property but drop the solution. A
\emph{\(q\)-replacement for \(\I\)} is a replacement \(F\) such that \(F_x(c)\in B^q_{i,c}\) for all
\(i\in S\), \(x\in I_i\), and \(c\in B_i\). In particular, every solution of \(\I\) induces a
\(q\)-replacement by~\eqref{eq:solutionmap}. 
For every arrow \(c\xrightarrow q d\), the value \(d\) belongs to the domain \(B^q_{i,c}\) of admissible images of \(c\).
Under the identities that we impose in
Section~\ref{sec:lift}, these are its only moves.

Even though a \(q\)-replacement need not come from a solution, \(q\)-replacements are enough to
shrink domains. Let \(c\arrowof{q}d\) be an arrow of sort \(i\) with \(q_i(d,d)=d\), and let
\(x\in I_i\). If some \(q\)-replacement \(F\) satisfies \(F_x(c)=F_x(d)=d\), then \(F_x\) is not
surjective, and we may restrict \(x\) to its image. Otherwise, no solution of \(\I\) takes \(x\) to
\(d\), since its induced \(q\)-replacement would map both \(c\) and \(d\) to \(d\) at \(x\). Then we
may discard \(d\) from the domain of \(x\).

\subsection{\texorpdfstring{A CSP for finding \(q\)-replacements}{A CSP for finding q-replacements}}\label{sec:lift}
In Section~\ref{sec:qrep} we supposed for a moment that we know a solution of \(\I\). If we did,
we would not need replacements at all. We now drop this assumption and look for
\(q\)-replacements directly. A replacement is a solution of the instance \(\I\times\B\) of
\(\CSP(\B)\), so finding a replacement is a problem of the same kind as the one we started with.
A \(q\)-replacement, however, satisfies additional constraints: each variable \((x,c)\) of
\(\I\times\B\) can only take values in \(B^q_{i,c}\), which might be considerably smaller than
\(B_i\). Smaller domains may make the problem easier.

Consider, for instance, the single-arrow operation from our
running example. To specify a \(q\)-replacement, we only have
to decide, for each variable \(x\), whether \(F_x(2)\) is
\(2\) or \(3\). All other values of \(F_x\) are already
determined. Thus, we have reduced the problem of finding
a \(q\)-replacement to a Boolean constraint satisfaction
problem.

We cannot simply add these restrictions to the instance \(\I\times\B\) as unary constraints:
\(\B\) might not have the required unary relations, and even if it had them, the template would
still be \(\B\). Instead, we build the restrictions into the template. In \(\I\times\B\), the domain of \((x,c)\) is determined by the sort \(i\) of
\(x\) alone. We want it to depend on \(c\) as well, so we introduce a separate sort \((i,c)\) for
each \(i\in S\) and \(c\in B_i\), with domain \(B^q_{i,c}\). The resulting template is called the
\emph{\(q\)-replacement template} of \(\B\). Our aim is to choose \(q\) so that this template is
simpler than \(\B\).

\begin{definition}
The \emph{\(q\)-replacement template} \(\J_q(\B)\) is the following many-sorted structure. Its sorts are the pairs
\((i,c)\) with \(i\in S\) and \(c\in B_i\), and sort \((i,c)\) has domain \(B^q_{i,c}\). For each
\(R\in\tau\) of type \((i_1,\ldots,i_r)\) and each \(\boldsymbol c\in R^\B\), it has the relation
\[
 R_{\boldsymbol c}^{\J_q(\B)}:=R^\B\cap\bigl(B^q_{i_1,c_1}\times\cdots\times B^q_{i_r,c_r}\bigr)
\]
of type \(((i_1,c_1),\ldots,(i_r,c_r))\). For each sort \((i,c)\) and each singleton
\(L\subseteq B_i\), it has the unary relation \(U_{i,c,L}^{\J_q(\B)}:=L\cap B^q_{i,c}\) of type
\((i,c)\).
We call \(c\) the \emph{tag} of sort \((i,c)\), and \(R_{\boldsymbol c}\) a \emph{tagged
relation}.
\end{definition}

The unary relations
allow us to prescribe values in an instance. We write \(\J_q^+(\B)\) for the expansion with
\(U_{i,c,L}\) for \emph{all} subsets \(L\subseteq B_i\), used in the conservative proof.

To view \(q\)-replacements as solutions, we write \(\I\times\B\) in the signature of
\(\J_q(\B)\), which depends only on \(\B\). The \emph{replacement
instance} \(J_{\B}(\I)\) has as its sort \((i,c)\) a copy of \(I_i\), whose elements we write
\((x,c)\) for \(x\in I_i\). Its relations are
\[
 R_{\boldsymbol c}^{J_{\B}(\I)}
   :=\{((x_1,c_1),\ldots,(x_r,c_r)):(x_1,\ldots,x_r)\in R^{\I}\},
\]
and all additional unary relations \(U_{i,c,L}\) are empty, also
when we use the expansion \(\J_q^+(\B)\). In other words,
\(J_{\B}(\I)\) is \(\I\times\B\) in which each element \((x,c)\) records its second coordinate in
its sort, and each fact records its tuple of second coordinates in its symbol.

The construction of the replacement instance is closely related
to the construction of lifted languages by Kolmogorov, Rol\'inek,
and Takhanov~\cite[Section~5]{KRT}.
The additional restriction of the domains using \(q\) goes
back to Mar\'oti~\cite{Maroti}.

\begin{lemma}\label{lem:lift}
The map sending a \(q\)-replacement \(F\) for \(\I\) to \((x,c)\mapsto F_x(c)\) is a bijection
from the \(q\)-replacements for \(\I\) onto the solutions of \(J_{\B}(\I)\) as an instance of
\(\CSP(\J_q(\B))\).
\end{lemma}
\begin{proof}
For a replacement \(F\), the value \(F_x(c)\) lies in the sort \((i,c)\) of \(\J_q(\B)\)
precisely when \(F_x(c)\in B^q_{i,c}\). For each fact \(R(\boldsymbol x)\) of \(\I\) and
\(\boldsymbol c\in R^\B\), preservation of \(R_{\boldsymbol c}\) is exactly~\eqref{eq:rep}
for \(\boldsymbol x\) and \(\boldsymbol c\). The symbols \(U_{i,c,L}\) are empty in
\(J_{\B}(\I)\). Reading off the value at each \((x,c)\) recovers \(F\).
\end{proof}

For \(q=\pi_2\), every sort \((i,c)\) of \(\J_q(\B)\) is all of \(B_i\), and
Lemma~\ref{lem:lift} recovers the replacements as the solutions of \(J_{\B}(\I)\). For other
choices of \(q\), the sorts of \(\J_q(\B)\) can be smaller than those of \(\B\), and
Section~\ref{sec:strategy} shows how to choose \(q\) to achieve this. Smaller sorts alone,
however, are not enough. The \kk\ chain of \(\B\) is what we use to obtain bounded pathwidth
duality, so \(\J_q(\B)\) must have a \kk\ chain as well. This restricts the choice of \(q\) once
more.

To obtain polymorphisms of \(\J_q(\B)\), we start from an (idempotent) polymorphism \(f\) of
\(\B\). Applied to tuples \(\boldsymbol t^1,\ldots,\boldsymbol t^n\) of a tagged relation
\(R_{\boldsymbol c}\), it gives a tuple \(\boldsymbol s\) of \(R^\B\), but the entries of
\(\boldsymbol s\) need not lie in the sorts of \(R_{\boldsymbol c}\). We move them there by
applying \(q\) with the tags as first arguments. Since \(\boldsymbol c\in R^\B\) and \(q\) is a
polymorphism, the tuple \(q(\boldsymbol c,\boldsymbol s)\) still lies in \(R^\B\), and its
\(j\)-th entry lies in \(q_{i_j}(c_j,B_{i_j})=B^q_{i_j,c_j}\).

This correction must not destroy the identities of the Kearnes--Kiss chain. Identities between two
of its operations survive, since both sides are corrected in the same way. The identity
\(d_0(x,y,z)=x\), however, survives only if the correction does not change values that already
lie in the sort, that is, only if \(q_i(c,-)\) fixes every element of its image. For all
\(i\in S\) and \(x,y\in B_i\), this means
\begin{equation}\label{eq:abs}
                    q(x,q(x,y))=q(x,y).
\end{equation}
In Section~\ref{sec:qrep} we also needed \(q_i(d,d)=d\) for an arrow \(c\arrowof{q}d\): then a
solution \(w\) with \(w(x)=d\) induces a \(q\)-replacement that maps both \(c\) and \(d\) to \(d\)
at \(x\), so it is not surjective at \(x\). We want this for every arrow, and we also want each tag to lie in its own sort. Both
hold by the idempotence of $q$.

\paragraph{Standing assumption.} From now on, \(q\) is a binary polymorphism of \(\B\) that
satisfies~\eqref{eq:abs}. Whenever we choose \(q\) in later sections, it satisfies this
identity as well. The next lemma shows that it suffices for the replacement template to inherit
the \kk\ chain.

\begin{lemma}\label{lem:liftpoly}
Let \(f\) be an \(n\)-ary polymorphism of \(\B\). Then
\begin{equation}\label{eq:liftpoly}
   \tagged f_{i,c}(\boldsymbol u):=q_i(c,f_i(\boldsymbol u))
            \qquad(i\in S,\ c\in B_i,\ \boldsymbol u\in B_{i,c}^{\,n})
\end{equation}
defines a polymorphism \(\tagged f\) of \(\rlift\). If \(f\) is an NU
polymorphism, then so is \(\tagged f\). If polymorphisms \(d_j\) of \(\B\) form a \kk\
chain, then so do the polymorphisms \(\tagged d_j\) of \(\rlift\).
\end{lemma}
\begin{proof}
Let \(\boldsymbol t^1,\ldots,\boldsymbol t^n\in R_{\boldsymbol c}^{\rlift}\). As explained
before the lemma, \(q(\boldsymbol c,f(\boldsymbol t^1,\ldots,\boldsymbol t^n))\) lies in
\(R_{\boldsymbol c}^{\rlift}\), and this tuple is the result of applying \(\tagged f\) to
\(\boldsymbol t^1,\ldots,\boldsymbol t^n\).

By~\eqref{eq:abs}, the map \(q_i(c,-)\) fixes every element of \(B_{i,c}\). As \(f\)
is idempotent, \(\tagged f_{i,c}(u,\ldots,u)=q_i(c,u)=u\) for \(u\in B_{i,c}\). So
\(\tagged f\) preserves the unary relations \(U_{i,c,L}\), which are
empty or singletons. 
For the same reason, every identity of the form \(f(x_{i_1},\ldots,x_{i_n})=x_j\) satisfied by \(f\) is also satisfied by \(\widehat f\). 
An
identity between two operations of the \kk\ chain, as in~\eqref{eq:kk}, also transfers, since
both sides are postcomposed with the same map \(q_i(c,-)\).
\end{proof}
If \(f\) is conservative then \(f_i(\boldsymbol u)\in B_{i,c}\) already,
so~\eqref{eq:liftpoly} is just restriction, and it preserves all unary
lists. In particular \(\J_q^+(\B)\) inherits the pair condition from
a conservative \(\B\).

Idempotence of $q$ and the identity~\eqref{eq:abs}
also clarify the shape of \(q\)-replacements.
Since \(q_i(c,-)\) sends \(c\) to \(c\), and fixes its image,
\(B^q_{i,c}=\{c\}\cup\{d\in B_i:c\arrowof{q}d\}\), so a \(q\)-replacement fixes each value or
moves it along one arrow of \(q\). Since each tag lies in its sort, every tagged relation
\(R_{\boldsymbol c}\) contains its tuple of tags \(\boldsymbol c\). Note that every conservative binary operation satisfies~\eqref{eq:abs}.

\begin{figure}
\centering
\begin{tikzpicture}[>=stealth,
    val/.style={draw,circle,inner sep=2pt,minimum size=6mm,fill=white}]
\draw[rounded corners] (-2.85,1.58) rectangle (-1.55,2.52);
\draw[rounded corners] (1.55,1.58) rectangle (2.85,2.52);
\draw[rounded corners] (-1.68,-.50) rectangle (1.68,.64);
\draw[rounded corners] (-.69,-2.36) rectangle (.69,-1.34);
\node at (-2.2,2.82) {\small sort \(0\)}; \node at (2.2,2.82) {\small sort \(1\)};
\node at (0,-.27) {\scriptsize sort \(2\)}; \node at (0,-2.68) {\small sort \(3\)};
\node[val] (a) at (-2.2,2.05) {\(0\)}; \node[val] (b) at (2.2,2.05) {\(1\)};
\node[val] (c) at (-.93,.02) {\(2\)}; \node[val] (d) at (.93,.02) {\(3\)};
\node[val] (e) at (0,-1.83) {\(3\)};
\draw[->] (a) to[bend left=12] (b); \draw[->] (b) to[bend left=12] (a);
\foreach \x in {a,b}{\foreach \y in {c,d}{\draw[->] (\x)--(\y);}}
\draw[->] (a) to[out=-109,in=165] (e); \draw[->] (b) to[out=-71,in=15] (e);
\draw[->] (c)--(d); \draw[->] (c)--(e); \draw[->] (d)--(e);
\path[->] (c) edge[loop left,looseness=5] (c) (d) edge[loop right,looseness=5] (d)
          (e) edge[loop right,looseness=5] (e);
\end{tikzpicture}
\caption{The five elements of \(\J_q^+(\mathbb G)\). An arrow from a vertex in sort \(a\)
to one in sort \(b\) is a tuple of \(E_{ab}\). The two vertices labelled \(3\)
belong to different sorts. In sort \(a\), each unary \(U_{a,L}\) selects the displayed
values in \(L\), and a tagged original list \(L\) has the same interpretation whenever \(a\in L\).}
\label{fig:auxloop}
\end{figure}
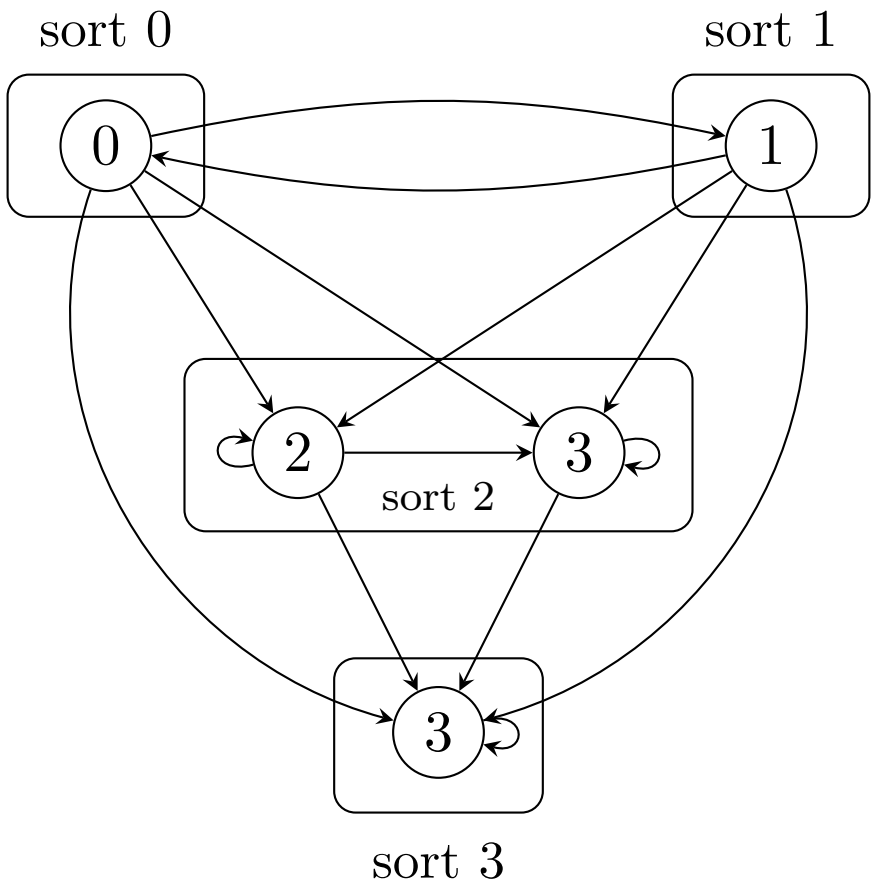

\begin{example}
Consider the replacement templates with all unary lists in the running example. Here the \(\pi_1\)-replacement template has four singleton
sorts, one per vertex \(a\in D\). Each tagged edge relation \(E_{ab}\) contains its
single pair \((a,b)\). For \(\pi_2\) every sort is a copy of \(D\), and every
\(E_{ab}\) contains all nine edges between its prescribed copies. In both cases a
tagged unary list \(L\) is intersected with the domain of its copy, and all unary
lists on each copy are present.

For the single-arrow operation \(q\), the four domains are \(\{0\},\{1\},\{2,3\},\{3\}\).
The relation indexed by the loop \(22\) is the order on the two-element copy.
Every other edge relation is the full product of its two sorts, as Figure~\ref{fig:auxloop}
shows. For example \(E_{02}=\{02,03\}\) and \(E_{23}=\{23,33\}\).
Thus the values at \((x,2)\) and \((y,2)\) in any solution of the replacement instance must be
nondecreasing along every input edge \(E(x,y)\).
\end{example}

We now have a good handle on \(q\)-replacements: they are the solutions of an instance of
\(\CSP(\J_q(\B))\), and for suitable \(q\), the template \(\J_q(\B)\) has smaller sorts than
\(\B\) and a \kk\ chain. Recall that we are looking for replacements that are not surjective at a
given variable. So for suitable \(q\), we can look for such replacements as solutions of an
instance of a simpler CSP.

\begin{definition}[Pinned replacement instance]
    For an arrow \(c\arrowof{q} d\) of sort \(i\) and a variable \(x\in
I_i\), let \(J_{\B}(\I)_x^{c,d}\) be \(J_{\B}(\I)\) with the additional unary facts
\begin{equation}\label{eq:constants}
                         U_{i,c,\{d\}}((x,c)),\qquad U_{i,d,\{d\}}((x,d)).
\end{equation}
We call this instance of \(\CSP(\J_q(\B))\) the \emph{pinned replacement
instance (for the arrow \(c\arrowof{q}d\)) at \(x\).} 
\end{definition}
The two singleton constraints in~\eqref{eq:constants} set the images of \((x,c)\) and \((x,d)\) to \(d\). So by
Lemma~\ref{lem:lift}, the solutions of \(J_{\B}(\I)_x^{c,d}\) correspond to the
\(q\)-replacements \(F\) with \(F_x(c)=F_x(d)=d\), and each of them is not surjective at \(x\).
The next problem is how to make use of these replacements, and what to do if there are none.

\subsection{When the pinned instance has no solution}
Suppose that \(e\colon\PP\to\I\) is a homomorphism and that
\(e(y)=x\). If the pinned replacement instance \(J_{\B}(\I)_x^{c,d}\) has a solution, we obtain a
\(q\)-replacement \(F\) for which \(F_x\) is not surjective.
By Lemma~\ref{lem:action}, we can turn any solution of \(\PP\) into
one that assigns to \(y\) a value in the image of \(F_x\).

What if \(J_{\B}(\I)_x^{c,d}\) has no solution? Then no solution
of \(\I\) assigns \(d\) to \(x\), since such a solution would induce
the desired \(q\)-replacement by Lemma~\ref{lem:induced}. A solution of
\(\PP\), however, need not arise by composition with a solution of
\(\I\). How can we rule out \(d\) at \(y\)?

A \emph{rooted test at \(x\)} is a finite structure \(\QQ\)
with a distinguished variable \(r\), called the \emph{root}, such that
there exists a homomorphism \(h\colon\QQ\to\I\) with \(h(r)=x\).
We say that \((\QQ,r)\) \emph{rules out \(d\) at \(x\)} if no
homomorphism from \(\QQ\) to \(\B\) maps \(r\) to \(d\).
Note that in this case no solution \(w\) of \(\I\) takes \(x\) to \(d\), since
\(w\circ h\colon\QQ\to\B\) maps \(r\) to \(w(x)\).

Given a rooted test that rules out \(d\) at \(x\), attach a copy
of \(\QQ\) to \(\PP\) by identifying \(r\) with \(y\). Since
\(h(r)=x=e(y)\), the maps \(e\) and \(h\) together map the enlarged
structure homomorphically to \(\I\). Every solution of this structure
avoids \(d\) at \(y\). The following lemma shows how to
obtain such a rooted test of bounded pathwidth from an obstruction
for the replacement template.

\begin{lemma}\label{lem:root}
Let \(j\) be a nonnegative integer. Suppose \(\J_q(\B)\) has \(j\)-pathwidth duality.
If \(J_{\B}(\I)_x^{c,d}\) is unsatisfiable, then some rooted test
\((\QQ,r)\) at \(x\) rules out \(d\) and admits a path decomposition
of width at most \(j+1\) with \(r\) in every bag.
\end{lemma}

\begin{proof}
By \(j\)-pathwidth duality, choose an obstruction \(\PP\) for
\(\J_q(\B)\) of pathwidth at most \(j\) and a homomorphism
\(e\colon\PP\to J_{\B}(\I)_x^{c,d}\). Write
\(e(y)=(x_y,c_y)\) for each variable \(y\) of \(\PP\). If \(y\) has sort \((s,c_y)\), then
\(x_y\in I_s\). Let \(Z_x\) be the set of variables of \(\PP\) that occur in a fact for one of
the two singleton symbols in~\eqref{eq:constants}. Every \(y\in Z_x\) satisfies \(x_y=x\) and
\(c_y\in\{c,d\}\), since these are the only facts for the two symbols in the target of \(e\).
The other unary symbols \(U_{s,a,L}\) have no facts in \(\PP\), since they are empty in the target.

Delete the facts for the two singleton symbols, change each symbol \(R_{\boldsymbol c}\) back
to \(R\), and give each \(y\) the original sort of \(x_y\). Identify all variables in \(Z_x\)
with a new root \(r\) of sort \(i\), and write \([y]\) for the image of \(y\) in the resulting
structure \(\QQ\). If \(Z_x\) is empty we still include \(r\) as an isolated
variable. Sending \([y]\) to \(x_y\) and \(r\) to \(x\) defines a
homomorphism \(\QQ\to\I\).
In a path decomposition of \(\PP\) of width at most \(j\), replace every variable in \(Z_x\) by
\(r\) and insert \(r\) in every bag. This gives a path decomposition of \(\QQ\) of width at most
\(j+1\) with \(r\) in every bag.

If \(g\colon\QQ\to\B\) takes \(r\) to \(d\), assign
\(q(c_y,g([y]))\) to \(y\). This value lies in \(q_s(c_y,B_s)=B_{s,c_y}\), the domain of the sort of \(y\).
On each tagged fact we apply \(q\) to its tuple of tags and the tuple
given by \(g\), both in the original relation. On \(Z_x\) the assigned
value is \(d\) since \(q(c,d)=q(d,d)=d\). This solves \(\PP\), a
contradiction.
\end{proof}

\subsection{Reducing a sort}\label{sec:domains}
So far we have considered one variable at a time.
For the induction, however, we would like to replace the
sort \(i\) by sorts with strictly smaller domains. We
therefore have to reduce the domains of \emph{all}
variables of sort \(i\) simultaneously.

The difficulty is that a replacement that allows us
to reduce the domain of one variable might also change the
values of other variables. We will show that we can combine
the replacements obtained for the individual variables into
a single replacement that allows us to carry out all the
reductions simultaneously.

The following lemma describes how the two kinds of
reduction work together. For each variable \(x\), we first
restrict its domain to a set \(A_x\) of values permitted
by a rooted test. We then apply a single replacement \(G\)
to obtain the new domain \(G_x(A_x)\). 
The replacement \(G\), however, may also change
values in sorts other than \(i\).
\begin{definition}\label{def:active}
    We call a sort \(s\) \emph{\(q\)-active} if
\(q_s\ne\pi_1\).
\end{definition}
If \(d:=q_s(c,e)\ne c\), then \(q_s(c,d)=q_s(c,q_s(c,e))=d\) by~\eqref{eq:abs}, so
\(c\arrowof{q}d\). Hence \(s\) is \(q\)-active if and only if \(q\) has an arrow in sort \(s\).
Thus a \(q\)-replacement can change values only in
\(q\)-active sorts.

\begin{lemma}\label{lem:reduce}
Let \(i\) be a $q$-active sort and suppose that
\(\rlift\) has \(j\)-pathwidth duality. 
For every instance \(\I\) of
\(\CSP(\B)\) there exist a replacement \(G\) for \(\I\)
with \(G\circ G=G\) and a family of sets
\((A_x)_{s\in S,\,x\in I_s}\), with \(A_x\subseteq B_s\),
such that the following hold for every \(s\in S\)
and every \(x\in I_s\).
\begin{enumerate}[label=\textup{(\roman*)}]
\item If \(s\ne i\), then \(A_x=B_s\).
If \(s=i\), there is a rooted test \((\QQ_x,r_x)\)
at \(x\) admitting a path decomposition of width at
most \(j+1\) with \(r_x\) in every bag, such that
\[
  A_x=\{g(r_x):g\colon\QQ_x\to\B\}.
\]
\item The set \(A_x\) is closed under the
polymorphisms of \(\B\) and satisfies
\(G_x(A_x)\subseteq A_x\).
\item If \(s=i\), then \(|G_x(A_x)|<|B_i|\).
If \(s\) is not $q$-active, then 
\(G_x=\id_{B_s}\).
\end{enumerate}
\end{lemma}
\begin{proof}
Since \(i\) is $q$-active, we may fix an arrow
\(c\arrowof{q}d\) of sort \(i\). 
Let \(x\in I_i\).
If \(J_{\B}(\I)_x^{c,d}\) has a solution, then by
Lemma~\ref{lem:lift} it is a \(q\)-replacement \(F^x\) with
\(F^x_x(c)=F^x_x(d)=d\). In this case let \(\QQ_x\) consist of the root
alone, without facts, so that \(A_x=B_i\). Otherwise let \((\QQ_x,r_x)\) be
the rooted test of Lemma~\ref{lem:root}, so that \(d\notin A_x\), and let
\(F^x\) be the identity replacement. For \(x\in I_s\) with \(s\ne i\) put
\(A_x:=B_s\). This gives~(i).

Let \(x_1,\ldots,x_m\) be the variables of sort \(i\), let \(k\) be the
maximum size of a sort, and put
\[
  F:=F^{x_m}\circ\cdots\circ F^{x_1},\qquad G:=F^{k!},
\]
where \(F\) is the identity replacement if \(m=0\). Both are replacements,
and \(G_x=(F_x)^{k!}\) for every variable \(x\). Let \(h\) be a map on a
set with at most \(k\) elements. Every element reaches a cycle of \(h\) after at most \(k-1\)
steps, and the length of every cycle divides \(k!\). So \(h^{k!}\) maps every element onto a
cycle and fixes every element on a cycle, that is, \(h^{k!}\circ h^{k!}=h^{k!}\). Hence \(G\circ G=G\).

For~(ii), let \(x\in I_i\); for the other sorts there is nothing to show.
If \(f\) is an \(n\)-ary polymorphism of \(\B\) and \(g_1,\ldots,g_n\)
solve \(\QQ_x\), then so does \(f(g_1,\ldots,g_n)\). Hence, \(A_x\) is
closed under all polymorphisms of \(\B\). If \(H\) is a replacement and
\(g\) solves \(\QQ_x\), then Lemma~\ref{lem:action}, applied to a
homomorphism \(\QQ_x\to\I\) sending \(r_x\) to \(x\), gives a solution of \(\QQ_x\) with root value
\(H_x(g(r_x))\). Hence \(H_x(A_x)\subseteq A_x\), and in particular
\(G_x(A_x)\subseteq A_x\).

For~(iii), let \(x\in I_i\). If \(J_{\B}(\I)_x^{c,d}\) has a solution,
then \(F^x_x\) maps \(c\) and \(d\) to \(d\), so its image has fewer than
\(|B_i|\) elements. The image of a composition of maps is at most as large
as the image of each factor, so \(|G_x(A_x)|\le|G_x(B_i)|<|B_i|\).
Otherwise \(d\notin A_x\), and \(|G_x(A_x)|\le|A_x|<|B_i|\). Finally, if
\(q_s=\pi_1\), then \(B^q_{s,c}=\{c\}\) for all \(c\in B_s\). So every
\(q\)-replacement is the identity in sort \(s\), hence so is every \(F^x\)
and therefore \(G\).
\end{proof}

Let \(w\) be a solution of \(\I\). For \(x\in I_i\), composing a homomorphism
\(\QQ_x\to\I\) sending \(r_x\) to \(x\) with \(w\) shows that \(w(x)\in A_x\), and for the other
variables this holds by definition. So \(G(w)\) is a solution that maps every variable \(x\)
into \(G_x(A_x)\). Hence we may restrict each variable \(x\) to \(G_x(A_x)\) without changing
the satisfiability of \(\I\), and for \(x\in I_i\) this set has fewer than \(|B_i|\) elements by
Lemma~\ref{lem:reduce}.

\subsection{The restricted template}\label{sec:restricted}
To apply the induction hypothesis, we would like to
view the restricted instance as an instance of a fixed
template with smaller sorts in place of sort \(i\) that
still has a \kk\ chain of polymorphisms.

What information should the new sort of a variable
\(x\) contain? A natural idea is to record simply the set
of values that \(x\) is allowed to take. This leads us
to the list construction of Section~\ref{sec:lists}. If \(\B\) is conservative, this approach works,
since every subset of a sort is preserved by every
polymorphism of \(\B\). In general, however, restricting the domains in this way may destroy the \kk\
chain. We will see that the \kk\ chain survives if the new sorts are chosen
more carefully. 

\begin{figure}
\centering
\begin{tikzpicture}[>=stealth,
  pt/.style={circle,draw,inner sep=0pt,minimum size=5mm,font=\small}]
\begin{scope}[xshift=0cm]
\node[pt] (a1) at (1.4,1) {1}; \node[pt] (a2) at (0,0) {2}; \node[pt] (a3) at (1.4,0) {3};
\foreach \u/\v in {1/2,1/3,2/3}{\draw[->] (a\u)--(a\v);}
\path[->] (a2) edge[loop left] (a2) (a3) edge[loop right] (a3);
\draw[rounded corners] (-.9,-.5) rectangle (2.3,1.5);
\node at (.7,-.85) {\(D_0\)};
\end{scope}
\begin{scope}[xshift=3.6cm]
\node[pt] (b0) at (0,1) {0}; \node[pt] (b2) at (0,0) {2}; \node[pt] (b3) at (1.4,0) {3};
\foreach \u/\v in {0/2,0/3,2/3}{\draw[->] (b\u)--(b\v);}
\path[->] (b2) edge[loop left] (b2) (b3) edge[loop right] (b3);
\draw[rounded corners] (-.9,-.5) rectangle (2.3,1.5);
\node at (.7,-.85) {\(D_1\)};
\end{scope}
\begin{scope}[xshift=7.6cm]
\node[pt] (c0) at (0,1) {0}; \node[pt] (c1) at (1.4,1) {1}; \node[pt] (c3) at (1.4,0) {3};
\draw[->] (c0) to[bend left=17] (c1); \draw[->] (c1) to[bend left=17] (c0);
\foreach \u/\v in {0/3,1/3}{\draw[->] (c\u)--(c\v);}
\path[->] (c3) edge[loop right] (c3);
\draw[rounded corners] (-.9,-.5) rectangle (2.3,1.5);
\node at (.7,-.85) {\(D_2\)};
\end{scope}
\begin{scope}[xshift=11.2cm]
\node[pt] (d0) at (0,1) {0}; \node[pt] (d1) at (1.4,1) {1}; \node[pt] (d2) at (0,0) {2};
\draw[->] (d0) to[bend left=17] (d1); \draw[->] (d1) to[bend left=17] (d0);
\foreach \u/\v in {0/2,1/2}{\draw[->] (d\u)--(d\v);}
\path[->] (d2) edge[loop left] (d2);
\draw[rounded corners] (-.9,-.5) rectangle (2.3,1.5);
\node at (.7,-.85) {\(D_3\)};
\end{scope}
\end{tikzpicture}

\bigskip
\begin{tikzpicture}[>=stealth,
  pt/.style={circle,draw,inner sep=0pt,minimum size=5mm,font=\small}]
\foreach \offset/\leftsort/\rightsort in {0/0/1,7.6/2/3}{
  \begin{scope}[xshift=\offset cm]
    \draw[rounded corners] (.18,-.64) rectangle (1.22,1.64);
    \draw[rounded corners] (3.78,-.64) rectangle (4.82,1.64);
    \node at (2.5,2.1) {\(E_{d_{\leftsort},d_{\rightsort}}\)};
  \end{scope}
}
\foreach \u/\v/\y in {1/0/1.2,2/2/.5,3/3/-.2}{
  \node[pt] (l\u) at (.7,\y) {\u};
  \node[pt] (r\v) at (4.3,\y) {\v};
}
\foreach \u/\v in {1/0,1/2,1/3,2/2,2/3,3/3}
  \draw[->] (l\u)--(r\v);
\begin{scope}[xshift=7.6cm]
\foreach \u/\v/\y in {0/1/1.2,1/2/.5,3/0/-.2}{
  \node[pt] (m\u) at (.7,\y) {\u};
  \node[pt] (s\v) at (4.3,\y) {\v};
}
\foreach \u/\v in {0/1,0/2,1/0,1/2}
  \draw[->] (m\u)--(s\v);
\end{scope}
\end{tikzpicture}
\caption{The structure \(\mathbb G^-\), where \(D_b=D\setminus\{b\}\). The upper row shows its four sorts,
each with the relation \(E_{d_b,d_b}\). The lower row shows two relations between sorts.
Equal values in different sorts are different elements.}\label{fig:restrictloop}
\end{figure}
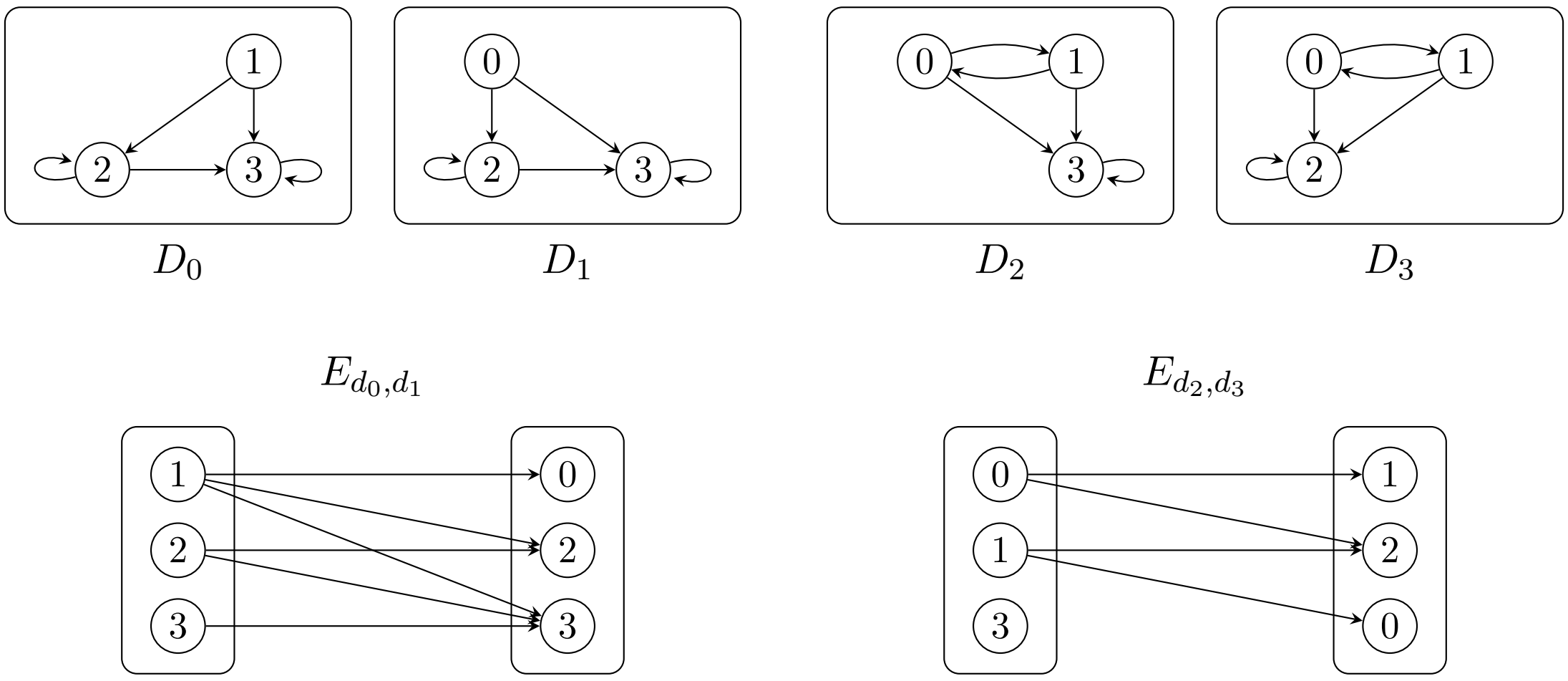

\paragraph{The conservative reduction.}
Let \(\B\) be conservative. 
Every set
\(G_x(A_x)\) with \(x\in I_i\) misses some value of
\(B_i\), so it suffices to provide, for each \(b\in B_i\), a copy of sort \(i\) with domain
\(B_i\setminus\{b\}\). For \(i\in S\) with \(|B_i|\ge2\), define \(\B_i^-:=\B[\Ls]\), where
\(\Ls_i:=(B_i\setminus\{b\})_{b\in B_i}\) and \(\Ls_s\) consists of the single list \(B_s\) for
\(s\ne i\). Thus sort \(i\) is replaced by the sorts \((i,B_i\setminus\{b\})\) with
\(b\in B_i\), and every other sort keeps its domain. By Section~\ref{sec:lists}, every
polymorphism of \(\B\) restricts to a polymorphism of \(\B_i^-\), so \(\B_i^-\) inherits the pair
condition.
\begin{example}
Since \(\mathbb G\) has a single sort \(d\), \(\mathbb G^-\) has four sorts \(d_0, d_1, d_2, d_3\) where \(d_b\) has domain
\(D_b:=D\setminus\{b\}\) for \(b\in D\), each with three elements. For all \(b,b'\in D\), the
edge symbol \(E_{d_b,d_{b'}}\) is interpreted as \(E\cap(D_b\times D_{b'})\). Each unary
relation \(U\) of \(\mathbb G\) gives the relation \(U\cap D_b\) on sort \(d_b\), so every subset of each sort is a basic unary relation. Figure~\ref{fig:restrictloop} shows \(\mathbb G^-\).
\end{example}

\paragraph{The general reduction.}
In general, a list need not be closed under the polymorphisms of \(\B\), and restricting a sort
to such a list can destroy the \kk\ chain (Example~\ref{ex:retract}). By
Lemma~\ref{lem:reduce}, the set \(A_x\) is closed, but its image \(G_x(A_x)\) need not be.
Instead of restricting the polymorphisms to \(G_x(A_x)\), we therefore apply them on \(A_x\)
and postcompose with \(G_x\), which maps \(A_x\) onto \(G_x(A_x)\), as we postcomposed with
\(q_i(c,-)\) in Lemma~\ref{lem:liftpoly}. For this, each sort of the
new structure records a set and a map.

The new structure should be smaller than \(\B\): sort \(i\) is replaced by smaller sorts, and
the larger sorts should stay as they are. By Lemma~\ref{lem:reduce}(iii), \(G\) is the
identity outside the \(q\)-active sorts. We therefore take \(i\) of maximum size among the
\(q\)-active sorts. Then \(G_x=\id\) for every variable \(x\) of a sort larger than \(|B_i|\).

\begin{definition}[The restricted template]
For $i \in S$, the structure \(\R_i\) has as sorts all triples \(\sigma=(s,A,p)\) such that \(s\in S\), the set
\(\varnothing\ne A\subseteq B_s\) is closed under the polymorphisms of \(\B\), and
\(p\colon B_s\to B_s\) satisfies \(p\circ p=p\) and \(p(A)\subseteq A\), and such that
\begin{itemize}
\item \(|p(A)|<|B_i|\) if \(s=i\), and
\item \(A=B_s\) if \(s\ne i\), and moreover \(p=\id\) if \(|B_s|>|B_i|\).
\end{itemize}
The domain of \(\sigma\) is \(p(A)\). The sort \(\sigma\) is meant for a variable \(x\) of sort
\(s\), with \(A=A_x\) and \(p=G_x\).
For \(i\) of maximum size among the \(q\)-active sorts, Lemma~\ref{lem:reduce} ensures these conditions provided that \(A_x\ne\varnothing\). 
For \(R\in\tau\) of type \((s_1,\ldots,s_r)\) and sorts \(\sigma_l=(s_l,A_l,p_l)\), the
structure \(\R_i\) has a symbol \(R_{\boldsymbol\sigma}\) if
\begin{equation}\label{eq:compatible}
            (p_1,\ldots,p_r)(R^\B)\subseteq R^\B,
\end{equation}
interpreted as \(R^\B\cap(p_1(A_1)\times\cdots\times p_r(A_r))\). 
\end{definition} 

By~\eqref{eq:rep}, the
components of a replacement at the variables of a fact satisfy~\eqref{eq:compatible}. Note that
\(\R_i\) depends only on \(\B\) and \(i\).
The reason for recording the maps \(p\) in the
definition of the restricted template is the following
lemma.

\begin{lemma}\label{lem:restricted}
Let \(f\) be an \(n\)-ary polymorphism
of \(\B\). Then
\begin{equation}\label{eq:restricted}
 f^{\downarrow}_\sigma(\boldsymbol u)
   :=p(f_s(\boldsymbol u))
 \qquad
 (\sigma=(s,A,p),\ \boldsymbol u\in p(A)^n)
\end{equation}
defines a polymorphism
\(f^\downarrow\) of \(\R_i\).
If \(d_0,\ldots,d_n\) form a \kk\ chain of
polymorphisms of \(\B\), then
\(d_0^\downarrow,\ldots,d_n^\downarrow\) form a
\kk\ chain of polymorphisms of \(\R_i\).
\end{lemma}

\begin{proof}
Since \(p(A)\subseteq A\) and \(A\) is closed
under \(f_s\), we have \(f_s(\boldsymbol u)\in A\).
Hence, \(p(f_s(\boldsymbol u))\in p(A)\).
To see that \(f^\downarrow\) preserves
\(R_{\boldsymbol\sigma}\), apply \(f\) to \(n\) tuples
of this relation. The resulting tuple belongs to \(R^\B\).
Applying the maps \(p_1,\ldots,p_r\) to its respective
coordinates yields another tuple of \(R^\B\)
by~\eqref{eq:compatible}, which now belongs to
\(R_{\boldsymbol\sigma}^{\R_i}\). Finally, the identities of the \kk\ chain
are preserved for the same reason as in the proof
of Lemma~\ref{lem:liftpoly}.
\end{proof}

\begin{example}[Why arbitrary lists can change the problem]\label{ex:retract}
Let \(B=\{0,1\}^3\) and take all singleton relations and the nine
binary relations \(R_{ij}(x,y)\) defined by \(x_i=y_j\), for
\(1\le i,j\le3\). Coordinatewise majority is a polymorphism, so
\(\B\) has bounded pathwidth duality. Consider the list
\[
                  L=\{000,011,101,110\}.
\]
It is not closed under this operation, since the majority of its
three nonzero elements is \(111\). In fact adjoining just \(L\) as
a unary relation makes \(\Lin_2\) pp-constructible. The formula
\(R_{12}(x,x)\land R_{13}(x,x)\) restricts \(x\) to the constant
triples \(000,111\). With this restriction on each of \(x,y,z\), the formula
\[
 \exists u\,\bigl(L(u)\land R_{11}(u,x)\land R_{21}(u,y)
                           \land R_{31}(u,z)\bigr)
\]
expresses even parity. Both singleton relations are already available.
Inclusion and a retraction onto the constant triples give the
one-dimensional pp-construction. By
Theorem~\ref{th:necessary} the expansion has no bounded pathwidth
duality. This is why the sorts of \(\R_i\) record the map \(p\): by~\eqref{eq:restricted}, we
postcompose every operation with \(p\) instead of restricting it to the list \(p(A)\).
\end{example}

\subsection{Transferring bounded pathwidth}\label{sec:glue}

We can now say how \(q\)-replacements drive the induction. The next proposition reduces bounded
pathwidth duality of \(\B\) to that of two structures, the replacement template \(\J_q(\B)\) and
the restricted structure \(\R_i\). In Section~\ref{sec:strategy} we choose \(q\) such that both
are simpler than \(\B\), so that the induction applies to them.

\begin{figure}
\centering
\begin{tikzpicture}[>=stealth,
    num/.style={circle,draw,solid,thin,inner sep=.5pt,font=\tiny},
    pass/.style={->,densely dotted,thick},
    build/.style={->,decorate,decoration={snake,amplitude=.4mm,segment length=2mm,
                  post length=1.5mm}}]
\node (Ps) at (0,2.2) {\(\PP^*\)};
\node (I)  at (3,2.2) {\(\I\)};
\node (B)  at (6,2.2) {\(\B\)};
\node (Pd) at (0,0) {\(\PP^{\downarrow}\)};
\node (Id) at (3,0) {\(\I^{\downarrow}\)};
\node (Bd) at (6,0) {\(\R_i\)};
\node[num] at (-.3,2.5) {4};
\node[num] at (2.7,2.5) {1};
\node[num] at (-.3,.3) {3};
\node[num] at (2.7,.3) {2};
\node[anchor=east,font=\scriptsize] at (-.5,2.2) {\(\operatorname{pw}\le t+j+1\)};
\node[anchor=east,font=\scriptsize] at (-.5,0) {\(\operatorname{pw}\le t\)};
\draw[->] (Ps) -- node[above,font=\small] {\(e^*\)} (I);
\draw[->] (Pd) -- node[above,font=\small] {\(e\)} (Id);
\draw[build] (Pd) -- node[right=1pt,font=\scriptsize,align=left] {attach\\\(\QQ_{e(y)}\)} (Ps);
\draw[build] (I) -- node[right=1pt,font=\scriptsize,align=left] {restrict \(x\)\\to \(G_x(A_x)\)} (Id);
\draw[build] (B) -- node[right=1pt,font=\scriptsize,align=left] {sorts\\\((s,A,p)\)} (Bd);
\draw[pass] (I) -- node[below,font=\scriptsize] {\(t+j+1\)} (B);
\draw[pass] (Id) -- node[below,font=\scriptsize] {\(t\)} node[above=3pt,num] {7} (Bd);
\draw[->,dashed] (Ps) to[bend left=28] node[above,font=\small] (l5) {\(g\)} (B);
\node[num,anchor=west] at ([xshift=2pt]l5.east) {5};
\draw[->,dashed] (Pd) to[bend right=28] node[below,font=\small] {\(y\mapsto G_{e(y)}(g(y))\)}
                 node[above=3pt,num] {6} (Bd);
\begin{scope}[xshift=8.85cm,yshift=.05cm]
\draw[dashed,rounded corners] (-.55,-.35) rectangle (4.25,2.35);
\node[anchor=south west] at (-.55,2.35) {\(\PP^*\)};
\draw (1.6,1.65) ellipse (2 and .5);
\node at (3.95,1.65) {\(\PP\)};
\foreach \x in {.1,1.1,2.1}{\fill (\x,1.85) circle (1.3pt);}
\foreach \x/\l in {.6/1,1.6/2,2.6/3}{
  \draw (\x,.8) ellipse (.27 and .55);
  \fill (\x,1.35) circle (1.6pt);
  \node[font=\scriptsize,anchor=south west] at (\x+.02,1.36) {\(y_\l\)};
  \node[font=\scriptsize] at (\x,0) {\(\QQ_{e(y_\l)}\)};
}
\end{scope}
\end{tikzpicture}
\caption{
An illustration for the proof of Proposition~\ref{prop:transfer}. 
The numbers indicate the order in which the objects are relevant in the proof.
Solid and dashed arrows represent homomorphisms.
Solid arrows indicate homomorphisms to the instances
\(\I\) and \(\I^\downarrow\), and dashed arrows indicate
homomorphisms to the respective templates \(\B\) and
\(\R_i\), i.e., solutions. Wiggly arrows show how one
structure arises from another.
A dotted arrow labelled \(k\)
means that every structure of pathwidth at most \(k\) mapping to the
instance also maps to the template. 
}
\label{fig:transfer}
\end{figure}
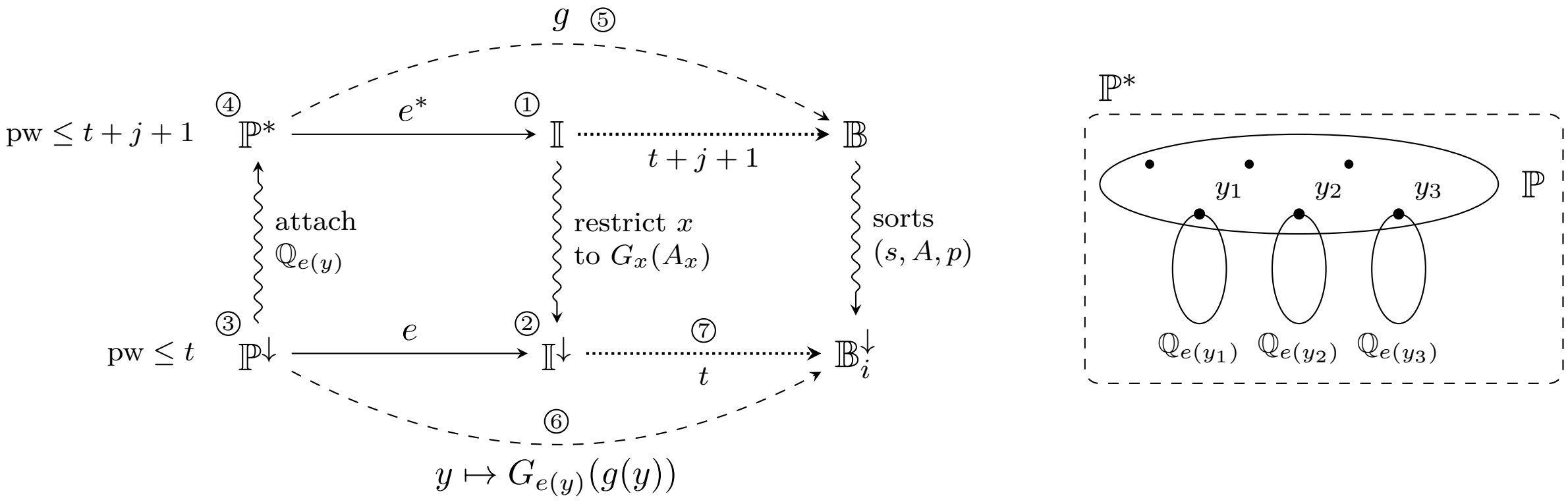

\begin{proposition}\label{prop:transfer}
Let 
\(i\) be of maximum size among the \(q\)-active sorts. If \(\rlift\) has
\(j\)-pathwidth duality and \(\R_i\) has \(t\)-pathwidth duality, then \(\B\) has
\((t+j+1)\)-pathwidth duality. If \(\B\) is conservative, the same holds for any
\(q\)-active sort \(i\), with \(\J_q^+(\B)\) in place of \(\rlift\) and \(\B_i^-\) in place of
\(\R_i\).
\end{proposition}
\begin{proof}
Let \(\I\) be an instance such that no obstruction for \(\B\)
of pathwidth at most \(t+j+1\) maps homomorphically to \(\I\).
We show that \(\I\) has a solution. Figure~\ref{fig:transfer} shows the objects of the proof.

\emph{The restricted instance.} Take \(G\) and the sets \(A_x\) from Lemma~\ref{lem:reduce}.
For \(x\in I_i\), the structure \(\QQ_x\) maps homomorphically
to \(\I\) and has pathwidth at most \(j+1\). Hence it has a solution,
so \(A_x\ne\varnothing\). Let \(\I^{\downarrow}\) be the instance of \(\R_i\) in which each
variable \(x\in I_s\) has the sort \(\sigma_x:=(s,A_x,G_x)\) and each fact \(R(x_1,\ldots,x_r)\)
of \(\I\) becomes the fact \(R_{\sigma_{x_1},\ldots,\sigma_{x_r}}(x_1,\ldots,x_r)\). By
Lemma~\ref{lem:reduce}, each \(\sigma_x\) is a sort of \(\R_i\), and by~\eqref{eq:rep} the symbol
of each new fact exists. The solutions of \(\I^{\downarrow}\) are the solutions of \(\I\) that
map every variable \(x\) into \(G_x(A_x)\). 
It therefore suffices to show that
\(\I^{\downarrow}\to\R_i\).
Since \(\R_i\) has \(t\)-pathwidth duality,
it suffices to show that, for every structure
\(\PP^{\downarrow}\) of pathwidth at most \(t\),
\[
  \PP^{\downarrow}\to\I^{\downarrow}
  \quad\Longrightarrow\quad
  \PP^{\downarrow}\to\R_i.
\]

\emph{Attaching the rooted tests.} Fix such a homomorphism
\(e\colon\PP^{\downarrow}\to\I^{\downarrow}\) and a path decomposition
of \(\PP^{\downarrow}\) of width at most \(t\). Replacing each sort
\(\sigma\) by its first component and each symbol \(R_{\boldsymbol\sigma}\)
by \(R\) gives a homomorphism \(e\colon\PP\to\I\), and the same bags
form a path decomposition of \(\PP\). At every variable \(y\) of \(\PP\) of sort \(i\), attach a fresh copy of
\(\QQ_{e(y)}\) by identifying its root with \(y\). On each copy choose
a homomorphism to \(\I\) sending its root to \(e(y)\). Together with \(e\),
these maps define a homomorphism \(e^*\colon\PP^*\to\I\) from the
resulting structure \(\PP^*\).

To obtain a path decomposition of \(\PP^*\), choose for each attached copy a bag \(X\)
of \(\PP\) containing \(y\), and insert the bags of the copy, each united with \(X\), directly
after \(X\). Copies attached at the same bag are inserted one after the other. Every variable of
\(X\) lies in all inserted bags, and every new variable occurs only in the bags of its own copy,
so the bags containing a variable still form an interval. Since \(y\) lies in \(X\) and in every
bag of the copy, each inserted bag has at most \((t+1)+(j+2)-1=t+j+2\) elements. Hence, \(\operatorname{pw}(\PP^*)\le t+j+1\).

\emph{Constructing a solution of \(\PP^{\downarrow}\).}
Since \(\operatorname{pw}(\PP^*)\le t+j+1\) and
\(e^*\colon\PP^*\to\I\) is a homomorphism, the choice
of \(\I\) implies that \(\PP^*\) is not an obstruction
for \(\B\). Hence there exists a homomorphism
\(g\colon\PP^*\to\B\). 
For every variable \(y\)
of \(\PP\) of sort \(i\), the restriction of \(g\) to the copy of \(\QQ_{e(y)}\) is a solution
with root value \(g(y)\), so \(g(y)\in A_{e(y)}\). For the other variables this holds trivially.
By Lemma~\ref{lem:action}, the assignment \(y\mapsto G_{e(y)}(g(y))\) solves \(\PP\). Its value
at \(y\) lies in \(G_{e(y)}(A_{e(y)})\), which is the domain of the sort of \(y\) in
\(\PP^{\downarrow}\). Hence it solves \(\PP^{\downarrow}\). So \(\I^{\downarrow}\) has a
solution, and this is also a solution of \(\I\).

\emph{The conservative case.} The duality of \(\J_q^+(\B)\) passes to its reduct \(\rlift\) by
Section~\ref{sec:obstructions}. Instead of \(\I^{\downarrow}\), use the instance of \(\B_i^-\) in
which each \(x\in I_i\) gets a list of size \(|B_i|-1\) containing \(G_x(A_x)\), and all other
variables keep their sort. The argument above only used that the solutions of the restricted
instance are the solutions of \(\I\) whose value at each \(x\) lies in a set containing
\(G_x(A_x)\). Since the sorts \(s\ne i\) of \(\B_i^-\) keep their full domains, \(i\) need not be
of maximum size among the \(q\)-active sorts.
\end{proof}

\begin{example}
Let \(q\) be the single-arrow polymorphism of \(\mathbb G\) from Figure~\ref{fig:moves}, and
apply Proposition~\ref{prop:transfer} to the single sort of \(\mathbb G\), which is \(q\)-active. The replacement template 
\(\J_q^+(\mathbb G)\) in Figure~\ref{fig:auxloop} has a majority polymorphism. Take the unique
majority operation on sort \(2\), whose domain is \(\{2,3\}\), and the unique ternary
operation on each singleton sort. These operations preserve \(E_{22}\), which is the order
\(2\le3\), every other edge relation, which is a full product, and all unary relations.
Hence \(\J_q^+(\mathbb G)\) has bounded pathwidth duality by Corollary~\ref{lem:nu}.
The structure \(\mathbb G^-\) inherits the pair condition from \(\mathbb G\), and all its sorts
have at most three elements, so the induction in Section~\ref{sec:conservative} gives it bounded
pathwidth duality. Proposition~\ref{prop:transfer} then gives bounded pathwidth duality for
\(\mathbb G\). Here the replacement template has smaller sorts than \(\mathbb G\), as does \(\mathbb G^-\), which
replaces the single sort of \(\mathbb G\) by sorts with three elements.
Appendix~\ref{sec:phases} gives an example in which the replacement template keeps a sort of maximum
size.
\end{example}

\section{The induction strategy}\label{sec:strategy}

The key question in our proof is how to choose a binary
polymorphism \(q\) that allows us to reduce the sizes of the
domains. There are two competing requirements.
On the one hand, we would like to have as much freedom as
possible when replacing values by other values. On the other
hand, we would like the problem of finding such replacements
to be easier than the original problem.

To illustrate this, consider the two projections. Recall that
in a \(q\)-replacement, a value \(a\) of sort \(i\) may only
be replaced by an element of 
$q(a,B_i)$.
If \(q=\pi_1\), all these sets are singletons. Finding a
\(q\)-replacement is then trivial, but the only replacement
we obtain is the identity, which is of no use for reducing
domains. At the other extreme, if \(q=\pi_2\), we impose no
restriction whatsoever on the replacements, but the problem
of finding them involves domains just as large as those of
the original problem.

What do we have to achieve with our choice of \(q\)?
Recall that reducing the domains of the variables of
a sort \(i\) gives rise to two new constraint satisfaction
problems. One is the problem of finding suitable
\(q\)-replacements. The other is the original problem
with the domains of the variables restricted according
to the outcome of the first problem.
By Proposition~\ref{prop:transfer}, it suffices to
establish bounded pathwidth duality for the templates
of both problems.

For the restricted template \(\R_i\) (or \(\B_i^-\)
in the conservative case), progress is easy to see:
sort \(i\) is replaced by sorts with strictly smaller
domains. For the replacement template \(\rlift\)
(or \(\J_q^+(\B)\)), however, progress is less clear.
Ideally, we would like to find a binary polymorphism
\(q\) with an arrow such that every set
\[
  B^q_{s,c} = q_s(c,B_s)
\]
has fewer than \(k:=\max_s |B_s|\) elements.
If we cannot find such a polymorphism, then we can make progress
by gaining a polymorphism satisfying a weak form of
near-unanimity.

\begin{definition}\label{def:nua}
Let \(\B\) be a many-sorted structure, let \(s\in S\) and \(a\in B_s\), and let \(n\ge3\).
An \(n\)-ary polymorphism \(f\) of \(\B\) satisfies \emph{NU through \(a\in B_s\)} if, for all
\(x,y\in B_s\) with \(x=a\) or \(y=a\),
\[f_s(y,x,\ldots,x)=f_s(x,y,x,\ldots,x)=\cdots=f_s(x,\ldots,x,y)=x.
\]
\end{definition}

For \(n=3\) this means that \(f_s\) acts as majority on every pair in \(B_s\) containing \(a\).
For \(n>3\) such pairs need not be closed under \(f_s\).

\begin{lemma}\label{lem:small-minors}
Suppose that a polymorphism \(f\) of \(\B\) satisfies NU through
\(a\in B_s\), where \(|B_s|>1\). Then 
\(h(x,y) := f(x,\ldots,x,y,x,\ldots,x)\) 
satisfies \(h_s(x,B_s)\subsetneq B_s\) for all \(x\in B_s\).
\end{lemma}
\begin{proof}
By Definition~\ref{def:nua} and idempotence,
for every $y \in B_s$ 
\begin{equation}\label{eq:minor}
 h_s(a,y)=a,\qquad h_s(x,a)=h_s(x,x)=x.
\end{equation}
Thus \(h_s(x,-)\) is constant if \(x=a\) and identifies \(a\)
and \(x\) otherwise.
\end{proof}

For \(k>1\) we seek a binary polymorphism \(q\) with an arrow satisfying
\eqref{eq:abs}. Its \emph{moved set} \(M(q)\)
consists of all triples \((s,c,d)\) with \(c\arrowof{q}d\) in sort \(s\).

\begin{definition}\label{def:eps}
Put \(\varepsilon=0\) if a single polymorphism of \(\B\) satisfies
NU through some \(a_s\in B_s\) in each sort \(s\) of maximum
size \(k\), 
and \(\varepsilon=1\) otherwise.
\end{definition}

\begin{enumerate}[label=\textup{(\arabic*)},ref=\arabic*]
\item\label{step:shrink} If \(\varepsilon=0\), we want
\(|B^q_{s,c}|<k\) for all \(s,c\). The minors of a witness
to \(\varepsilon=0\) give this bound by Lemma~\ref{lem:small-minors},
but might equal \(\pi_1\) or fail~\eqref{eq:abs}.
\item\label{step:tags} If \(\varepsilon=1\), we seek a single polymorphism of the replacement
template that satisfies NU through \(c\in B_{i,c}\) for every sort \((i,c)\) of size \(k\). If the
replacement template still has a sort of size \(k\), this polymorphism witnesses \(\varepsilon=0\)
for it, so Step~\eqref{step:shrink} decreases \(k\) at the next passage to a replacement template,
unless we reach the base case first.
\end{enumerate}

Step~\eqref{step:tags} may increase the number \(n_\ell\) of sorts
of size \(\ell\) (Appendix~\ref{sec:phases}). We therefore order
the \emph{induction vectors}
\begin{equation}\label{eq:vector}
 (k,\varepsilon,n_k,n_{k-1},\ldots,n_2)
\end{equation}
lexicographically. This order is well-founded since \(k\)
determines the length.

\begin{lemma}\label{lem:progress}
Let \(q\) be a binary polymorphism satisfying~\eqref{eq:abs}
and let \(i\) have maximum size among its $q$-active sorts.
Then \(\R_i\) has a smaller induction vector than \(\B\).
So does \(\rlift\) if all its sorts have size less than \(k\)
or if \(\varepsilon\) drops from \(1\) to \(0\).
For conservative \(\B\) the same holds with \(\B_i^-\) and
\(\J_q^+(\B)\), respectively, for any $q$-active sort \(i\).
\end{lemma}
\begin{proof}
Since \(B^q_{s,c}\subseteq B_s\), the first two entries settle
the claim for either replacement template.

Put \(m=|B_i|\). In \(\R_i\) all copies of
\(i\) have size less than \(m\). Every other sort \(s\) has
exactly one copy of its original size, since an idempotent
surjection is the identity. For \(|B_s|>m\) this is the only copy.
Thus \(n_m\) drops by one and all larger counts stay fixed.
If \(k\) is unchanged, all sorts of size \(k\) have \(p=\id\),
so any witness to \(\varepsilon=0\) carries over by
Lemma~\ref{lem:restricted}. For \(\B_i^-\) the same argument
applies by restriction.
\end{proof}

Readers interested only in the general proof
(Sections~\ref{sec:choice}--\ref{sec:induction}) may skip the
conservative case in Section~\ref{sec:conservative}.
\section{The conservative case}\label{sec:conservative}
We first illustrate the induction strategy in the setting
of conservative templates. Besides establishing
Theorem~\ref{th:conservative}, this will allow us to introduce
some of the main ideas of the general proof in a setting
where the algebraic arguments are considerably simpler. In particular, a conservative binary operation is completely
determined by its moved set. This observation will allow us
to exploit the minimality of the moved set in a rather
elementary way. In the general case, obtaining similar
conclusions requires substantially more work.

We prove Theorem~\ref{th:conservative} independently of
Theorem~\ref{th:main}. We first prove
\ref{item:local}\(\Rightarrow\)\ref{item:pair}, and then carry out the induction to prove
\ref{item:pair}\(\Rightarrow\)\ref{item:pw}.

\subsection{Failure of the pair condition}

For the implication \ref{item:local}\(\Rightarrow\)\ref{item:pair} of
Theorem~\ref{th:conservative}, we show that if the pair condition fails on a single pair, then
\(\Horn\) or \(\Lin_2\) is already pp-definable on this pair. A clone is a set of operations
containing the projections and closed under composition. We use the following two facts.

\begin{theorem}[Finite preservation theorem {\cite[Section~3, Theorems~2 and~3]{Geiger}}]\label{th:geiger}
A nonempty relation on the domain of a finite relational structure \(\B\) is pp-definable in \(\B\) if and
only if every polymorphism of \(\B\) preserves it.
\end{theorem}

\begin{theorem}[Post's lattice {\cite[Figure~1 and Table~1]{ABISV}}]\label{th:post}
Let \(\mathcal C\) be a clone of idempotent operations on \(\{0,1\}\). If \(\mathcal C\) contains none of
\(\Maj,p,\pd\), it is the projection clone or the clone generated by one of \(\land\), \(\lor\), \(x+y+z\bmod 2\).
\end{theorem}

\begin{lemma}\label{lem:bool}
Let \(\B\) be a finite structure with all singleton relations, and let \(\{c,d\}\subseteq B\) be a pair that is a basic unary relation. Suppose the pair condition fails on \(\{c,d\}\). For some labelling of \(c,d\) by \(0,1\), the basic relations of \(\Horn\) or those of \(\Lin_2\),
supported on \(\{c,d\}\), are pp-definable in \(\B\).
\end{lemma}
\begin{proof}
Consider the clone \(\mathcal C=\{f|_{\{c,d\}}:f\in\Pol(\B)\}\) of restrictions of polymorphisms of all arities.
Every polymorphism preserves the unary relation \(\{c,d\}\) as well as the singletons, so restriction commutes with composition and \(\mathcal
C\) is idempotent. By Theorem~\ref{th:post}, after reversing the order on \(\{c,d\}\) if necessary, \(\mathcal
C\) is contained in the clone generated by \(\land\) or in the one generated by \(x+y+z\bmod 2\). In the
first case every operation in \(\mathcal C\) preserves the basic relations of \(\Horn\). In the second
case every operation preserves the zero-sum relation and both singletons. Since these relations have all their tuples in \(\{c,d\}\),
the corresponding relations on \(B\) are preserved by every polymorphism of \(\B\). Apply
Theorem~\ref{th:geiger}.
\end{proof}

Conversely, any pp-definitions of the indicated relations supported
on \(\{c,d\}\) give a one-dimensional pp-power on \(B\). The inclusion of
\(\{c,d\}\) and any retraction of \(B\) onto \(\{c,d\}\) witness homomorphic
equivalence. In particular there is no need for a higher-dimensional
construction to obtain hardness when the pair condition fails.

\subsection{From local to global near-unanimity}
\label{sec:local-nu}
If \(\B\) has no NU polymorphism, then every polymorphism
of arity at least three fails the NU identities on some
pair. In the conservative case, we can choose the same
pair for all these polymorphisms. This observation will be useful in the induction step.

The following observation is an immediate consequence
of a lemma of Mar\'oti~\cite[Lemma~3.10]{MarotiNU}.
A related result for conservative structures is
Bulatov's Three Operations
Proposition~\cite[Proposition~3.1]{Bulatov}.
We include the short proof for convenience.

\begin{lemma}\label{lem:local-nu}
Let \(\B\) be a finite conservative many-sorted structure.
Then \(\B\) has an NU polymorphism if and only if every
pair of \(\B\) admits local near-unanimity.
\end{lemma}
\begin{proof}
The forward implication follows from conservativity.
For the converse, we combine witnesses for local
near-unanimity using  
the \emph{star composition}~\cite[Definition~3.9]{MarotiNU}
(see also~\cite[Section~3.1]{BK}).
For polymorphisms \(f,g\) of arities \(m,n\), respectively,
put
\[
  (f\star g)((b_{ij})) :=
  f\bigl(g(b_{11},\ldots,b_{1n}),\ldots,
         g(b_{m1},\ldots,b_{mn})\bigr).
\]
We claim that \(f\star g\) satisfies the NU identities
on every pair on which at least one of \(f,g\) does.

Suppose that one entry of the matrix is \(a\) and
all others are \(b\). If \(g\) witnesses local NU on
\(\{a,b\}\), then every row gives \(b\).
If \(f\) witnesses local NU on \(\{a,b\}\), then all
but at most one row give \(b\), and the exceptional
row gives \(a\) or \(b\) by conservativity.
In either case the result is \(b\).

Iterating this construction over the finitely many
pairs in all sorts gives an NU polymorphism.
If there are no pairs, a ternary projection suffices.
\end{proof}

\subsection{Choosing the arrows}
Which binary polymorphism \(q\) should we choose for
the replacement construction? Recall that we need \(q\)
to have at least one arrow, so that we can reduce the
domain of a variable. At the same time, we would like
the replacement template \(\J_q^+(\B)\) to be simpler
than \(\B\). The difficulty is that some of its sorts
might still have the maximum size of a sort of \(\B\).

Our aim in this subsection and the next is to show that,
even in this situation, we can gain something: a single
polymorphism of the replacement template that satisfies
NU through the tag \(c\) for every sort \((i,c)\). As explained in
Section~\ref{sec:strategy}, this suffices to decrease
the maximum size in the next application of the
replacement construction.

Recall that the elements of the sort \((i,c)\) of the
replacement template are precisely the tag \(c\) and
the targets of the arrows of \(q\) starting at \(c\).
We are therefore interested in how ternary polymorphisms
of \(\B\) act on pairs \(\{c,d\}\) with
\(c\arrowof{q}d\). The pair condition gives us a
polymorphism for each such pair separately. How can we
obtain a single polymorphism that works for all of
them simultaneously? The idea is to choose \(q\) with an inclusion-minimal
nonempty moved set. We will see that, with this
choice, the behaviour of any ternary polymorphism
on one arrow of \(q\) determines its behaviour on
every other arrow of \(q\).

Let \(\Omega\) consist of all triples \((i,c,d)\) with \(i\in S\) and \(c,d\in B_i\) distinct, and let
\(A^{\mathrm{op}}=\{(i,d,c):(i,c,d)\in A\}\) for \(A\subseteq\Omega\).
Call \(M(q)\) \emph{asymmetric} if \(M(q)\cap M(q)^{\mathrm{op}}=\varnothing\).
In that case \(q_i(c,d)=q_i(d,c)=d\) for every arrow \(c\arrowof{q} d\).
For a binary polymorphism \(f\), write \(f^{\mathrm{op}}(x,y)=f(y,x)\) sortwise, with \(x,y\in B_i\) in sort \(i\in S\).

\begin{lemma}\label{lem:moves}
For binary polymorphisms \(f,g\) of a conservative structure we have
\[
 M(f(x,g(x,y)))=M(f)\cap M(g),\qquad
 M(f^{\mathrm{op}})=\Omega\setminus M(f)^{\mathrm{op}}.
\]
In particular \(M(f(x,f(y,x)))=M(f)\setminus M(f)^{\mathrm{op}}\) is asymmetric.
\end{lemma}
\begin{proof}
Fix \((i,c,d)\in\Omega\). On the input \((c,d)\), the composite returns \(d\) precisely when \(g(c,d)=d=f(c,d)\).
Also \(f(d,c)=d\) precisely when \(d\arrowof{f} c\) is absent. Both assertions use conservativity.
\end{proof}

\begin{lemma}\label{lem:choose}
Let \(\B\) be a finite conservative many-sorted structure with a sort of size at least two, satisfying
the pair condition. Let \(q\) be a binary polymorphism of \(\B\) whose moved set is
inclusion-minimal among the nonempty moved sets of binary polymorphisms of \(\B\).
Then there is a ternary polymorphism \(t\) such that, on every arrow \(c\arrowof{q} d\),
\begin{equation}\label{eq:t}
                    t(c,c,d)=t(c,d,c)=c,\qquad t(c,d,d)=d .
\end{equation}
\end{lemma}
\begin{proof}
Choose an arrow \(c\arrowof{q}d\) and order its pair by \(c<d\).
Let \(g\) witness the pair condition there. If \(g\) acts as majority or as \(p\)
in this order, take \(t=g\). Otherwise \(g\) acts as \(\pd\), so \(g(y,z,z)=y\land z\)
on this pair. Define the polymorphism \(t(x,y,z)=q(x,g(y,z,z))\). Then
\[
 t(c,c,d)=q(c,c)=c,\qquad t(c,d,c)=q(c,c)=c,\qquad t(c,d,d)=q(c,d)=d.
\]
In either case \(t\) satisfies~\eqref{eq:t} on the chosen arrow.

Let \(c'\arrowof{q}d'\) be another arrow, possibly in a different sort. For
\(\boldsymbol a\in\{c,d\}^3\), let \(\boldsymbol a'\in\{c',d'\}^3\) be obtained by replacing
\(c\) with \(c'\) and \(d\) with \(d'\). Since \(t\) is conservative, it suffices to show that
\(t(\boldsymbol a)=d\) if and only if \(t(\boldsymbol a')=d'\). Otherwise, after exchanging the
two arrows if necessary, some \(\boldsymbol a\) satisfies \(t(\boldsymbol a)=d\) and
\(t(\boldsymbol a')=c'\). In \(t\), substitute \(x\) at every position where \(\boldsymbol a\)
has \(c\), and \(y\) at every position where \(\boldsymbol a\) has \(d\). The resulting binary
minor \(h\) satisfies \(h(c,d)=d\) and \(h(c',d')=c'\). Hence \(c\arrowof{h}d\) and
\(\neg(c'\arrowof{h}d')\). By Lemma~\ref{lem:moves}, \(q(x,h(x,y))\) has moved set
\(M(q)\cap M(h)\). This set contains the first arrow and omits the second, contradicting the
minimality of \(M(q)\).
\end{proof}
\begin{example}
The moved set of the operation \(q\) of \(\mathbb G\) in Figure~\ref{fig:moves} consists of
the single arrow \(2\arrowof{q}3\), so it is minimal. Here we may take \(t(u,v,w)=3\) if
\(v=w=3\), and \(t(u,v,w)=u\) otherwise. Equation~\eqref{eq:t} then reads
\(t(2,2,3)=t(2,3,2)=2\) and \(t(2,3,3)=3\). Since \(t\) is conservative, it preserves every
unary relation. To see that it preserves \(E\), apply \(t\) to three edges. The output is
\(3\) exactly when the first input is \(3\) or the other two inputs are both \(3\). Since the
only out-neighbour of \(3\) is \(3\), an output tail \(3\) forces output head \(3\). If the
output head is \(3\), the output is an edge because every vertex has an edge to \(3\).
Otherwise neither output coordinate is \(3\), so \(t\) returns the first input edge.
\end{example}

\subsection{Constructing a near-unanimity through the tag}
We now want one polymorphism of \(\J_q^+(\B)\) that satisfies NU through \(c\in B_{i,c}\) for
every sort \((i,c)\). The elements of this sort other than \(c\) are the targets \(d\) of the
arrows \(c\arrowof{q}d\). Order each pair \(\{c,d\}\) by \(c<d\). Then
majority on \(\{c,d\}\) is the join of the three pairwise meets,
\((x\wedge y)\vee(y\wedge z)\vee(z\wedge x)\). If \(M(q)\) is
asymmetric, then \(q(c,d)=q(d,c)=d\), so \(q\) acts as join on these pairs. The meet comes from
\(t\): by~\eqref{eq:t}, plugging in the tag as its first argument gives the meet.

\begin{lemma}\label{lem:absorb}
Let \(q,t\) be as in Lemma~\ref{lem:choose}. Then the operations
\(s_{i,c}(u,v):=t_i(c,u,v)\), for \(i\in S\), \(c\in B_i\) and \(u,v\in B_{i,c}\), form a binary
polymorphism \(s\) of \(\rlift\) such that, for every sort \((i,c)\) and every \(d\in B_{i,c}\), 
\begin{equation}\label{eq:absorb}
                s_{i,c}(d,d)=d,\qquad s_{i,c}(c,d)=s_{i,c}(d,c)=c .
\end{equation}
\end{lemma}
\begin{proof}
On two tuples of \(R_{\boldsymbol c}\) the operation applies \(t\) to the distinguished tuple
\(\boldsymbol c\in R^\B\) and the two given tuples. The result belongs to \(R^\B\), and each entry
is in its prescribed sort by conservativity of \(t\). For \(d=c\), \eqref{eq:absorb} follows from
idempotence. For \(d\ne c\), use \(c\arrowof{q} d\) and~\eqref{eq:t}. The first equality gives preservation
of singleton relations.
\end{proof}

It remains to combine the meet \(s\) with the join \(q\). The result must be a polymorphism of
\(\J_q^+(\B)\), which contains every unary list, so it must be conservative. Note that the meet
might not be: for distinct \(u,v\ne c\), the value \(s_{i,c}(u,v)\) may be the tag $c$, which
violates conservativity. 

\begin{lemma}\label{lem:conspoint}
Let \(q\) be as in Lemma~\ref{lem:choose}. If \(M(q)\) is asymmetric, then \(\J_q^+(\B)\) has
a polymorphism that satisfies NU through \(c\in B_{i,c}\) for every sort \((i,c)\).
\end{lemma}
\begin{proof}
Choose \(N\ge3\) greater than every \(|B_{i,c}\setminus\{c\}|\). For \(i\in S\), \(c\in B_i\),
and \(x_1,\ldots,x_N\in B_{i,c}\), list the pairs of indices \(1\le\ell<m\le N\) in
lexicographic order as \((\ell_1,m_1),\ldots,(\ell_K,m_K)\), where \(K=\binom N2\). Put
\(v_j=s_{i,c}(x_{\ell_j},x_{m_j})\), \(u_1=v_1\), and \(u_j=q_i(u_{j-1},v_j)\) for
\(2\le j\le K\), and set \(f_{i,c}(x_1,\ldots,x_N)=u_K\) as in Figure~\ref{fig:nu-fold}.

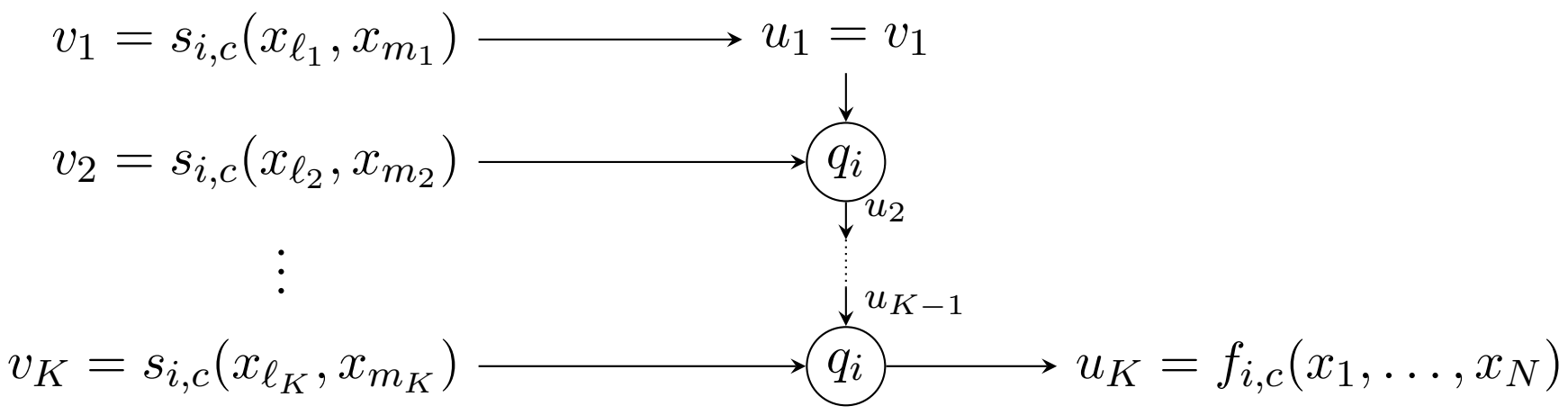
\begin{figure}
\centering
\begin{tikzpicture}[>=stealth,
    val/.style={anchor=east},gate/.style={circle,draw,inner sep=2pt}]
\node[val] (v1) at (0,0) {\(v_1=s_{i,c}(x_{\ell_1},x_{m_1})\)};
\node[val] (v2) at (0,-.9) {\(v_2=s_{i,c}(x_{\ell_2},x_{m_2})\)};
\node at (-1.45,-1.6) {\(\vdots\)};
\node[val] (vK) at (0,-2.4) {\(v_K=s_{i,c}(x_{\ell_K},x_{m_K})\)};
\node (u1) at (2.7,0) {\(u_1=v_1\)};
\node[gate] (q2) at (2.7,-.9) {\(q_i\)};
\node[gate] (qK) at (2.7,-2.4) {\(q_i\)};
\draw[->] (v1)--(u1);
\draw[->] (v2)--(q2);
\draw[->] (u1)--(q2);
\draw[->] (q2)--node[right,pos=.22] {\(\scriptstyle u_2\)} (2.7,-1.47);
\draw[densely dotted] (2.7,-1.47)--(2.7,-1.82);
\draw[->] (2.7,-1.82)--node[right,pos=.45] {\(\scriptstyle u_{K-1}\)} (qK);
\draw[->] (vK)--(qK);
\draw[->] (qK)--(4.25,-2.4) node[right] {\(u_K=f_{i,c}(x_1,\ldots,x_N)\)};
\end{tikzpicture}
\caption{Construction of \(f_{i,c}\). The left column ranges over all
\(\binom{N}{2}\) pairs of input positions. Each application of \(q_i\) combines the
next \(v_j\) with the preceding value \(u_{j-1}\).}\label{fig:nu-fold}
\end{figure}

By Lemma~\ref{lem:absorb}, \(s\) preserves every relation \(R_{\boldsymbol c}\). So does \(q\),
which restricts to a polymorphism of \(\J_q^+(\B)\) like every polymorphism of \(\B\). Hence
their composition \(f\) preserves every \(R_{\boldsymbol c}\). The remaining relations of
\(\J_q^+(\B)\) are unary and include all subsets of each sort, so it remains to show that \(f\)
is conservative, that is, \(u_K\in\{x_1,\ldots,x_N\}\).

By conservativity of \(t\) and \(q\), every \(v_j\) and \(u_j\) lies in
\(\{x_1,\ldots,x_N,c\}\). This suffices if \(c\) is among the inputs. Otherwise, by the
choice of \(N\), some \(d\ne c\) occurs twice among them, so \(v_j=s_{i,c}(d,d)=d\) for some
\(j\). Asymmetry gives \(q_i(c,e)=q_i(e,c)=e\) for every \(e\in B_{i,c}\setminus\{c\}\), so
\(q_i(u,v)=c\) only if \(u=v=c\). Hence \(u_K=c\) would force \(v_1=\cdots=v_K=c\), contradicting \(v_j=d\ne c\).
Therefore \(u_K\ne c\).

For \(d\in B_{i,c}\setminus\{c\}\), order \(\{c,d\}\) by \(c<d\). By~\eqref{eq:absorb},
\(s_{i,c}\) acts as the meet on this pair, and by asymmetry \(q_i\) acts as the join. Hence
\(f_{i,c}\) is the join of the meets of all pairs of inputs, so it returns \(d\) exactly when
at least two inputs equal \(d\). Since \(N\ge3\), this gives the near-unanimity identities on
\(\{c,d\}\).
\end{proof}

\subsection{Completing the conservative case}

We can now carry out the induction of Section~\ref{sec:strategy} for conservative structures.

\begin{theorem}\label{th:typedpair}
Every finite conservative many-sorted structure of finite signature that satisfies the pair
condition has bounded pathwidth duality.
\end{theorem}

\begin{proof}
We induct on~\eqref{eq:vector}.
If \(\B\) has an NU polymorphism,
Corollary~\ref{lem:nu} applies.
Otherwise, by Lemma~\ref{lem:local-nu}, we may fix
a pair \(\{c,d\}\) in some sort \(a\) that does not
admit local near-unanimity.

\emph{Case \(\varepsilon=0\).}
Let \(f\) witness \(\varepsilon=0\). Since \(f_a\) is conservative
and fails NU on \(\{c,d\}\), after exchanging \(c,d\) if necessary
we obtain a minor \(q(x,y)=f(x,\ldots,x,y,x,\ldots,x)\) with
\(q_a(c,d)=d\). By Lemma~\ref{lem:small-minors},
\(|B^q_{s,b}|<k\) whenever \(|B_s|=k\). For smaller sorts
this holds automatically.

\emph{Case \(\varepsilon=1\).}
The pair witness \(g\) on \(\{c,d\}\) cannot be majority.
After exchanging \(c,d\) if necessary, it acts as \(p\) for
\(c<d\). Thus \(f(x,y)=g(x,y,y)\) acts as join on this pair.
By Lemma~\ref{lem:moves}, \(u(x,y)=f(x,f(y,x))\) has asymmetric
moved set containing \(c\arrowof{u}d\). Choose \(q\) with
\(\varnothing\ne M(q)\subseteq M(u)\) minimal under inclusion.
Then \(M(q)\) is asymmetric and minimal among all nonempty
moved sets. Lemma~\ref{lem:conspoint} gives the polymorphism
required in Step~\eqref{step:tags}.

In either case \(q\) satisfies~\eqref{eq:abs} by conservativity,
and if the maximum sort size stays the same in \(\J_q^+(\B)\),
then \(\varepsilon\) drops from \(1\) to \(0\).
Choose any $q$-active sort \(i\). By Lemma~\ref{lem:progress},
both \(\B_i^-\) and \(\J_q^+(\B)\) have smaller induction vectors.
Both inherit the pair condition by restriction, so both have
bounded pathwidth duality by induction. Proposition~\ref{prop:transfer}
now gives the result.
\end{proof}

\begin{proof}[Proof of Theorem~\ref{th:conservative} and Remark~\ref{cor:three}]
Suppose all subsets of size at most three are basic unary relations.
Every ternary polymorphism \(g\) preserves \(\{u,v,w\}\), so
\(g(u,v,w)\in\{u,v,w\}\). 
Hence, \(g\) preserves every subset of \(B\), and the expansion of \(\B\) by all subsets has
the same ternary polymorphisms. Under~\ref{item:pair} this expansion is conservative and satisfies
the pair condition. Theorem~\ref{th:typedpair} gives it bounded pathwidth duality, which passes
to \(\B\) by Section~\ref{sec:obstructions}. This proves \ref{item:pair}\(\Rightarrow\)\ref{item:pw}. 
Theorem~\ref{th:dalmau} gives \ref{item:pw}\(\Rightarrow\)\ref{item:lin}.
Conversely, under \ref{item:lin} the same theorem gives bounded
pathwidth duality. The singleton relations force every endomorphism
to be the identity, so Theorem~\ref{th:necessary}(i) yields
\ref{item:lin}\(\Rightarrow\)\ref{item:kk}.
Lemma~\ref{lem:kk-boolean} gives \ref{item:kk}\(\Rightarrow\)\ref{item:pp}.
The one-dimensional construction after Lemma~\ref{lem:bool} gives
\ref{item:pp}\(\Rightarrow\)\ref{item:local}, and the lemma itself gives
\ref{item:local}\(\Rightarrow\)\ref{item:pair}. The same construction
and the reduction in Section~\ref{sec:prelim} give the claimed hardness.
\end{proof}

\section{Choosing the binary polymorphism}\label{sec:choice}
We now return to general (not necessarily conservative) structures and prove Theorem~\ref{th:typed}. Let \(\B\) have a \kk\
chain. By Corollary~\ref{lem:nu}, we may assume that it has no NU polymorphism. We follow the same
induction as in the conservative case, and again both steps begin by choosing a binary
polymorphism \(q\) that satisfies~\eqref{eq:abs} and has an arrow. This is now harder. In the
conservative case, \(q\) was determined by its moved set, and the pair condition provided a
witness on every pair. In general, \(q(c,d)\) may be a third element if \(c\arrowof{q}d\) is
absent, and instead of the pair condition we only have the \kk\ chain.  We therefore have to choose
\(q\) more carefully. We start by finding polymorphisms that satisfy~\eqref{eq:abs}.

In Step~\eqref{step:shrink}, we start from a witness \(f\) of \(\varepsilon=0\). By Lemma~\ref{lem:small-minors},
each binary minor \(h(x,y)=f(x,\ldots,x,y,x,\ldots,x)\) has maps \(h_s(x,-)\) with images of size
less than \(k\) in the sorts of size \(k\). However, \(h\) need not satisfy~\eqref{eq:abs}. We
repair this by iteration, which keeps the images small. For an idempotent binary operation \(f\),
let \(f^\omega(x,y)\) be the result of applying \(f(x,-)\) to \(y\) exactly \(k!\) times, where
\(k\) is the largest sort size.

\begin{lemma}\label{lem:omega}
Let \(f\) be an idempotent binary operation. Then \(f^\omega\) is idempotent and
satisfies~\eqref{eq:abs}. For all \(i\in S\) and \(c\in B_i\), the image of \(f^\omega_i(c,-)\) is
contained in the image of \(f_i(c,-)\). If \(f\) is a polymorphism of \(\B\), then so is
\(f^\omega\).
\end{lemma}
\begin{proof}
Let \(i\in S\) and \(c\in B_i\). The map \(h:=f^\omega_i(c,-)\) is the \(k!\)-th power of
\(f_i(c,-)\), a map on a set with at most \(k\) elements. So \(h\circ h=h\), as in the proof of
Lemma~\ref{lem:reduce}, which is~\eqref{eq:abs}. As \(k!\ge1\), the image of \(h\) is contained in
that of \(f_i(c,-)\). As \(f_i(c,c)=c\), also \(h(c)=c\), so \(f^\omega\) is idempotent. Finally,
\(f^\omega\) is obtained from \(f\) by composition, so it is a polymorphism whenever \(f\) is.
\end{proof}

In Step~\eqref{step:tags}, we want \(q\) to act as join on every pair \(\{c,d\}\) with
\(c\arrowof{q}d\), ordered by \(c<d\). As \(q(c,d)=d\), we also need \(q(d,c)=d\). This leads to
the following identities.

\begin{definition}
A binary idempotent operation $q \colon B^2 \to B$ is a \emph{partial semilattice} if for all $x,y \in B$
\begin{equation}\label{eq:ps}
    q(x,q(x,y))=q(q(x,y),x)=q(x,y).
\end{equation}
\end{definition}

In particular, \(q(c,d)=q(d,c)=d\) for every arrow \(c\arrowof{q}d\). Every partial semilattice
satisfies~\eqref{eq:abs}. 
We use the semilattice iteration lemma of
Brady~\cite[Lemma~1]{BradyBW}, based on an earlier
construction of Bulatov~\cite[Proposition~10]{BulatovGraphs}. 

\begin{lemma}\label{lem:ps}
Let \(g\) be an idempotent binary operation. Put \(h:=g^\omega\), \(u(x,y):=h(x,h(y,x))\),
and \(q:=u^\omega\). Then \(q\) is a partial semilattice. If \(g\) is a polymorphism of \(\B\),
then so is \(q\).
\end{lemma}

So the identities for partial semilattices are easy to obtain. It remains to ensure that \(q\) has an arrow. As \(q\)
satisfies~\eqref{eq:abs}, this is the case as soon as \(q\ne\pi_1\). However, iteration may
produce \(\pi_1\) from an operation that is not \(\pi_1\). For example, on \(\{0,1,2\}\) let
\(h(x,x):=x\), and for \(y\ne x\) let \(h(x,y)\) be the neighbour of \(y\) on the path
\(0\)--\(1\)--\(2\) in the direction of \(x\). Then \(h\ne\pi_1\), since \(h(0,2)=1\). But
iterating \(h(x,-)\) moves every element to \(x\), so \(h^\omega=\pi_1\).
To prevent this, we use absorption. 

\begin{definition} Let \(t\) be an \(m\)-ary operation on a set \(A\), and
let \(X\subsetneq Y\) be nonempty subsets of \(A\). The \(\ell\)-th argument of \(t\) is
\emph{absorbing with respect to \(X\subsetneq Y\)} if \(t(y_1,\ldots,y_m)\in X\) whenever \(y_1,\ldots,y_m\in Y\) and
\(y_\ell\in X\). When \(X\) and \(Y\) are fixed, we simply call this argument \emph{absorbing}. 
\end{definition}

If the second argument of a binary operation is absorbing, the operation is not
\(\pi_1\), and iteration keeps this argument absorbing. In Step~\eqref{step:shrink}, it therefore
suffices that the witness \(f\) has an absorbing argument: we put the second argument of the
minor \(h\) there. In Step~\eqref{step:tags}, this is not enough, since the symmetrisation in Lemma~\ref{lem:ps}
swaps the arguments. For example, the second argument of \(\pi_2\) is absorbing, but
symmetrising \(\pi_2\) gives \(u(x,y)=\pi_2(x,\pi_2(y,x))=x\), that is, \(\pi_1\). There we need a
binary operation with both arguments absorbing.

It remains to find absorbing arguments, and here \emph{cube terms} help. Cube terms and edge terms
occur only in this part of the paper, and only through the following theorem and the results
of~\cite{few} used in Lemma~\ref{lem:cubenu}. We therefore omit their definitions.

\begin{theorem}[Cube term blocker theorem {\cite[Theorem~2.1]{MMM}}]\label{th:blocker}
Every finite idempotent algebra without a cube term has nonempty sets \(X\subsetneq Y\),
closed under its operations, such that every term has an absorbing argument.
\end{theorem}

So we have to rule out cube terms.

\begin{lemma}\label{lem:cubenu}
Every finite idempotent algebra with a \kk\ chain and a cube term has an NU term.
\end{lemma}
\begin{proof}
A cube term gives an edge term and congruence modularity~\cite[Theorems~2.12 and~4.2]{few}.
By~\cite[Theorem~8.14]{KK}, the \kk\ chain makes the generated variety congruence
join-semidistributive. A modular join-semidistributive lattice is distributive, since it contains
neither \(N_5\) nor \(M_3\). Hence the edge term gives an NU term by~\cite[Theorem~4.4]{few}
(Theorem~4.4 assumes that the arity of the edge term is at least \(3\), which we can ensure by
adding a dummy argument).
\end{proof}

Theorem~\ref{th:blocker} and Lemma~\ref{lem:cubenu} concern a single algebra, whereas
\(\B\) has several sorts, so we combine the sorts into one algebra. Let \(F\) be a finite set of polymorphisms of \(\B\). For each sort \(s\), let
\(\mathbf B_s\) be the algebra on \(B_s\) whose basic operations are the components in sort \(s\)
of the operations in \(F\). Every term \(t\) defines a polymorphism \((t^{\mathbf B_s})_{s\in S}\)
of \(\B\), which we also denote by \(t\), and \(t\) acts componentwise on the product algebra
\(\prod_s\mathbf B_s\). As all sorts are nonempty, an identity holds in the product if and only if
it holds in every factor \(\mathbf B_s\).

We can now obtain the absorbing arguments. The \kk\ chain is used a second time to find a
binary term with both arguments absorbing.

\begin{figure}
\centering
\begin{tikzpicture}[>=stealth,
    open/.style={circle,draw,inner sep=0pt,minimum size=2.4mm},
    absorb/.style={circle,fill,inner sep=0pt,minimum size=2.4mm},
    lab/.style={font=\scriptsize}]
\foreach \i/\x/\name in {0/0/{d_0=\pi^3_1},1/2/{d_1},2/4/{d_2},3/6/{d_3},4/9/{d_{n-1}},5/11.2/{d_n=\pi^3_3}}{
  \node[font=\small] at (\x,.55) {\(\name\)};
  \foreach \r/\y in {1/0,2/-.75,3/-1.5}{\node[open] (p\i\r) at (\x,\y) {};}
}
\foreach \r/\y in {1/0,2/-.75,3/-1.5}{\node[lab,anchor=east] at (-.6,\y) {argument \r};}
\node at (7.5,-.375) {\(\cdots\)};
\draw[very thick,gray] (-.4,-1.125) -- (11.7,-1.125);
\foreach \p in {p01,p11,p22,p32,p41}{\node[absorb] at (\p) {};}
\draw[->,thick] (p01) -- (p11);
\draw[->,thick] (p11) -- (p22);
\draw[->,thick] (p22) -- (p32);
\draw[->,thick,dashed] (p32) -- (6.9,-.5);
\draw[->,thick,dashed] (8.1,-.25) -- (p41);
\foreach \i in {1,2,3,4}{\node[font=\small] at (p\i3) {\(\times\)};}
\node[absorb] at (p53) {};
\node[lab] at (1,-2.05) {\((x,y,y)\)};
\node[lab] at (3,-2.05) {\((x,x,y)\)};
\node[lab] at (5,-2.05) {\((y,x,y)\)};
\end{tikzpicture}
\caption{The walk along the \kk\ chain in the proof of Lemma~\ref{lem:absorbing}. Columns are
its operations and rows their arguments. Filled dots are absorbing arguments. Each
step uses the identity of~\eqref{eq:kk} for inputs of the form shown below it, with \(x\) at the
current absorbing argument and \(y\) at the third. It shows that the third argument of the next
operation is not absorbing (\(\times\)), so the walk stays above the line. It can therefore never
reach \(d_n=\pi^3_3\), whose only absorbing argument is the third.}
\label{fig:walk}
\end{figure}
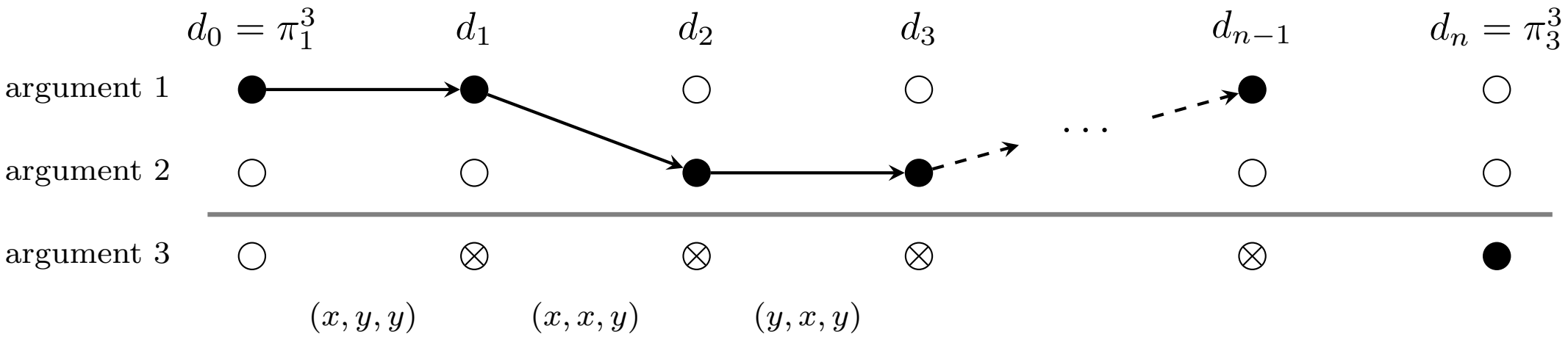

\begin{lemma}\label{lem:absorbing}
Suppose that \(\B\) has a \kk\ chain \(d_0,\ldots,d_n\) of polymorphisms and no NU
polymorphism, and let \(F\) be a finite set of polymorphisms of \(\B\) that contains
\(d_0,\ldots,d_n\). Then there are nonempty subsets \(X\subsetneq Y\) of \(\prod_s B_s\), closed
under the operations in \(F\), such that every term has an absorbing argument and some binary
term has both arguments absorbing.
\end{lemma}
\begin{proof}
The identities~\eqref{eq:kk} hold in every factor, and hence in the product. An NU term of
the product would be an NU polymorphism of \(\B\). So the product has no NU term, and by
Lemma~\ref{lem:cubenu} no cube term. As the product is finite and idempotent, Theorem~\ref{th:blocker} yields nonempty subsets \(X\subsetneq Y\) of
\(\prod_s B_s\), closed under the operations in \(F\), such that every term has an absorbing
argument.

It remains to show that some binary term has both arguments absorbing. Suppose not. We walk
along the \kk\ chain and show that each \(d_j\) has an absorbing argument \(\ell\in\{1,2\}\); see
Figure~\ref{fig:walk}. For \(d_0=\pi^3_1\), the first argument is absorbing. Let
\(\ell\in\{1,2\}\) be an absorbing argument of \(d_j\), and suppose first that \(j\) is odd.
By~\eqref{eq:kk}, \(d_j(x,x,y)=d_{j+1}(x,x,y)\). The first argument of this binary term is
absorbing, since \(d_j\) receives \(x\) as its \(\ell\)-th argument. By our assumption, its
second argument is not absorbing. As \(d_{j+1}\) receives \(y\) as its third argument, the
third argument of \(d_{j+1}\) is therefore not absorbing. For even \(j\), the same reasoning
applies to \(d_j(x,y,y)=d_{j+1}(x,y,y)\) if \(\ell=1\), and to \(d_j(y,x,y)=d_{j+1}(y,x,y)\) if
\(\ell=2\). In each case \(x\) is at position \(\ell\) and \(y\) at position \(3\). Since every
term has an absorbing argument, \(d_{j+1}\) has one in \(\{1,2\}\). In particular,
\(d_n=\pi^3_3\) has an absorbing argument in \(\{1,2\}\). This is impossible, since only the
third argument of \(\pi^3_3\) is absorbing.
\end{proof}

We can now choose \(q\) in both Step~\eqref{step:shrink} and Step~\eqref{step:tags}.

\begin{lemma}\label{lem:choice}
Suppose that \(\B\) has a \kk\ chain of polymorphisms and no NU polymorphism. Then the
following hold.
\begin{enumerate}[label=\textup{(\roman*)}]
\item If \(\varepsilon=0\) (see Definition~\ref{def:eps}), then \(\B\) has a binary
polymorphism \(q\) with an arrow satisfying~\eqref{eq:abs} such that
\(|B^q_{s,c}|<k\) for all \(s\in S\) and \(c\in B_s\).
\item \(\B\) has a partial semilattice polymorphism with an arrow.
\end{enumerate}
\end{lemma}
\begin{proof}
In both parts, we obtain a polymorphism \(q\) that satisfies~\eqref{eq:abs} and whose second
argument is absorbing with respect to the sets \(X\subsetneq Y\) of Lemma~\ref{lem:absorbing}.
Such a \(q\) has an arrow: for \(x\in Y\setminus X\) and \(y\in X\) we get \(q(x,y)\in X\), so
\(q(x,y)\ne x\). Hence some sort is \(q\)-active, and \(q\) has an arrow in this sort by the
observation after Definition~\ref{def:active}.

\emph{Part (i).} Let \(f\) witness \(\varepsilon=0\), and apply
Lemma~\ref{lem:absorbing} with \(F\) consisting of the \kk\ chain and \(f\). Let
\(h(x,y)\) be the binary minor of \(f\) with \(y\) at an absorbing argument of \(f\) and \(x\)
at all other positions, and put \(q:=h^\omega\). By Lemma~\ref{lem:omega}, \(q\)
satisfies~\eqref{eq:abs}, and the image of each map \(q_s(x,-)\) is contained in that of
\(h_s(x,-)\). By Lemma~\ref{lem:small-minors}, which holds wherever we put \(y\), every map \(h_s(x,-)\) in a
sort of size \(k\) has image of size less than \(k\), and hence so has \(q_s(x,-)\). 
The smaller sorts already have size less than \(k\). Hence \(|B^q_{s,c}|<k\)
for all \(s\in S\) and \(c\in B_s\). By the choice of the position of \(y\), the second argument
of \(h\) is absorbing, and so is the second argument of \(q\), since \(q(x,-)\) is a power of
\(h(x,-)\). Hence, \(q\) has an arrow.

\emph{Part (ii).} Apply Lemma~\ref{lem:absorbing} with \(F\) consisting of the \kk\ chain, and let \(g\) be a binary
term with both arguments absorbing. Let \(q\) be the partial semilattice polymorphism
obtained from \(g\) in Lemma~\ref{lem:ps}. Since both arguments of \(g\) are absorbing, the definitions of \(h\), \(u\)
and \(q\) show that both of their arguments are absorbing as well. In particular, the second
argument of \(q\) is absorbing, so \(q\) has an arrow.
\end{proof}

\section{Progress without reducing the maximum domain size}\label{sec:point}
It remains to carry out Step~\eqref{step:tags} of Section~\ref{sec:strategy}.
Suppose that \(\B\) has a \kk\ chain and no NU polymorphism. By
Lemma~\ref{lem:choice}(ii), \(\B\) has partial semilattice polymorphisms with an arrow.
Throughout this section, \(q\) is one of them. Step~\eqref{step:tags}
asks for a polymorphism of \(\rlift\) that satisfies NU through \(c\in B_{i,c}\)
for every sort \((i,c)\) of size \(k\). We construct a ternary one that acts as majority on every pair containing such a tag $c$, and we
build it from join and meet: \((x\wedge y)\vee(y\wedge z)\vee(z\wedge x)\).

In each sort \((i,c)\) of \(\rlift\) we write \(0\) for the tag \(c\), and we order each pair
\(\{0,u\}\) by \(0<u\). Obtaining the join is easy: it comes from the partial semilattice \(q\). Consider
the polymorphism \(\tagged q\) of \(\rlift\) from
Lemma~\ref{lem:liftpoly}, which in the sort with tag \(c\) is given by
\(\tagged q(u,v)=q(c,q(u,v))\). As \(q(c,u)=q(u,c)=u\) for \(u\in B_{i,c}\), the polymorphism
\(\tagged q\) acts as join on each pair \(\{0,u\}\). It remains to find one binary polymorphism \(s\) that acts as meet on all
these pairs, that is,
\begin{equation}\label{eq:s}s(x,0)=s(0,x)=0,\qquad s(x,x)=x.
\end{equation}
In words, the tag has to be a zero element of \(s\), in every sort at once. The difficulty is
that nothing we know so far tells us how a polymorphism behaves when one of its arguments is the tag and our only tool is the \kk\ chain.

\subsection{Plugging in the tag}
Each identity in~\eqref{eq:s} has only one variable. So it is a condition on a unary map
obtained from a binary operation \(t\) by plugging in the tag, or by identifying the two arguments:
\[\lambda_t(x)=t(x,0),\qquad \rho_t(x)=t(0,x),\qquad \delta_t(x)=t(x,x).\]
The identities~\eqref{eq:s} say that \(\lambda_s\) and \(\rho_s\) send everything to the tag
and that \(\delta_s\) is the identity. We therefore control binary polymorphisms through these
three maps.

Let \(\J_q^0(\B)\) be the reduct of \(\rlift\) without the unary symbols \(U_{i,c,L}\). It
keeps all tagged relations \(R_{\boldsymbol c}\), including those that arise from unary relations
of \(\B\). We work in this reduct, since plugging in the tag does not preserve the singleton
relations of \(\rlift\). Let \(\operatorname{End}^0_q\) be the monoid of endomorphisms of
\(\J_q^0(\B)\) that fix \(0\) in every sort, let \(\one\) be the identity, and let \(\zero\) send
every element to the tag of its sort.

\begin{lemma}\label{lem:end}
The maps \(\zero\) and \(\one\) are distinct elements of \(\operatorname{End}^0_q\). For every
binary polymorphism \(t\) of \(\J_q^0(\B)\) with \(t(0,0)=0\), the maps \(\lambda_t\), \(\rho_t\)
and \(\delta_t\) belong to \(\operatorname{End}^0_q\).
\end{lemma}
\begin{proof}
Every tagged relation \(R_{\boldsymbol c}\) contains its tuple of tags \(\boldsymbol c\), and
\(\zero\) maps every tuple of \(R_{\boldsymbol c}\) to \(\boldsymbol c\). So \(\zero\) is an
endomorphism. It fixes \(0\), and so does \(\one\). As \(q\) has an arrow \(c\arrowof{q}d\) of some
sort \(i\), the sort \((i,c)\) contains both \(c\) and \(d\), so \(\zero\ne\one\). Finally, the maps
\(\lambda_t(x)=t(x,\zero(x))\), \(\rho_t(x)=t(\zero(x),x)\) and \(\delta_t(x)=t(x,x)\) are obtained
from \(t\) and \(\zero\) by composition, so they are endomorphisms, and they fix \(0\) as
\(t(0,0)=0\).
\end{proof}

We are looking for \(t\) with \(\lambda_t=\rho_t=\zero\) and \(\delta_t=\one\). 

\subsection{Using the \kk\ chain}
Our goal is to find an idempotent binary polymorphism
\(s\) of \(\rlift\) for which the tag \(0\) is a
zero element in every sort.
In other words, we want
\[
  \lambda_s=\rho_s=\zero
  \qquad\text{and}\qquad
  \delta_s=\one,
\]
where we recall that
\[
  \lambda_s(x)=s(x,0),\qquad
  \rho_s(x)=s(0,x),\qquad
  \delta_s(x)=s(x,x).
\]
How close can we get to this goal using the \kk\
chain alone?
The key observation is that we can already distinguish
the identity from the constant map to the tag by a
much weaker property, namely invertibility.
We call an element of \(\operatorname{End}^0_q\)
a \emph{unit} if it is invertible in
\(\operatorname{End}^0_q\), and a \emph{nonunit}
otherwise.

\begin{figure}
\centering
\begin{tikzpicture}[>=stealth,
    unit/.style={circle,fill,inner sep=0pt,minimum size=2.4mm},
    non/.style={circle,draw,inner sep=0pt,minimum size=2.4mm},
    any/.style={font=\scriptsize},
    eq/.style={font=\scriptsize}]
\foreach \i/\x/\name in {0/0/{t_0},1/1.3/{t_1},2/2.6/{t_2},3/3.9/{t_3},4/5.9/{t_n}}{
  \node[font=\small] at (\x,.55) {\(\name\)};
}
\foreach \r/\y in {\lambda/0,\rho/-.65,\delta/-1.3}{\node[font=\small,anchor=east] at (-.45,\y) {\(\r\)};}
\node at (4.9,-.65) {\(\cdots\)};
\node[unit] at (0,0) {}; \node[non] at (0,-.65) {}; \node[unit] at (0,-1.3) {};
\node[unit] at (1.3,0) {}; \node[non] at (1.3,-.65) {}; \node[unit] at (1.3,-1.3) {};
\node[any] at (2.6,0) {?}; \node[any] at (2.6,-.65) {?}; \node[unit] at (2.6,-1.3) {};
\node[any] at (3.9,0) {?}; \node[any] at (3.9,-.65) {?}; \node[non] at (3.9,-1.3) {};
\node[non] at (5.9,0) {}; \node[non] at (5.9,-.65) {}; \node[non] at (5.9,-1.3) {};
\foreach \a/\y in {.65/0,.65/-.65,1.95/-1.3,3.25/0,3.25/-.65}{\node[eq] at (\a,\y) {\(=\)};}
\draw[rounded corners,gray] (2.25,-1.6) rectangle (4.25,.3);
\node[font=\scriptsize,gray] at (3.25,-1.85) {\(j=2\)};
\end{tikzpicture}
\caption{The proof of Lemma~\ref{lem:walk}: the maps \(\lambda\), \(\rho\) and \(\delta\) of
\(t_j\) along the \kk\ chain. Filled dots are units, open dots are nonunits, and question marks can be
either. An equals sign means that the map does not change: \(\lambda\) and \(\rho\) do not change
at even steps, and \(\delta\) does not change at odd steps. So the diagonal can stop being a unit
only at an even step, here from \(t_2\) to \(t_3\), where \(\lambda\) and \(\rho\) stay the same.
If they are nonunits, \(t_2\) satisfies~(A), and otherwise \(t_3\)
satisfies~(B).}
\label{fig:chainunits}
\end{figure}
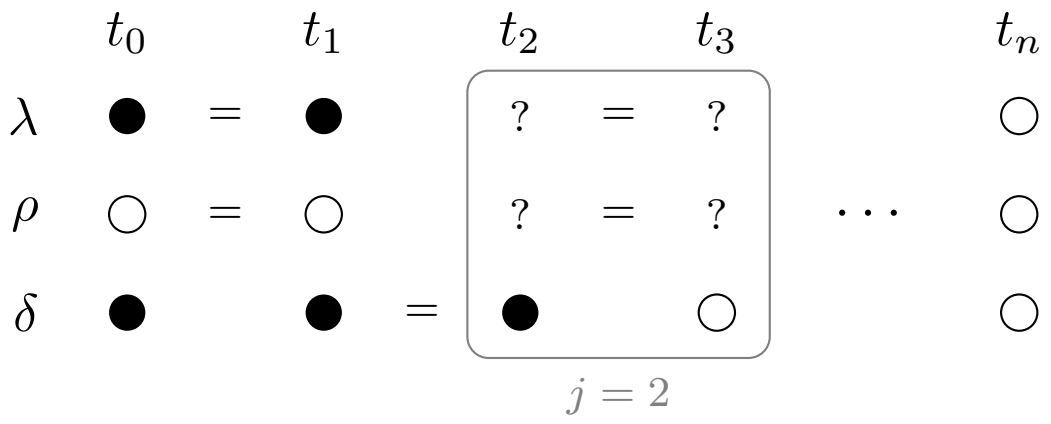

\begin{lemma}\label{lem:walk}
Suppose that \(\B\) has a \kk\ chain of polymorphisms. Then \(\J_q^0(\B)\) has a binary
polymorphism \(t\) with \(t(0,0)=0\) such that one of the following holds.
\begin{enumerate}[label=\textup{(\Alph*)},ref=\Alph*]
\item \(\delta_t\) is a unit, and \(\lambda_t\) and \(\rho_t\) are nonunits.
\item \(\delta_t\) is a nonunit, and \(\lambda_t\) or \(\rho_t\) is a unit.
\end{enumerate}
\end{lemma}
\begin{proof}
Let \(\tagged d_0,\ldots,\tagged d_n\) be the \kk\ chain
of \(\rlift\) from Lemma~\ref{lem:liftpoly}, and put \(t_j(x,y):=\tagged d_j(x,y,0)\). These are
polymorphisms of \(\J_q^0(\B)\) with \(t_j(0,0)=0\). We walk along the \kk\ chain and keep track of
their three maps; see Figure~\ref{fig:chainunits}. For even \(j\), the identities~\eqref{eq:kk} at
\((x,0,0)\) and \((0,x,0)\) give \(\lambda_{t_j}=\lambda_{t_{j+1}}\) and
\(\rho_{t_j}=\rho_{t_{j+1}}\). For odd \(j\), the identity at \((x,x,0)\) gives
\(\delta_{t_j}=\delta_{t_{j+1}}\). The diagonal of \(t_0\) is \(\one\), as \(d_0\) is the first
projection, and that of \(t_n\) is \(\zero\), as \(d_n\) is the third. The map \(\zero\) is a nonunit,
since \(\zero\circ v=\zero\) for all \(v\) and \(\zero\ne\one\) by Lemma~\ref{lem:end}.

Let \(j\) be the last index for which \(\delta_{t_j}\) is a unit. Then \(j<n\), and \(j\) is
even, since the diagonal does not change at odd steps. So \(t_j\) and \(t_{j+1}\) have the same
maps \(\lambda\) and \(\rho\). If both are nonunits, \(t_j\) satisfies~(A).
Otherwise, \(t_{j+1}\) satisfies~(B).
\end{proof}

\subsection{Using minimality}
A unit can be inverted, so composing with its inverse turns it into \(\one\). For a nonunit,
we would like some power to be \(\zero\), but this need not be the case. For instance, every power
of a nonunit \(v\ne\zero\) with \(v\circ v=v\) is \(v\) itself. To exclude such elements, we choose
\(q\) with an inclusion-minimal moved set among the partial semilattice polymorphisms with an
arrow. By the next lemma, \(\zero\) and \(\one\) are then the only elements
\(v\) with \(v\circ v=v\).

\begin{lemma}\label{lem:monoid}
Let \(\mathcal C\) be either the class of binary polymorphisms of \(\B\) with an arrow that
satisfy~\eqref{eq:abs}, or the class of partial semilattice polymorphisms of
\(\B\) with an arrow. Let \(q\in\mathcal C\) have an inclusion-minimal moved set among the members
of \(\mathcal C\). Then the only elements \(v\in\operatorname{End}^0_q\) with \(v\circ v=v\) are
\(\zero\) and \(\one\).
\end{lemma}
\begin{proof}
Let \(v\in\operatorname{End}^0_q\) with \(v\circ v=v\). The idea is to modify \(q\) by \(v\)
and to apply the minimality of \(M(q)\) to the result. For \(x,y\in B_i\), the value
\(q_i(x,y)\) lies in \(B_{i,x}\), the domain of the sort \((i,x)\) of \(\rlift\). We apply the
component of \(v\) in this sort and put 
\[q^v_i(x,y):=v_{i,x}\big(q_i(x,y)\big).
\]
For \(R\in\tau\) and \(\boldsymbol a,\boldsymbol b\in R^\B\), the tuple
\(q(\boldsymbol a,\boldsymbol b)\) lies in the tagged relation \(R_{\boldsymbol a}\) of \(\rlift\).
As \(v\) is an endomorphism of \(\J_q^0(\B)\), it maps this tuple to the tuple
\(q^v(\boldsymbol a,\boldsymbol b)\) of \(R_{\boldsymbol a}\subseteq R^\B\). So \(q^v\) is a
polymorphism of \(\B\).

The image of the map \(q^v_i(a,-)\) is
\(v_{i,a}(B^q_{i,a})\subseteq B^q_{i,a}\). Each element \(b\) of this
image is fixed by both \(v_{i,a}\) and \(q_i(a,-)\), so \(q^v_i(a,b)=b\).
This gives~\eqref{eq:abs} for \(q^v\). If \(q\) is a partial semilattice,
then \(q_i(b,a)=b\), whence also
\[
                 q^v_i(b,a)=v_{i,b}(b)=b.
\]
Now let \(v\ne\zero\). We show that \(v=\one\). First, \(q^v\ne\pi_1\): as \(v\ne\zero\),
some \(v_{i,a}\) sends some \(b\in B_{i,a}\) to a value other than \(a\), and \(b=q_i(a,y)\) for some
\(y\in B_i\), so \(q^v_i(a,y)\ne a\). As \(q^v\) satisfies~\eqref{eq:abs}, it has an arrow by the
observation after Definition~\ref{def:active}, so \(q^v\in\mathcal C\). Moreover,
\(M(q^v)\subseteq M(q)\): if \(q^v_i(a,b)=b\ne a\), then \(b\in B_{i,a}\), so \(q_i(a,b)=b\)
by~\eqref{eq:abs}. Minimality now gives \(M(q^v)=M(q)\). So for every arrow \(a\arrowof{q}b\) of
sort \(i\), we get \(v_{i,a}(b)=v_{i,a}(q_i(a,b))=q^v_i(a,b)=b\). As \(v_{i,a}\) also fixes the tag
\(a\), and \(B_{i,a}\) consists of \(a\) and the targets of the arrows starting at \(a\)
(Section~\ref{sec:lift}), the map \(v_{i,a}\) is the identity. Hence \(v=\one\).
\end{proof}
Suppose that the conclusion of Lemma~\ref{lem:monoid} holds, and let
\(v\in\operatorname{End}^0_q\). As \(\operatorname{End}^0_q\) is
finite, some positive power \(w\) of \(v\) satisfies \(w\circ w=w\). If \(w=\one\), then \(v\) is a
unit, with a power of \(v\) as its inverse. If \(w=\zero\), then \(v\) is \emph{nilpotent}. So the
nonunits are exactly the nilpotent elements.

Both kinds are easy to recognise. An element of \(\operatorname{End}^0_q\) is a unit if and only
if all its components are permutations. A nonunit \(v\) moves every element of a sort to the tag
of that sort without repeating a nonzero element, so \(v^{k-1}=\zero\) if the largest sort has
size \(k\). In particular, every nonunit sends some nonzero element to its tag. Conversely, every
element of \(\operatorname{End}^0_q\) that does so is not a permutation in that sort, and hence a
nonunit.

\subsection{Constructing the meet}
We now return to the two cases of Lemma~\ref{lem:walk}.
In both cases, we have a binary polymorphism \(t\) of
\(\J_q^0(\B)\) and some information about which of the
three maps \(\lambda_t,\rho_t,\delta_t\) are invertible.
We will use the nilpotence of the nonunits established
in the preceding subsection to construct the desired binary
polymorphism \(s\) of \(\rlift\) satisfying
\[
  \lambda_s=\rho_s=\zero
  \qquad\text{and}\qquad
  \delta_s=\one.
\]
Hence, \(s\) will act as meet on every pair of the form $\{0,u\}$.
We first consider case~(A) of Lemma~\ref{lem:walk}.

\begin{lemma}\label{lem:binary}
Assume that \(\zero\) and \(\one\) are the only elements \(v\) of \(\operatorname{End}^0_q\)
with \(v\circ v=v\), and let \(t\) be a binary polymorphism of \(\J_q^0(\B)\) with
\(t(0,0)=0\). If \(\delta_t\) is a unit and both
\(\lambda_t,\rho_t\) are nonunits, then \(\rlift\) has a binary
polymorphism \(s\) satisfying~\eqref{eq:s}.
\end{lemma}
\begin{proof}
We change \(t\) in three steps and keep track of the three maps, as summarised in
Figure~\ref{fig:binary}. We use two facts: composing a unit with a nonunit gives a nonunit, and
\(v^{k-1}=\zero\) for every nonunit \(v\). All operations below are polymorphisms of
\(\J_q^0(\B)\), since they are obtained from \(t\) and elements of \(\operatorname{End}^0_q\) by
composition.
\begin{enumerate}[label=\textup{(\alph*)}]
\item \emph{Normalise the diagonal.} Put \(g:=\delta_t^{-1}\circ t\). Then \(\delta_g=\one\),
and \(\lambda_g=\delta_t^{-1}\circ\lambda_t\) and \(\rho_g=\delta_t^{-1}\circ\rho_t\) are still
nonunits.
\item \emph{Remove \(\rho\) by iterating in the second argument.} Let \(h(x,y)\) be the result
of applying \(g(x,-)\) to \(y\) exactly \(k-1\) times. If \(x=y\), every application returns \(x\),
so \(\delta_h=\one\). If \(x=0\), every application is \(\rho_g\), so
\(\rho_h=\rho_g^{k-1}=\zero\). As \(\lambda_g\)
is a nonunit, \(g(z,0)=0\) for some nonzero \(z\). Then every application returns \(0\), so
\(h(z,0)=0\). Thus \(\lambda_h\) also sends \(z\) to its tag and is still a nonunit.
\item \emph{Remove \(\lambda\) by iterating in the first argument.} Let \(s(x,y)\) be the result
of applying \(h(-,y)\) to \(x\) exactly \(k-1\) times. If \(x=y\), every application returns
\(x\), so \(\delta_s=\one\). If \(y=0\), every application is \(\lambda_h\), so
\(\lambda_s=\lambda_h^{k-1}=\zero\). If \(x=0\), the first application returns
\(h(0,y)=\rho_h(y)=0\), and so does every further one, so \(\rho_s=\zero\).
\end{enumerate}
Hence \(s\) satisfies~\eqref{eq:s}. As \(s\) is idempotent, it also preserves the singleton
relations of \(\rlift\), so it is a polymorphism of \(\rlift\).
\end{proof}

\begin{figure}
\centering
\begin{tikzpicture}[op/.style={circle,draw,inner sep=0pt,minimum size=5.5mm,font=\small},
    leaf/.style={font=\small}, ann/.style={font=\scriptsize,align=center}]
\begin{scope}
\node[font=\small] at (.75,.65) {\(h(x,y)\)};
\node[op] (a1) at (0,0) {\(g\)};
\node[op] (a2) at (.75,-.85) {\(g\)};
\node[op] (a3) at (1.75,-2.0) {\(g\)};
\node[leaf] (ax1) at (-.55,-.85) {\(x\)};
\node[leaf] (ax2) at (.2,-1.7) {\(x\)};
\node[leaf] (ax3) at (1.2,-2.85) {\(x\)};
\node[leaf] (ay) at (2.3,-2.85) {\(y\)};
\draw (a1)--(ax1); \draw (a1)--(a2); \draw (a2)--(ax2);
\draw[densely dotted] (a2)--(a3);
\draw (a3)--(ax3); \draw (a3)--(ay);
\node[ann] at (.9,-3.55) {\(k-1\) copies of \(g\)};
\end{scope}
\begin{scope}[xshift=5.2cm]
\node[font=\small] at (-.75,.65) {\(s(x,y)\)};
\node[op] (b1) at (0,0) {\(h\)};
\node[op] (b2) at (-.75,-.85) {\(h\)};
\node[op] (b3) at (-1.75,-2.0) {\(h\)};
\node[leaf] (by1) at (.55,-.85) {\(y\)};
\node[leaf] (by2) at (-.2,-1.7) {\(y\)};
\node[leaf] (by3) at (-1.2,-2.85) {\(y\)};
\node[leaf] (bx) at (-2.3,-2.85) {\(x\)};
\draw (b1)--(by1); \draw (b1)--(b2); \draw (b2)--(by2);
\draw[densely dotted] (b2)--(b3);
\draw (b3)--(by3); \draw (b3)--(bx);
\node[ann] at (-.9,-3.55) {\(k-1\) copies of \(h\)};
\end{scope}
\node[anchor=west] at (6.6,-1.3) {%
\begin{tabular}{@{}c@{\quad}ccc@{}}
\toprule
 & \(\lambda\) & \(\rho\) & \(\delta\)\\
\midrule
\(t\) & nonunit & nonunit & unit\\
\(g\) & nonunit & nonunit & \(\one\)\\
\(h\) & nonunit & \(\zero\) & \(\one\)\\
\(s\) & \(\zero\) & \(\zero\) & \(\one\)\\
\bottomrule
\end{tabular}};
\end{tikzpicture}
\caption{The proof of Lemma~\ref{lem:binary}. Left and middle: the term trees of \(h\) and \(s\).
In \(h\), the variable \(x\) enters every copy of \(g\) at the first argument. Putting \(x=0\)
therefore applies \(\rho_g\) at every copy, which removes \(\rho\). In \(s\), the variable \(y\)
enters every copy of \(h\) at the second argument, and putting \(y=0\) applies \(\lambda_h\) at
every copy, which removes \(\lambda\). Putting \(x=y\) returns \(x\) at every copy, so the diagonal
stays the identity. Right: the three maps of each operation.}
\label{fig:binary}
\end{figure}

We now consider case~(B).

\begin{lemma}\label{lem:swap}
Suppose that \(\zero\) and \(\one\) are the only elements \(v\) of
\(\operatorname{End}^0_q\) with \(v\circ v=v\). Let \(t\) be a binary polymorphism
of \(\J_q^0(\B)\) with \(t(0,0)=0\). If \(\delta_t\) is a nonunit and \(\lambda_t\) or \(\rho_t\)
is a unit, then \(\rlift\) has a binary polymorphism \(s\) satisfying~\eqref{eq:s}.
\end{lemma}
\begin{proof}
After interchanging the arguments of \(t\) if necessary, we may assume that \(\lambda_t\) is a
unit. We change \(t\) in four steps and keep track of the three maps: 
\begin{center}
\begin{tabular}{@{}c@{\quad}ccc@{}}
\toprule
 & \(\lambda\) & \(\rho\) & \(\delta\)\\
\midrule
\(t\) & unit & -- & nonunit\\
\(g\) & \(\one\) & -- & nonunit\\
\(g'\) & \(\one\) & -- & \(\zero\)\\
\(h\) & \(\one\) & \(\zero\) & \(\zero\)\\
\(s\) & \(\zero\) & \(\zero\) & \(\one\)\\
\bottomrule
\end{tabular}
\end{center}
A dash means that the map is not controlled. 
\begin{enumerate}[label=\textup{(\alph*)}]
\item \emph{Normalise \(\lambda\).} Put \(g:=\lambda_t^{-1}\circ t\). Then \(\lambda_g=\one\),
and \(\delta_g=\lambda_t^{-1}\circ\delta_t\) is still a nonunit. 
\item \emph{Remove the diagonal.} Put \(g_1:=g\) and
\(g_{\ell+1}(x,y):=g(g_\ell(x,y),g_\ell(y,y))\). Then \(g_{\ell+1}(x,0)=g(g_\ell(x,0),0)\), so
\(g_\ell(x,0)=x\) for all \(\ell\). On the diagonal, every step applies \(\delta_g\) once more, so
\(g_\ell(x,x)=\delta_g^\ell(x)\). Hence \(g':=g_{k-1}\) satisfies \(\lambda_{g'}=\one\) and
\(\delta_{g'}=\zero\). 
\item \emph{Remove \(\rho\) with the join.} Put \(h(x,y):=g'(\tagged q(x,y),y)\). As \(\tagged q\) acts as
join on each pair \(\{0,u\}\), we get \(h(x,0)=g'(x,0)=x\), \(h(0,y)=g'(y,y)=0\) and
\(h(x,x)=g'(x,x)=0\).
\item \emph{Exchange \(\lambda\) and \(\delta\).} Put \(s(x,y):=h(x,h(x,y))\). Then
\(s(x,0)=h(x,x)=0\), \(s(0,y)=h(0,h(0,y))=0\) and \(s(x,x)=h(x,0)=x\). 
\end{enumerate}
Hence \(s\) satisfies~\eqref{eq:s}. It is a polymorphism of \(\J_q^0(\B)\), as it is obtained
from \(t\), \(\lambda_t^{-1}\) and \(\tagged q\) by composition. As \(s\) is idempotent, it also
preserves the singleton relations of \(\rlift\).
\end{proof}

Combining the two cases, we obtain a binary polymorphism of \(\rlift\) that acts as meet on every pair of the form \(\{0,u\}\). 

\begin{lemma}\label{lem:tag}
Suppose that \(\B\) has a \kk\ chain of polymorphisms. Let \(q\) be a partial semilattice
polymorphism of \(\B\) with an arrow whose moved set is inclusion-minimal among the moved sets of
such polymorphisms. Then \(\rlift\) has a binary polymorphism \(s\) satisfying~\eqref{eq:s}.
\end{lemma}
\begin{proof}
By Lemma~\ref{lem:monoid}, \(\zero\) and \(\one\) are the only elements \(v\) of
\(\operatorname{End}^0_q\) with \(v\circ v=v\). Lemma~\ref{lem:walk} gives a binary polymorphism
\(t\) of \(\J_q^0(\B)\) with \(t(0,0)=0\) that satisfies~(A) or~(B). In the first case,
Lemma~\ref{lem:binary} applies to \(t\), and in the second case Lemma~\ref{lem:swap}.
\end{proof}

Combining the meet \(s\) with the join \(\tagged q\), we obtain the operation that
Step~\eqref{step:tags} asks for.

\begin{corollary}\label{lem:point}
Under the hypotheses of Lemma~\ref{lem:tag}, one ternary polymorphism
of \(\rlift\) acts as majority on every pair containing the tag of its
sort.
\end{corollary}
\begin{proof}
On \(\{0,u\}\) ordered by \(0<u\), the operation \(s\) acts as meet
and \(\tagged q\) as join. Thus
\[
       f(x,y,z)=\tagged q\big(\tagged q(s(x,y),s(y,z)),s(z,x)\big)
\]
has the required property in every sort at once.
\end{proof}

\section{Completing the proof of the main theorem}\label{sec:induction}
We now carry out the induction of Section~\ref{sec:strategy}. Lemma~\ref{lem:choice} provides
\(q\) in both steps, and Corollary~\ref{lem:point} provides the polymorphism required in
Step~\eqref{step:tags}.

\begin{proof}[Proof of Theorem~\ref{th:typed}]
Assume all sorts are nonempty as in Section~\ref{sec:obstructions}.
We induct on~\eqref{eq:vector}. If \(\B\) has an NU polymorphism,
Corollary~\ref{lem:nu} applies. This includes \(k=1\).

If \(\varepsilon=0\), Lemma~\ref{lem:choice}(i) gives a binary
polymorphism \(q\) as required in Step~\eqref{step:shrink}.
If \(\varepsilon=1\), Lemma~\ref{lem:choice}(ii) allows us to
choose a partial semilattice polymorphism \(q\) with an
inclusion-minimal nonempty moved set among such polymorphisms.
By Corollary~\ref{lem:point}, a single polymorphism of \(\rlift\)
acts as majority on every pair containing the tag of its sort.
Thus if the maximum sort size stays the same, \(\varepsilon\)
drops to zero.

In either case \(q\) satisfies~\eqref{eq:abs} and has an arrow. Choose \(i\) of maximum size among the $q$-active sorts.
By Lemma~\ref{lem:progress}, both \(\rlift\) and \(\R_i\) have
smaller induction vectors. They inherit the \kk\ chain by
Lemmas~\ref{lem:liftpoly} and~\ref{lem:restricted}, respectively.
Hence both have bounded pathwidth duality by induction.
Proposition~\ref{prop:transfer} completes the proof.
\end{proof}
\begin{proof}[Proof of Theorem~\ref{th:main} and Corollary~\ref{cor:main}]
We first reduce to the case that \(\B\) is a core. The core \(\mathbb C\) of \(\B\) is
homomorphically equivalent to \(\B\). Hence \(\B\) and \(\mathbb C\) have the same CSP and the
same obstructions, and they pp-construct the same structures (Section~\ref{sec:prelim}). So each
of the conditions \ref{main:pw}, \ref{main:dl} and \ref{main:pp} holds for \(\B\) if and only if
it holds for \(\mathbb C\), and condition~\ref{main:kk} refers to \(\mathbb C\) anyway. We may
therefore assume that \(\B\) is a core.

The new implication is \ref{main:kk}\(\Rightarrow\)\ref{main:pw}. It is the special case of
Theorem~\ref{th:typed} for structures with a single sort. The other implications are known. By
Theorem~\ref{th:dalmau}, \ref{main:pw} and \ref{main:dl} are equivalent. As \(\B\) is a core,
Theorem~\ref{th:necessary}(i) gives \ref{main:pw}\(\Rightarrow\)\ref{main:kk}. Finally,
\ref{main:kk} and \ref{main:pp} are equivalent by Theorem~\ref{th:necessary}(ii). The implication
\ref{main:kk}\(\Rightarrow\)\ref{main:pp} also follows directly from Lemma~\ref{lem:kk-boolean}.

For Corollary~\ref{cor:main}, suppose first that the conditions of Theorem~\ref{th:main} hold.
Then a linear Datalog program solves \(\CSP(\B)\), so \(\CSP(\B)\) belongs to \(\NL\) by
Theorem~\ref{th:dalmau}. Suppose now that they fail. By~\ref{main:pp}, the structure \(\B\)
pp-constructs \(\Horn\) or \(\Lin_p\) for some prime \(p\). A pp-construction yields a
deterministic logspace reduction (Section~\ref{sec:prelim}). So \(\CSP(\B)\) is at least as hard
as \(\CSP(\Horn)\), which is \(\PT\)-complete~\cite{ABISV}, or as \(\CSP(\Lin_p)\), which is
\(\ModL\)-hard~\cite{LT,BBSW}.

Finally, suppose that \(\PT\ne\NL\) and \(\ModL\not\subseteq\NL\) for every prime \(p\), and
that \(\CSP(\B)\) belongs to \(\NL\). As \(\NL\) is closed under deterministic logspace
reductions, \(\CSP(\B)\) is then neither \(\PT\)-hard nor \(\ModL\)-hard. So the conditions of
Theorem~\ref{th:main} hold, and a linear Datalog program solves \(\CSP(\B)\). This is the linear
Datalog conjecture.
\end{proof}

\paragraph{Use of AI and formal verification.}
The arguments were developed with the help of GPT Astra~6.2 for the
conservative case and GPT Astra~6.3 for the general case, and Claude
Opus~5.5 was used to check arguments, construct examples and revise the
text. The authors take full
responsibility for the mathematical claims, the proofs and their
exposition.

\phantomsection

\clearpage
\appendix

\section{The induction on two examples}\label{sec:example}

This appendix runs the proof of Theorem~\ref{th:typedpair} on two structures, so that the reader
can see all auxiliary structures of the induction at once. The first is the running example
\(\mathbb G\). Its CSP is \(\NL\)-complete and cannot be solved by symmetric linear Datalog, and
\(\mathbb G\) has no near-unanimity polymorphism. Every step of its induction is the case
\(\varepsilon=0\), in which the replacement template already has smaller sorts. The second structure,
\(\mathbb D\), shows why the induction vector contains \(\varepsilon\). In its first step the
replacement template keeps a sort of maximum size and has more sorts of size two, so only
\(\varepsilon\) decreases. For \(\mathbb G\) we also give an explicit linear Datalog program.

Both examples use the following observation to show that a pair \(\{c,d\}\) does not admit
local near-unanimity. Suppose that for every \(m\ge3\), some pp-definable relation contains every
tuple in \(\{c,d\}^m\) with exactly one entry \(d\), but not \((c,\ldots,c)\). An \(m\)-ary
polymorphism that is near-unanimous on \(\{c,d\}\) would map these \(m\) tuples to
\((c,\ldots,c)\), which is impossible, since polymorphisms preserve pp-definable relations.

\subsection{The running example}\label{sec:digraph}

We verify the claims of Example~\ref{ex:G}, run the induction on \(\mathbb G\), and give a
linear Datalog program for \(\CSP(\mathbb G)\). First, \(\CSP(\mathbb G)\) is \(\NL\)-hard. On
\(\{2,3\}\) the edge relation is the order \(2\le3\), so a digraph with all vertices restricted to
\(\{2,3\}\) and with \(s=3\) and \(t=2\) has a solution exactly when there is no directed path from
\(s\) to \(t\). As directed reachability is not expressible in symmetric Datalog~\cite{ELT}, and
symmetric linear Datalog is preserved under pp-constructions~\cite[Corollary~4.5]{StarkeThesis},
no symmetric linear Datalog program solves \(\CSP(\mathbb G)\).

\paragraph{The pair \(\{2,3\}\) lacks local near-unanimity.}
Fix \(m\ge3\) and consider the formula
\[
 E(s_0,s_m)\land\bigwedge_{j=1}^m\bigl(E(s_{j-1},u_j)\land E(s_j,u_j)\land E(u_j,x_j)\bigr),
\]
where the variables \(x_1,\ldots,x_m\) have the list \(\{2,3\}\), the variables
\(s_0,\ldots,s_m\) have the list \(\{0,1\}\), and the variables \(u_1,\ldots,u_m\) have the list
\(\{0,1,3\}\). All variables except \(x_1,\ldots,x_m\) are existentially quantified. If
\(x_j=2\), then \(u_j\in\{0,1\}\), because \((3,2)\notin E\). Since \(u_j\) has a single
in-neighbour in \(\{0,1\}\), this forces \(s_{j-1}=s_j\). So if every \(x_j\) equals \(2\),
then \(s_0=s_m\), contradicting \(E(s_0,s_m)\). Conversely, if \(x_i=3\), put \(s_j=0\) for
\(j<i\) and \(s_j=1\) for \(j\ge i\), \(u_i=3\), and \(u_j=1-s_j\) for \(j\ne i\). This
satisfies the formula. Hence the formula defines the tuples in \(\{2,3\}^m\) that contain a
\(3\), and the observation at the start of this appendix applies with \(c=2\) and \(d=3\).

\paragraph{The pair condition.}
Define the level of a vertex by \(\lambda(0)=\lambda(1)=0\), \(\lambda(2)=1\), and
\(\lambda(3)=2\). Then \((u,w)\in E\) if and only if \(\lambda(u)<\lambda(w)\), or \(u\ne w\) both
lie in \(\{0,1\}\), or \(u=w\in\{2,3\}\). Let \(m(x,y,z)\) be the value in \(\{0,1\}\) that occurs at least twice among \(x,y,z\), if
there is one, and otherwise the value of largest level. In the latter case some input lies in
\(\{2,3\}\), so this value is unique. The operation \(m\) is conservative. It acts as majority on
every pair except \(\{2,3\}\), on which it is the join. To see that \(m\) preserves \(E\), apply
it to three edges \((u_k,w_k)\). If a value \(v\in\{0,1\}\) occurs twice among the heads
\(w_k\), then the corresponding two tails equal \(1-v\), and the output is the edge
\((1-v,v)\). Otherwise \(m\) returns the head of largest level. Its level is at least the level
of every tail, in particular of the output tail. If it is larger, the output is an edge. If the
levels are equal, they are not \(0\), since three heads of level \(0\) would repeat a value in
\(\{0,1\}\). So both outputs are the same element of \(\{2,3\}\), which has a loop.
On the pair \(\{2,3\}\), the operation \(t\) from the example following
Lemma~\ref{lem:choose} acts as \(p\) for the order \(2<3\). Hence \(\mathbb G\) satisfies the
pair condition.

\paragraph{The induction.}
We now run the proof of Theorem~\ref{th:typedpair} on \(\mathbb G\). Let \(d\) be the single sort of
\(\mathbb G\), with domain \(D\). We index each new sort by the sequence of deleted elements. For
distinct \(b_1,\ldots,b_r\in D\), the sort \(d_{b_1\cdots b_r}\) has domain
\(D\setminus\{b_1,\ldots,b_r\}\) and is obtained from \(d\) by removing \(b_1\), then \(b_2\), and
so on. For example, \(\mathbb G^-\) has the sorts \(d_0,\ldots,d_3\), and \(d_{01}\) and
\(d_{10}\) are two different sorts with domain \(\{2,3\}\). Let \(\mathbb G_0=\mathbb G\) and
\(\mathbb G_{j+1}=(\mathbb G_j)^-_{a_j}\) for \(j=0,\ldots,4\), where \(a_0,\ldots,a_4\) are the
sorts \(d\), \(d_0\), \(d_1\), \(d_{01}\), and \(d_{10}\). The domain of each sort \(a_j\) contains
\(\{2,3\}\), and \(\{2,3\}\) lacks local near-unanimity in \(a_j\). For \(j\ge1\), use the
formula above with all variables except \(x_1,\ldots,x_m\) in the sort \(d_2\), whose domain is
\(\{0,1,3\}\). So the proof can take the pair \(\{2,3\}\) in the sort \(a_j\). Three facts make every
step the case \(\varepsilon=0\) with the same binary polymorphism.
\begin{enumerate}[label=\textup{(\arabic*)}]
\item The domains of the sorts of \(\mathbb G_j\) are subsets of \(D\), and its edge relations are
restrictions of \(E\). So \(m\), applied in every sort, is a polymorphism of \(\mathbb G_j\).
\item Every largest sort of \(\mathbb G_j\) has at least three elements, so its domain contains
\(0\) or \(1\), and \(m\) is majority on all pairs through that value. Hence \(m\) witnesses
\(\varepsilon=0\).
\item Since \(m(2,3,2)=3\), the proof uses the binary minor \(m(x,y,x)\), which is \(q\).
\end{enumerate}
Hence the proof applies Proposition~\ref{prop:transfer} to the sort \(a_j\), which is
\(q\)-active because of the arrow \(2\arrowof{q}3\). Thus the structure \(\mathbb G_j\) has bounded pathwidth duality if
\(\mathbb A_j=\J_q^+(\mathbb G_j)\) and \(\mathbb G_{j+1}\) have it. Both have a smaller induction
vector than \(\mathbb G_j\), as the table below shows.

Each \(\mathbb A_j\) is a base case, although \(\{2,3\}\) reappears as the domain of the sorts
\((i,2)\) for which the domain of \(i\) contains \(3\). All other sorts of \(\mathbb A_j\) are
singletons. In particular, \(0\) and \(1\) lie in singleton sorts, so the formula above, whose
states range over \(\{0,1\}\), is no longer available. The tagged edge relation between two sorts
with domain \(\{2,3\}\) is the order \(2\le3\), and every other tagged edge relation involves a
singleton sort and is therefore a product of two sets. The median on each sort with domain
\(\{2,3\}\) preserves all these relations, so Corollary~\ref{lem:nu} applies. Finally, no sort
of \(\mathbb G_5\) has a domain containing \(\{2,3\}\), so \(m\) is majority on all its pairs, and
\(\mathbb G_5\) is a base case as well.

\begin{center}
\begin{tabular}{@{}llcl@{}}
\toprule
Structure & Sorts of size & Number of sorts & Induction\\
 & at least two & of size one & vector\\
\midrule
\(\mathbb G_0\) & \(d\) & 0 & \((4,0,1,0,0)\)\\
\(\mathbb A_0\) & \((d,2)\) & 3 & \((2,0,1)\)\\
\(\mathbb G_1\) & \(d_0, d_1, d_2, d_3\) & 0 & \((3,0,4,0)\)\\
\(\mathbb A_1\) & \((d_0,2), (d_1,2)\) & 10 & \((2,0,2)\)\\
\(\mathbb G_2\) & \(d_{01}, d_{02}, d_{03}, d_1, d_2, d_3\) & 0 & \((3,0,3,3)\)\\
\(\mathbb A_2\) & \((d_{01},2), (d_1,2)\) & 13 & \((2,0,2)\)\\
\(\mathbb G_3\) & \(d_{01}, d_{02}, d_{03}, d_{10}, d_{12}, d_{13}, d_2, d_3\) & 0 & \((3,0,2,6)\)\\
\(\mathbb A_3\) & \((d_{01},2), (d_{10},2)\) & 16 & \((2,0,2)\)\\
\(\mathbb G_4\) & \(d_{02}, d_{03}, d_{10}, d_{12}, d_{13}, d_2, d_3\) & 2 & \((3,0,2,5)\)\\
\(\mathbb A_4\) & \((d_{10},2)\) & 17 & \((2,0,1)\)\\
\(\mathbb G_5\) & \(d_{02}, d_{03}, d_{12}, d_{13}, d_2, d_3\) & 4 & \((3,0,2,4)\)\\
\bottomrule
\end{tabular}
\end{center}

\paragraph{An explicit linear Datalog program.}
We give the program promised by Theorem~\ref{th:conservative} for
\(\mathbb G\). We first identify the vertices forced by the lists and
the edges into the two-cycle on \(\{0,1\}\).

For \(a\in D\), write \(F_a(x)\) for an input fact \(U_L(x)\) whose list \(L\) excludes \(a\). Let
\(V_{01}\) be the set of vertices \(x\) with directed walks
\[
 x\longrightarrow\cdots\longrightarrow y\longrightarrow\cdots\longrightarrow z
 \qquad\text{such that }F_2(y)\text{ and }F_3(z),
\]
where both walks may have length zero. Let \(W\) be the vertices from
which some vertex excluding \(3\) is reachable. Both \(W\) and
\(V_{01}\subseteq W\) are closed under predecessors. Every solution
avoids \(3\) throughout \(W\) because \(3\) has only the successor \(3\).
A vertex in \(W\) excluding \(2\) must then have colour \(0\) or \(1\),
as must all its predecessors. These predecessors form \(V_{01}\).

Conversely, any proper list-respecting \(2\)-colouring of \(V_{01}\)
extends to a solution. Give colour \(2\) to \(W\setminus V_{01}\) and
colour \(3\) to the complement of \(W\). The definitions ensure that
these colours are allowed, and predecessor closure ensures that no
edge goes from a higher level to a lower one. Both higher levels have
loops, so all edges are respected.

A rule extending an undirected walk inside \(V_{01}\) could use two
intensional atoms, one for the walk and one to test membership of the
next vertex in \(V_{01}\). To keep the program linear, we suspend the
walk while checking membership. The intensional predicate
\(\mathrm{Walk}_p(s,x)\), for \(p\in\{0,1\}\), states that
there is an undirected walk in \(V_{01}\) from \(s\) to \(x\) whose length has parity \(p\). The
predicates \(\mathrm{Seek}_{2,p}(s,x,y)\) and \(\mathrm{Seek}_{3,p}(s,x,y)\) remember \(s\), \(x\), and
\(p\) while following a directed walk from \(x\) to \(y\). The first
looks for a vertex excluding \(2\). The second continues from such a
vertex to one excluding \(3\). Since \(V_{01}\) is closed under predecessors, a step
backwards along an edge needs no check. The rules are given below for all \(p,c\in\{0,1\}\),
where \(\oplus\) denotes addition modulo two. Each occurrence of \(F_a\) stands for one copy of the
rule for each list excluding \(a\), and \(D(s)\) stands for any of \(E(s,v)\), \(E(v,s)\), or
\(U_L(s)\), so that a walk can start at every vertex that occurs in a fact.
\[
\begin{array}{@{}r@{}l@{\quad}r@{}l@{}}
 \mathrm{Seek}_{2,0}(s,s,s) &{}\leftarrow D(s), &
 \mathrm{Seek}_{2,1-p}(s,y,y) &{}\leftarrow \mathrm{Walk}_p(s,x),\,E(x,y),\\
 \mathrm{Seek}_{2,p}(s,x,z) &{}\leftarrow \mathrm{Seek}_{2,p}(s,x,y),\,E(y,z), &
 \mathrm{Walk}_{1-p}(s,y) &{}\leftarrow \mathrm{Walk}_p(s,x),\,E(y,x),\\
 \mathrm{Seek}_{3,p}(s,x,y) &{}\leftarrow \mathrm{Seek}_{2,p}(s,x,y),\,F_2(y), &
 \mathrm{Goal} &{}\leftarrow \mathrm{Walk}_1(s,s),\\
 \mathrm{Seek}_{3,p}(s,x,z) &{}\leftarrow \mathrm{Seek}_{3,p}(s,x,y),\,E(y,z), &
 \mathrm{Goal} &{}\leftarrow \mathrm{Walk}_p(s,x),\,F_{1-c}(s),\,F_{c\oplus p}(x).\\
 \mathrm{Walk}_p(s,x) &{}\leftarrow \mathrm{Seek}_{3,p}(s,x,z),\,F_3(z), & &
\end{array}
\]
Each body contains at most one intensional atom. The first goal rule detects an odd closed walk in
\(V_{01}\), and the second a walk of parity \(p\) from a vertex \(s\) forced to colour \(c\) to a
vertex \(x\) whose list excludes \(c\oplus p\). In a component of \(V_{01}\) with no odd
closed walk, the parity between any two vertices is well defined. A single forced colour then
determines the colouring of the component, and the second goal rule detects every conflict. If
no colour is forced, either orientation of the bipartition works. So these are the only reasons
why \(V_{01}\) can lack a proper \(2\)-colouring that respects the lists.

\subsection{A replacement template that keeps a largest sort}\label{sec:phases}

This example shows why the induction vector contains \(\varepsilon\). In the first step of the
induction, the replacement template keeps a sort of maximum size and has more sorts of size two, so only
\(\varepsilon\) decreases.

Let \(\mathbb D\) be the conservative structure with domain \(D=\{0,1,2,3\}\) and the two binary
relations
\[
 C=\{(0,1),(0,2),(1,3),(2,3)\},\qquad E=\{(0,0),(3,3),(1,2),(2,1),(1,3),(2,3)\}.
\]
We read the elements as the phases of a process. Here \(0\) means not started, \(1\) and \(2\) mean
running, and \(3\) means finished. A fact \(C(x,y)\) says that \(y\) is one phase ahead of \(x\).
A fact \(E(x,y)\) says that \(y\) is the phase of \(x\) one time step later. A process that has
not started or has finished keeps its phase, and a running process alternates between \(1\) and
\(2\) or finishes. With the levels \(\lambda(0):=0\), \(\lambda(1):=\lambda(2):=1\), and
\(\lambda(3):=2\), a map \(h\) from the variables of an instance to \(D\) is a solution if and only
if it respects the lists and
\begin{enumerate}[label=\textup{(\roman*)}]
\item \(\lambda\circ h\) maps every \(C\)-fact to a pair \((\ell,\ell+1)\) and every \(E\)-fact to
one of \((0,0)\), \((1,1)\), \((1,2)\), \((2,2)\), and
\item \(h\) assigns different values to the two variables of every \(E\)-fact on level \(1\).
\end{enumerate}
Thus \(\CSP(\mathbb D)\) combines a problem on levels, in which levels never decrease along
\(E\)-facts, with \(2\)-colouring on level \(1\). An odd cycle of
\(E\)-facts cannot lie entirely on level \(1\), which constrains the choice of levels. The first
part makes \(\CSP(\mathbb D)\) \(\NL\)-hard. On \(\{1,3\}\), two time steps
\(E(u,w)\land E(w,v)\) define the order \(1\le3\), so the argument at the beginning of
Section~\ref{sec:digraph} shows that no symmetric linear Datalog program solves
\(\CSP(\mathbb D)\). Once we have verified the pair condition, Theorem~\ref{th:conservative} gives a
linear Datalog program, so \(\CSP(\mathbb D)\) is \(\NL\)-complete.

\paragraph{Pairs without local near-unanimity.}
For \(v\in\{1,2\}\), let \(\bar v\) be the other element of \(\{1,2\}\). It is the only
\(E\)-predecessor of \(v\). Fix \(b\in\{1,2\}\) and \(m\ge3\), and replace \(E(u_j,x_j)\) by
\(C(x_j,u_j)\) in the formula of Section~\ref{sec:digraph} to obtain
\[
 E(s_0,s_m)\land\bigwedge_{j=1}^m\bigl(E(s_{j-1},u_j)\land E(s_j,u_j)\land C(x_j,u_j)\bigr),
\]
where \(x_1,\ldots,x_m\) have the list \(\{0,b\}\) and all other variables are existentially
quantified. If \(x_j=0\), then \(u_j\in\{1,2\}\), so \(s_{j-1}=s_j=\bar u_j\). Hence if every
\(x_j\) equals \(0\), then \(s_0=s_m\in\{1,2\}\), contradicting \(E(s_0,s_m)\). Conversely, if
\(x_i=b\) and \(x_j=0\) for \(j\ne i\), put \(u_i=3\), \(s_j=1\) for \(j<i\), \(s_j=2\) for
\(j\ge i\), and \(u_j=\bar s_j\) for \(j\ne i\). This satisfies the formula, so the observation
at the start of this appendix applies with \(c=0\) and \(d=b\). The pair \(\{0,b\}\) lacks local
near-unanimity. Moreover, \(C\) restricted to \(\{0,b\}\times\{b,3\}\) is the bijection
\(0\mapsto b\), \(b\mapsto3\). Applying a polymorphism to such \(C\)-facts shows that if it is
near-unanimous on \(\{b,3\}\), then it is near-unanimous on \(\{0,b\}\). Hence \(\{b,3\}\) lacks
local near-unanimity as well. Every element of \(D\) lies in one of the four pairs \(\{0,b\}\)
and \(\{b,3\}\), so \(\varepsilon=1\).

\paragraph{The pair condition.}
Let
\[
 t(x,y,z):=
 \begin{cases}
 y & \text{if } \lambda(x)<\lambda(y) \text{ and } \lambda(x)<\lambda(z),\\
 x & \text{otherwise},
 \end{cases}
\]
and let \(g(x,y,z)\) be the value that occurs at least twice among the inputs of largest level, if
there is one, and otherwise the first input of largest level. Both operations are conservative.
On every pair \(\{c,d\}\) with \(\lambda(c)<\lambda(d)\), the operation \(t\) acts as \(p\) for
the order \(c<d\), and on the remaining pair \(\{1,2\}\), the operation \(g\) acts as majority.

It remains to show that \(t\) and \(g\) preserve \(C\) and \(E\). Apply one of them to three facts
\((a_k,b_k)\), \(k=1,2,3\), and write \(a=(a_1,a_2,a_3)\) and \(b=(b_1,b_2,b_3)\). The relation
\(C\) consists of the pairs \((c,d)\) with \(\lambda(d)=\lambda(c)+1\). Whether \(t\) picks its
first or its second input depends only on how the levels of the inputs compare. For \(C\)-facts,
the levels in \(a\) compare in the same way as those in \(b\), so \(t\) picks the same position in
both, and the output is a \(C\)-fact. The operation \(g\) returns an input of largest level, and
the largest level in \(b\) exceeds the largest level in \(a\) by one, so again the output is a
\(C\)-fact.

Now let the facts be \(E\)-facts. Since \(E\) relates \(0\) only to \(0\), the zeros of \(a\) and
\(b\) are at the same positions. If \(a_1=0\), then \(t\) picks the second position in \(a\) if
and only if \(a_2,a_3\ne0\), that is, if and only if \(b_2,b_3\ne0\), and so if and only if it
picks the second position in \(b\). So if \(t\) picks different positions in \(a\) and \(b\), then
\(a_1\) and \(b_1\) are nonzero. If it picks \(a_2\) and \(b_1\), then \(a_2=a_3=3\), since their
levels exceed \(\lambda(a_1)\ge1\). Hence \(b_2=b_3=3\), so also \(b_1=3\), and the output is
\((3,3)\). If it picks \(a_1\) and \(b_2\), then \(b_2=3\) in the same way, and
\((a_1,3)\in E\). For \(g\), we may assume that \(b\) has a nonzero entry, since otherwise the
output is \((0,0)\). Then so does \(a\), and \(g(a)\ne0\). This settles the case \(g(b)=3\),
because \((c,3)\in E\) for every \(c\ne0\). If \(g(b)\in\{1,2\}\), then no entry of \(b\) is \(3\),
so \(a\) arises from \(b\) by exchanging \(1\) and \(2\). Since \(g\) commutes with this exchange,
the output is \((\overline{g(b)},g(b))\in E\).

\paragraph{The first step.}
With the pair \(\{0,1\}\) and the witness \(t\), the operations \(f(x,y):=t(x,y,y)\) and
\(u(x,y):=f(x,f(y,x))\) of the proof both equal
\[
 q(x,y):=
 \begin{cases}
 y & \text{if } \lambda(x)<\lambda(y),\\
 x & \text{otherwise}.
 \end{cases}
\]
The arrows of \(q\) are \(c\arrowof{q}d\) for \(\lambda(c)<\lambda(d)\), namely
\(0\arrowof{q}1\), \(0\arrowof{q}2\), \(0\arrowof{q}3\), \(1\arrowof{q}3\), and
\(2\arrowof{q}3\). Let \(h\) be any binary polymorphism. Applying \(h\) to the \(E\)-facts
\((0,0)\) and \((1,2)\) gives \((h(0,1),h(0,2))\in E\), so \(0\arrowof{h}1\) if and only if
\(0\arrowof{h}2\). In the same way, for \(b\in\{1,2\}\), the \(E\)-facts \((0,0)\) and \((b,3)\)
show that \(0\arrowof{h}b\) if and only if \(0\arrowof{h}3\), and the \(C\)-facts \((0,\bar b)\)
and \((b,3)\) show that \(0\arrowof{h}b\) if and only if \(\bar b\arrowof{h}3\). So \(h\) has
either all five arrows of \(q\) or none of them. Hence \(M(q)\) is minimal and
asymmetric. Proposition~\ref{prop:transfer}, applied to the single sort of \(\mathbb D\), which is \(q\)-active, shows that \(\mathbb D\) has bounded pathwidth duality if \(\J_q^+(\mathbb D)\) and \(\mathbb D^-\) have it.

We index sorts as in Section~\ref{sec:digraph}, so \(d\) is the single sort of \(\mathbb D\). In
\(\J_q^+(\mathbb D)\), the sort \((d,c)\) has domain \(\{c\}\cup\{e:\lambda(c)<\lambda(e)\}\). So
the sorts \((d,0),\ldots,(d,3)\) have the domains \(D\), \(\{1,3\}\), \(\{2,3\}\), and \(\{3\}\).
The sort \((d,0)\) keeps the maximum size four, and \((d,1)\) and \((d,2)\) are new sorts of size
two. Hence only \(\varepsilon\) decreases. The induction vector falls from \((4,1,1,0,0)\) to
\((4,0,1,0,2)\), whereas without \(\varepsilon\) it would rise from \((4,1,0,0)\) to
\((4,1,0,2)\).

As Lemma~\ref{lem:conspoint} predicts, \(\J_q^+(\mathbb D)\) has \(\varepsilon=0\). Here we can even
give a majority polymorphism, and the same operation handles all other leaves of the recursion.
Let \(m(x,y,z)\) be the value that occurs at least twice among \(x,y,z\), if there is one, and
otherwise the first input of largest level. This operation is conservative and acts as majority
on every pair.

The operation \(m\) preserves \(E\). Apply it to three \(E\)-facts as above, and note that \(m\)
returns \(0\) only if \(0\) occurs twice. If a value \(v\) occurs twice in \(b\), at positions
\(k\) and \(l\), then \(m(b)=v\). If \(v=0\), then also \(m(a)=0\). If \(v\in\{1,2\}\), then
\(a_k=a_l=\bar v\), so \(m(a)=\bar v\). If \(v=3\), then \(a_k\) and \(a_l\) are nonzero, so
\(m(a)\ne0\). In each case \((m(a),v)\in E\). Otherwise \(0\) occurs at most once in \(b\), hence
in \(a\), so \(m(a)\ne0\), which settles the case \(m(b)=3\). If \(m(b)\in\{1,2\}\), then \(b\)
has neither the entry \(3\) nor a repeated value, so its entries are \(0\), \(1\), and \(2\). Then
\(a\) arises from \(b\) by exchanging \(1\) and \(2\), and \(m\) commutes with this exchange.

The operation \(m\) also preserves the restriction of \(C\) to \(S\times T\), for all
\(S,T\subseteq D\) with \(\{1,2,3\}\not\subseteq T\). Consider three \(C\)-facts. Their
first entries lie in \(\{0,1,2\}\), so two of them have the same level. The corresponding
second entries then also have the same level. If a level occurs at least twice among the inputs,
then \(m\) returns an input of that level, unless the inputs are \(1\), \(2\), and \(3\). Since
the first entries lie in \(\{0,1,2\}\) and the second entries in \(T\), this exception does not
occur. So the outputs have levels \(\ell\) and \(\ell+1\) for some \(\ell\), and they form a
\(C\)-fact. In \(\J_q^+(\mathbb D)\), every binary relation is a restriction
of \(C\) or \(E\) to two sorts, and for \(C\) the second sort is some \((d,e)\) with \(e\ne0\),
which has at most two elements. So \(m\), applied in every sort, is a majority polymorphism of
\(\J_q^+(\mathbb D)\).

\par\medskip\noindent\begin{minipage}{\linewidth}
\textbf{The remaining recursion.}\enspace
Write \(\mathbb D_0=\mathbb D\), \(\mathbb D_1=\mathbb D^-\), whose sorts are \(d_0,\ldots,d_3\),
and \(\mathbb D_2=(\mathbb D_1)^-_{d_0}\). Let \(\mathbb A_j=\J_q^+(\mathbb D_j)\) for \(j=0,1\), where
\(q\) acts on every sort by restriction. The binary relations of \(\mathbb D_1\) and \(\mathbb D_2\) are
restrictions of \(C\) and \(E\) to two sorts, so \(t\) and \(g\) are still polymorphisms. The
structure \(\mathbb D_1\) again has \(\varepsilon=1\). Put \(s_j\) and \(u_j\) into the sort
\(d_0\), whose domain is \(\{1,2,3\}\), and use the bijection between \(\{0,b\}\) and \(\{b,3\}\)
for any two sorts that contain these pairs. Then every element of every sort lies in a pair
without local near-unanimity. As before, the proof can choose \(q\). To see minimality across
different sorts, use the same pairs of facts in all restrictions
containing their entries. For example, for any sorts \(S,T\) containing
\(\{0,b\}\) and \(\{\bar b,3\}\), respectively, the two \(C\)-facts
force the arrow \(0\to b\) in \(S\) exactly when \(\bar b\to3\)
occurs in \(T\). The two \(E\)-facts \((0,0),(b,3)\) likewise tie
every copy of \(0\to b\) to every copy of \(0\to3\). Thus a single
arrow of \(q\) forces all its arrows.
Proposition~\ref{prop:transfer}, applied to the \(q\)-active sort \(d_0\), shows 
that \(\mathbb D_1\) has bounded pathwidth duality if \(\mathbb A_1\) and \(\mathbb D_2\) have it.
In \(\mathbb A_1\), the second sort
of every restriction of \(C\) is again a sort \((d_i,e)\) with \(e\ne0\), which has at most two
elements, and no sort of \(\mathbb D_2\) contains \(\{1,2,3\}\). So \(m\) is a majority
polymorphism of each of the leaves \(\mathbb A_0\), \(\mathbb A_1\), and \(\mathbb D_2\).

\begin{center}
\begin{tabular}{@{}llcl@{}}
\toprule
Structure & Sorts of size & Number of sorts & Induction\\
 & at least two & of size one & vector\\
\midrule
\(\mathbb D_0\) & \(d\) & 0 & \((4,1,1,0,0)\)\\
\(\mathbb A_0\) & \((d,0), (d,1), (d,2)\) & 1 & \((4,0,1,0,2)\)\\
\(\mathbb D_1\) & \(d_0, d_1, d_2, d_3\) & 0 & \((3,1,4,0)\)\\
\(\mathbb A_1\) & \((d_0,1), (d_0,2), (d_1,0), (d_1,2), (d_2,0), (d_2,1), (d_3,0)\) & 5 & \((3,0,3,4)\)\\
\(\mathbb D_2\) & \(d_{01}, d_{02}, d_{03}, d_1, d_2, d_3\) & 0 & \((3,0,3,3)\)\\
\bottomrule
\end{tabular}
\end{center}
\end{minipage}

\section{Selecting a solution in nondeterministic logarithmic space}\label{sec:search}
So far we have been concerned with deciding whether a given
instance has a solution. Can we also find a solution in
nondeterministic logarithmic space? 
In polynomial time, for all finite-domain CSPs, search reduces to decision. We assign values to the variables one after
another. For each variable, we use the decision procedure with singleton constraints to pick a
value that, together with the earlier values, still extends to a solution. 
The difficulty with this approach in logarithmic space is that
we do not have enough space to store the partial assignment. On the other
hand, if we determine a value for each variable independently,
there is no guarantee that the resulting assignment is a solution.

Both problems disappear if all values are taken from one solution \(w^\I\) that depends only
on the instance \(\I\). It then suffices to decide in \(\NL\) whether \(w^\I(x)=d\) for a given
variable \(x\) and value \(d\). Going through the variables one at a time, we obtain \(w^\I\)
without storing a partial assignment. In general, it is an open problem whether a solution can be
found in \(\NL\) whenever its existence can be decided in \(\NL\). The following theorem shows
that this is possible for finite-domain CSPs solved by linear Datalog. 

\begin{theorem}\label{th:search}
Let \(\B\) be a finite many-sorted structure of finite signature with a
\kk\ chain of polymorphisms. To each satisfiable \emph{ordered instance} \(\I\), that is,
an instance with an order on its variables, one can assign a solution \(w^\I\) such that the decision problem
\[
 \{(\I,x,d): \I\text{ is satisfiable},\ x\in I_i,\ d\in B_i
             \text{ for some }i,\ w^\I(x)=d\}
 \quad\text{belongs to }\NL .
\]
This holds in particular for every one-sorted structure satisfying
the conditions of Theorem~\ref{th:main}.
\end{theorem}

The key observation is that in the replacement instances introduced
in Section~\ref{sec:transfer} we can make certain choices
independently of one another. Recall that each variable of a
replacement instance has a distinguished value, its tag. We will
choose \(q\) so that whenever several variables can each
take their tag in some solution, there is a single solution
in which all of them take their tag. We can therefore ask, independently for each variable, whether
it can take its tag. If the answer is positive, we fix the
variable to its tag. Otherwise, we can discard the tag from
its domain. In either case we make progress towards finding
a solution.

The binary polymorphism constructed in Lemma~\ref{lem:tag}
is precisely what we need to justify these simultaneous choices.
For the decision problem we could stop the induction as soon
as we had a near-unanimity polymorphism. For the search problem
we need to continue until all domains are singletons. We
therefore first extend Lemma~\ref{lem:tag} to cover the
near-unanimity case as well.

\begin{lemma}\label{lem:nu-search}
If \(\B\) has a \kk\ chain and a sort of size at least two, there is a $q$ with an arrow satisfying~\eqref{eq:abs}
such that \(\rlift\) has
a binary polymorphism \(s\) satisfying~\eqref{eq:s}.
\end{lemma}
\begin{proof}
If \(\B\) has no NU polymorphism, use Lemma~\ref{lem:choice}(ii) and
Lemma~\ref{lem:tag}. Otherwise choose \(q\) minimal for nonempty moved
set among all binary polymorphisms satisfying~\eqref{eq:abs}.
The
second projection is a candidate. Lemma~\ref{lem:monoid}, applied to the first class, shows
that \(\zero\) and \(\one\) are the only elements \(v\) of \(\operatorname{End}^0_q\) with
\(v\circ v=v\).

Let \(f\) be an \(n\)-ary NU polymorphism of \(\rlift\) obtained from
Lemma~\ref{lem:liftpoly}. As before, work first in \(\J_q^0(\B)\) and
write \(0\) for the tag. For \(A\subseteq\{1,\ldots,n\}\) let
\(v_A(x)\) be the value of \(f\) with \(x\) in the positions of \(A\)
and \(0\) elsewhere. These maps belong to \(\operatorname{End}^0_q\). Choose \(A\)
inclusion-minimal with \(v_A\) a unit. The full set gives the identity,
whereas the empty set and singletons give \(\zero\). We can thus split
\(A\) into two nonempty parts \(A_1,A_2\). Put \(x\) in positions
\(A_1\), \(y\) in positions \(A_2\), and \(0\) elsewhere. The resulting
binary operation \(t\) has diagonal \(v_A\) and its two other maps are
\(v_{A_1},v_{A_2}\), both nonunits. Lemma~\ref{lem:binary} applies.
\end{proof}

The proof of Theorem~\ref{th:search} answers queries recursively. Besides the induction, it
needs two tools: deciding satisfiability in the presence of singleton constraints, and working with
inputs that are not written down.

\paragraph{Decision queries.}
For a many-sorted structure with a \kk\ chain we may add all singleton
relations, since its operations are idempotent. We can decide satisfiability
in \(\NL\) by Theorem~\ref{th:typed}. To spell out the space bound
directly, fix a pathwidth bound \(t\) for the obstructions witnessing
unsatisfiability. Guess a structure \(\PP\) together with a
homomorphism from \(\PP\) to the input by reading a path decomposition
of width at most \(t\) one bag at a time. Introduce and forget one variable at a time, checking
the image of each fact while its arguments are present.
Store the map of the current bag to the input, including sorts,
and the set of assignments of the bag to the template that extend to
solutions of the prefix. Introduction extends the assignments in all
possible ways, checking a fact filters them, and forgetting projects
them. The set takes constant space and the map takes logarithmic space.
Bag positions can be reused after forgetting a variable. Such a run
describes a genuine path decomposition, and any path decomposition can
be read this way by forgetting before introducing at changes of bag.
An empty assignment set witnesses unsatisfiability. Repeated
configurations can be removed, so polynomially many steps suffice.
Complementation gives the decision bound.

\paragraph{Implicit inputs.}
The recursive calls below receive instances that are not written down. Each of their symbols
is determined by an \(\NL\) query about the original input. Since \(\NL=\coNL\)~\cite{Imm,Szel},
an \(\NL\) computation can use such an input: whenever it needs a symbol, it guesses the symbol,
verifies the guess by a nondeterministic subcomputation, which can also verify negative answers,
and resumes from its stored configuration. Each level of nesting adds logarithmic space, so this
works for any fixed nesting depth. To make the implicit inputs well defined, we fix orders of the
values, sorts and symbols of every structure in the recursion, keep the order of the input
variables when domains are restricted, and order the variables \((x,c)\) of replacement instances
lexicographically.

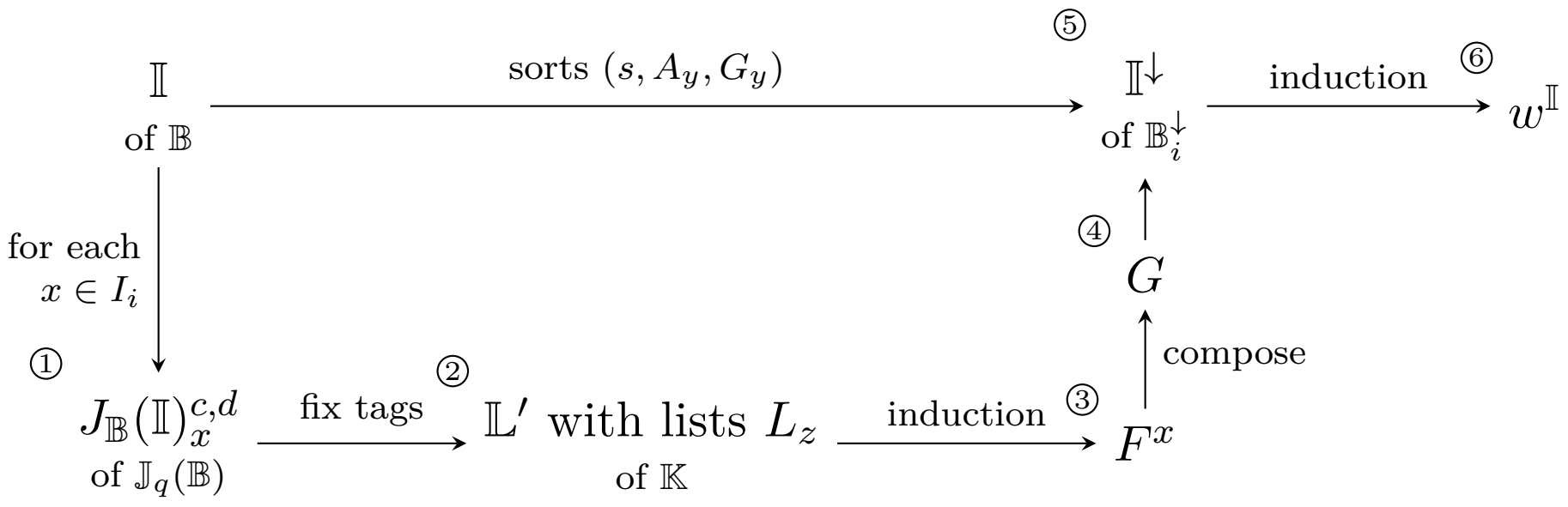
\begin{figure}
\centering
\begin{tikzpicture}[>=stealth,
    num/.style={circle,draw,solid,thin,inner sep=.5pt,font=\tiny},
    inst/.style={align=center}]
\node[inst] (I)  at (0,2.6)   {\(\I\)\\[-2pt]{\scriptsize of \(\B\)}};
\node[inst] (Id) at (7.6,2.6) {\(\I^{\downarrow}\)\\[-2pt]{\scriptsize of \(\R_i\)}};
\node[inst] (w)  at (10.6,2.6) {\(w^\I\)};
\node[inst] (L)  at (0,0)     {\(J_{\B}(\I)_x^{c,d}\)\\[-2pt]{\scriptsize of \(\rlift\)}};
\node[inst] (K)  at (3.8,0)   {\(\mathbb L'\) with lists \(L_z\)\\[-2pt]{\scriptsize of \(\mathbb K\)}};
\node[inst] (F)  at (7.6,0)   {\(F^x\)};
\node[inst] (G)  at (7.6,1.3) {\(G\)};
\node[num] at ([xshift=-3pt,yshift=2pt]L.north west) {1};
\node[num] at ([xshift=-3pt,yshift=2pt]K.north west) {2};
\node[num] at ([xshift=-3pt,yshift=2pt]F.north west) {3};
\node[num] at ([xshift=-3pt,yshift=2pt]G.north west) {4};
\node[num] at ([xshift=-3pt,yshift=2pt]Id.north west) {5};
\node[num] at ([xshift=-3pt,yshift=2pt]w.north west) {6};
\draw[->] (I) -- node[left,font=\scriptsize,align=right] {for each\\\(x\in I_i\)} (L);
\draw[->] (L) -- node[above,font=\scriptsize] {fix tags} (K);
\draw[->] (K) -- node[above,font=\scriptsize] {induction} (F);
\draw[->] (F) -- node[right,font=\scriptsize] {compose} (G);
\draw[->] (G) -- (Id);
\draw[->] (I) -- node[above,font=\scriptsize] {sorts \((s,A_y,G_y)\)} (Id);
\draw[->] (Id) -- node[above,font=\scriptsize] {induction} (w);
\end{tikzpicture}
\caption{The proof of Theorem~\ref{th:search} for an instance \(\I\) of \(\B\), in the order of
the circled numbers. Below each instance is its structure. For each variable \(x\) of sort \(i\),
the replacement instance \(J_{\B}(\I)_x^{c,d}\)~(\cnum{1}) becomes an instance of \(\mathbb K\) by
fixing the tags wherever possible and restricting each variable \(z\) to \(L_z\)~(\cnum{2}). The
solution that the induction selects for it gives the \(q\)-replacement \(F^x\)~(\cnum{3}).
Composing all \(F^x\) gives the replacement \(G\)~(\cnum{4}). Restricting each variable \(y\) of
\(\I\) to \(G_y(A_y)\) gives the instance \(\I^{\downarrow}\) of \(\R_i\)~(\cnum{5}), and the
solution that the induction selects for it is \(w^\I\)~(\cnum{6}). The structures \(\mathbb K\)
and \(\R_i\) of the two recursive calls depend only on \(\B\).}
\label{fig:search}
\end{figure}

\begin{proof}[Proof of Theorem~\ref{th:search}]
We define \(w^\I\), together with an \(\NL\) procedure for the queries, by induction on
\((k,n_k,\ldots,n_2)\), the vector~\eqref{eq:vector} without \(\varepsilon\).
Figure~\ref{fig:search} shows the recursion. As in Section~\ref{sec:obstructions}, we may
assume that all sorts are nonempty. Queries about unsatisfiable inputs are rejected. If \(k=1\),
the only solution is selected. Otherwise fix \(q\) and \(s\) from Lemma~\ref{lem:nu-search}, a sort \(i\) of maximum size among the \(q\)-active sorts, and an arrow \(c\arrowof{q}d\) in this sort. These choices
depend only on \(\B\).

\emph{Selecting a solution of an instance of \(\rlift\).} Let \(\mathbb L\) be a satisfiable instance of
\(\rlift\), such as \(J_{\B}(\I)_x^{c,d}\). Let \(T\) be the set of variables \(z\) of
\(\mathbb L\) that take their tag in some solution. Take, for each \(z\in T\), a solution
that takes the tag at \(z\), and combine these solutions, two at a time, by \(s\).
By~\eqref{eq:s}, the result takes the tag wherever one of its inputs does, so it takes the tag
at all \(z\in T\) simultaneously. Let
\(\mathbb L'\) be \(\mathbb L\) with the singleton constraints that fix each \(z\in T\) to its
tag, and put
\[
                 L_z:=\{h(z):h\text{ solves }\mathbb L'\}.
\]
If \(z\in T\), this set consists of the tag alone, and otherwise it omits the tag. So
\(|L_z|<k\). The set \(L_z\) is closed under the idempotent polymorphisms of \(\rlift\), since
these map solutions of \(\mathbb L'\) to solutions. The complement of the tag need not be closed.
Let \(\mathbb K\) be the list structure of \(\rlift\) whose lists are all nonempty sets of size
less than \(k\) that are closed under these polymorphisms. It depends only on \(\B\), its sorts
have fewer than \(k\) elements, and it inherits the \kk\ chain by Section~\ref{sec:lists}.
Restricting each variable \(z\) to \(L_z\) turns \(\mathbb L'\) into an instance of \(\mathbb K\)
with the same solutions. The selected solution of \(\mathbb L\) is the one that the induction
hypothesis selects for this instance.

\emph{The replacement.} Let \(x_1,\ldots,x_m\) be the variables of sort \(i\) in input order.
If \(J_{\B}(\I)_x^{c,d}\) has a solution, let \(F^x\) be the \(q\)-replacement given by its
selected solution (Lemma~\ref{lem:lift}). Otherwise let \(F^x\) be the identity replacement. As in
Lemma~\ref{lem:reduce}, put
\[
  G:=\bigl(F^{x_m}\circ\cdots\circ F^{x_1}\bigr)^{k!}.
\]
To evaluate \(G_y(b)\), start with \(b\) and apply \(F^{x_1}_y,\ldots,F^{x_m}_y\) in turn,
\(k!\) times. Each step is a query about the selected solution of a replacement instance, and only
the current value and the current step are stored.

\emph{The smaller instance.} For \(x\in I_i\), let \(A_x:=\{w(x):w\text{ solves }\I\}\), which
is determined by decision queries with a singleton constraint. For \(x\in I_s\) with \(s\ne i\),
let \(A_x:=B_s\). These sets are nonempty, closed under the idempotent polymorphisms of \(\B\),
and preserved by every replacement by Lemma~\ref{lem:action}. Let \(x\in I_i\). If
\(J_{\B}(\I)_x^{c,d}\) has no solution, then no solution of \(\I\) takes \(x\) to \(d\) by
Section~\ref{sec:qrep}, so \(d\notin A_x\). Otherwise \(F^x_x\) maps \(c\) and \(d\) to \(d\), so
\(G_x\) is not surjective. In both cases \(|G_x(A_x)|<|B_i|\). As in the proof of
Proposition~\ref{prop:transfer}, giving each variable \(y\in I_s\) the sort \((s,A_y,G_y)\)
turns \(\I\) into an instance \(\I^{\downarrow}\) of \(\R_i\). It is satisfiable, since \(G(w)\)
solves it for every solution \(w\) of \(\I\). By the proof of Lemma~\ref{lem:progress}, the vector of \(\R_i\)
is smaller even with the entry \(\varepsilon\) omitted. We let \(w^\I\) be
the solution of \(\I^{\downarrow}\) selected by the induction hypothesis. It is also a solution
of \(\I\).

\emph{Space.} Both recursive calls concern structures that depend only on \(\B\) and have a
smaller vector. So all structures in the recursion form a finite tree that does not depend on
the input, and its depth bounds the nesting depth. The instances of the recursive calls are
implicit inputs. The sort of a variable is determined by constantly many queries, since
\(A_y\), \(G_y\) and the lists \(L_z\) have constant size, and the symbol of a fact is
determined by the sorts of its variables. By the paragraph on implicit inputs, every query is
therefore answered in \(\NL\).

Finally, in the one-sorted case of Theorem~\ref{th:main}, select the solution in the core and
compose it with the inclusion of the core into \(\B\).
\end{proof}

\paragraph{Deterministic logarithmic space.}
Under the conditions of Corollary~\ref{cor:symmetric}, we can also
output a solution of each satisfiable ordered instance in deterministic
logarithmic space. Start the recursion of Theorem~\ref{th:search} with
the core. In~\eqref{eq:liftpoly} and~\eqref{eq:restricted} we postcompose all operations
with the same map on each sort, and this map fixes every element of the new domain. So all
templates used for decision queries inherit the \kk\ chain and the Hagemann--Mitschke chain.

The lists used to form \(\mathbb K\)
are closed under the operations of both chains, and idempotence allows
us to add singleton relations.

To extend both chains to the one-sorted encoding, put
\(d_0(x,y,z)=x\) on triples from more than one sort, let
\(d_1(x,y,z)=h_1(x,y,z)\) be \(z\) if \(x=y\) and \(x\) otherwise,
and use the third projection for all remaining operations on such
triples. These choices satisfy both sets of identities, and each
column of a basic relation lies in a single sort. 
The sets \(A_y\) and \(L_z\) and the maps \(G_y\) have constant size. Computing an entry of \(G_y\) may require linearly many successive queries about selected solutions of replacement instances. During this computation we only store the current value and a counter. The queries are performed sequentially, and their nesting depth is bounded by a constant depending only on the template. The argument for implicit inputs therefore applies.

\end{document}